\documentclass{article}

\usepackage[T1,T2C]{fontenc}
\usepackage[utf8]{inputenc}
\usepackage[english,russian]{babel}
\usepackage[tbtags]{amsmath}
\usepackage{amsfonts,amssymb,mathrsfs,amscd,comment}
\usepackage[english]{msb-a}
\usepackage{hypbmsec}

\usepackage{tabularray}
\usepackage{enumitem}
\usepackage{aliascnt}
\usepackage{tikz-cd}
\usetikzlibrary{babel}
\AtBeginDocument{\shorthandoff{"}}
\usepackage{url}

\usepackage[capitalize,nameinlink]{cleveref}

\makeatletter
\newcommand{\withouttoc}[1]{%
  \begingroup
  \let\addcontentsline\@gobblethree
  #1%
  \endgroup
}
\makeatother

\allowdisplaybreaks[2]
\theoremstyle{plain}
\newtheorem{theorem}{Theorem}[section]

\newaliascnt{proposition}{theorem}
\newtheorem{proposition}[proposition]{Proposition}
\aliascntresetthe{proposition}

\newaliascnt{lemma}{theorem}
\newtheorem{lemma}[lemma]{Lemma}
\aliascntresetthe{lemma}

\newaliascnt{corollary}{theorem}
\newtheorem{corollary}[corollary]{Corollary}
\aliascntresetthe{corollary}

\newaliascnt{conjecture}{theorem}

\aliascntresetthe{conjecture}

\theoremstyle{definition}

\newaliascnt{definition}{theorem}
\newtheorem{definition}[definition]{Definition}
\aliascntresetthe{definition}

\newaliascnt{example}{theorem}
\newtheorem{example}[example]{Example}
\aliascntresetthe{example}

\newaliascnt{construction}{theorem}

\aliascntresetthe{construction}

\newaliascnt{remark}{theorem}
\newtheorem{remark}[remark]{Remark}
\aliascntresetthe{remark}

\newtheorem{proof}{Proof}
\makeatletter
\let\msb@endproof\endproof
\def\endproof{\leavevmode\unskip\nobreak\hfill$\blacksquare$\msb@endproof}
\makeatother

\crefname{theorem}{Theorem}{Theorems}
\crefname{proposition}{Proposition}{Propositions}
\crefname{lemma}{Lemma}{Lemmas}
\crefname{corollary}{Corollary}{Corollaries}
\crefname{conjecture}{Conjecture}{Conjectures}
\crefname{definition}{Definition}{Definitions}
\crefname{example}{Example}{Examples}
\crefname{construction}{Construction}{Constructions}
\crefname{remark}{Remark}{Remarks}

\numberwithin{equation}{section}

\newcommand{\cO}{\mathcal{O}}
\newcommand{\cI}{\mathcal{I}}

\newcommand{\cH}{\mathcal{H}}

\newcommand{\XhatY}{\widehat{X}_Y}
\newcommand{\Coh}{\operatorname{Coh}}
\newcommand{\Perf}{\operatorname{Perf}}
\newcommand{\Db}{\mathrm{D}^{b}}

\newcommand{\MF}{\operatorname{MF}}
\DeclareMathOperator{\Supp}{Supp}
\DeclareMathOperator{\Sing}{Sing}

\DeclareMathOperator{\CritLoc}{CritLoc}

\newcommand{\Dtwo}{\mathrm{D}^{\mathrm{coh}}_{\mathbf Z/2}}
\newcommand{\Cliff}{\operatorname{Cl}}
\newcommand{\MorseCat}[1]{\mathsf{Q}_{#1}}
\newcommand{\MBcat}[1]{\mathsf{MB}(#1)}
\newcommand{\Aper}[2]{\mathsf{A}^{\mathrm{per}}_{#2}(#1)}

\begin{document}

\title{Thom--Sebastiani sums for fiber products of matrix factorizations
and the gluing of toric Landau--Ginzburg models}
\author[Victor~Ibrahim~Santos~El~Adji]{V.~I.~Santos~El~Adji}
\address{Departamento de Matem\'atica, Pontif\'icia Universidade
Cat\'olica do Rio de Janeiro (PUC-Rio), Rio de Janeiro, Brazil}
\email{victoribrahimsantos1997@gmail.com}

\date{}


\maketitle

\markright{Thom--Sebastiani sums for fiber products}

\begin{fulltext}

\newcommand{\gluingabstract}{%
We compare the matrix factorization category of a potential restricted to a
fiber product $X\times_ZY$ with that of the Thom--Sebastiani sum on
$X\times Y$: when the sum splits formally along the critical points with
vanishing Lagrange multiplier as the restricted potential plus a normal
singularity, the supported category of the sum is, after idempotent
completion, the category of these points tensored with that of the normal
singularity. Gluing two Landau--Ginzburg
models along a translate of the diagonal of a common torus gives a gluing
functor into the category of the sum. For the mirrors of toric del Pezzo
surfaces, gluing corresponds to a toric quotient by an antidiagonal circle,
and the glued potentials have the same matrix factorization category as the
Laurent polynomials of Coates--Corti--Galkin--Kasprzyk for the Fano
threefolds whose quantum periods match the Minkowski polynomials of their
Newton polytopes, exactly in the eleven cases
where the Newton polytopes agree, among the fourteen decided. Gluing also
works along tori of higher dimension: the mirrors of $\mathbf P^3$ and
$\mathbf P^2$, glued along a two-dimensional torus, give a Laurent polynomial
with the Newton polytope and the matrix factorization category of the mirror
of the blow-up of $\mathbf P^3$ along a line, but with a different period.
}

\begin{abstract}
\gluingabstract
\end{abstract}


\section{Introduction}
\label{sec:introduction}

A \emph{Landau--Ginzburg model} is simply a smooth variety $X$ together with
a regular function $W:X\to\mathbf A^1$, nonconstant on every component, the
\emph{potential}. Orlov showed how to attach a category to each fiber: its
category of singularities
\[
\Db_{\mathrm{sg}}\bigl(W^{-1}(c)\bigr)=
\Db\bigl(W^{-1}(c)\bigr)/\Perf\bigl(W^{-1}(c)\bigr),
\]
which is equivalent to the category of matrix factorizations $\MF_c(X,W)$,
first for affine $X$ \cite{Orlov2004} and then for flat $W$ on smooth
quasi-projective $X$, more generally under the hypothesis $(\mathrm{ELF})$ of
\S\ref{sec:matrix_factorizations} \cite{Orlov_2011}. Smooth fibers give nothing, so only critical values
matter, and the category of the whole model is
$\MF(X,W)=\bigoplus_c\MF_c(X,W)$. Orlov also showed that, up to idempotent
completion, the category of singularities only sees a formal neighborhood
of the singular locus \cite{ORLOV2011206}. This makes the computation local.
In our previous paper \cite{eladji-formal-completions} we turned this into a
working calculus (supported categories, formal completions along a critical
locus, formal contact invariance and localization) and used it to compute
the categories of many explicit Laurent polynomials in two and three
variables, including ones whose critical locus has curves. The basic
building block is a Morse point: in dimension $n$ it contributes the
category $\MorseCat{n}$ of modules over a Clifford algebra, which only
depends on the parity of $n$. Section~\ref{sec:preliminaries} recalls what we
need.

The question here is how these categories behave when we build bigger
models out of smaller ones. The easiest construction is the
\emph{Thom--Sebastiani sum}: for $(X,f)$ and $(Y,g)$, the potential
$f\boxplus g$, $(x,y)\mapsto f(x)+g(y)$, on $X\times Y$. Its category is,
after idempotent completion, the tensor product of the two categories,
summed over the ways of writing the critical value as $c=a+b$
\cite{Preygel2011,LuntsSchnurer2016}. The sum makes the dimension go up. The
operation of this paper, which we call \emph{gluing}, brings it down again:
we identify some variables of $f$ with some variables of $g$ and restrict the
sum to the result.

This paper was inspired by the gluing of graph potentials of Belmans, Galkin
and Mukhopadhyay \cite{BelmansGalkinMukhopadhyay2023,
BelmansGalkinMukhopadhyayTQFT}. They attach to a trivalent vertex with edges
$i,j,k$ a vertex potential, a Laurent polynomial in the edge variables
$x_i,x_j,x_k$, and to a trivalent graph the \emph{graph potential}, the sum
of the vertex potentials, in which two vertices joined by an edge share its
variable \cite{BelmansGalkinMukhopadhyayTQFT,BelmansGalkinMukhopadhyay2023}. In our language: take the
Thom--Sebastiani sum of all the vertex potentials and restrict it to the
subtorus, in the torus of edge variables, on which the two copies of each
edge variable agree. That is a gluing. Belmans, Galkin and Mukhopadhyay show
that periods behave well under it: they build a two-dimensional TQFT, on a
restricted bordism category, whose value on a pair of pants comes from a
vertex potential \cite[Theorem~B]{BelmansGalkinMukhopadhyayTQFT}, and gluing
along an edge becomes the $L^2$ pairing on $L^2(S^1)$, that is, taking the
constant term in the shared variable. They also determine the critical
values of the graph potentials of necklace graphs (and show that for graphs
with a perfect matching they form a subset of these)
\cite[Theorem~B]{BelmansGalkinMukhopadhyay2023}, and suggest, by analogy
with Khovanov--Rozansky theory, that the categories of matrix factorizations
of graph potentials should be mirror to Fukaya categories of the moduli
spaces of flat $\mathrm{SU}(2)$-connections on surfaces
\cite[\S5.2]{BelmansGalkinMukhopadhyayTQFT}. What
is missing there is a description of these categories in terms of the
pieces, and this is where the paper started: how is the category of a glued
potential related to the categories of the pieces? For vertex potentials,
and with no translation ($\kappa=1$ below), our gluing is exactly the
operation that joins the leaves of two graphs into edges.

Gluing is, of course, a general idea. Fukaya categories of surfaces are
glued from those of pairs of pants \cite{Lee2016,PascaleffSibilla2019}, and
matrix factorizations of $W(x,y)+W'(y,z)$, with shared variables $y$, appear
as compositions of kernels in link homology and in the theory of defects
\cite{KhovanovRozansky2008,BrunnerRoggenkamp2007}; there one pulls back to
the diagonal and then pushes forward along the projection forgetting $y$.
Here we push forward from the diagonal instead. We ask two things: how the
category of a glued potential is related to that of the sum, and what the
glued Laurent polynomials of toric surfaces look like.

\subsection*{Fiber products and the Lagrange multiplier}
It is convenient to work with fiber products. Take two models $(X,f)$ and
$(Y,g)$ with maps $\varphi_X:X\to Z$ and $\varphi_Y:Y\to Z$ to a smooth base
$Z$ of dimension $n$, let $T=X\times_ZY$, and let $h:T\to X\times Y$ be the
canonical map; we assume that $X$, $Y$ and $T$ are smooth and that $h$ is a
regular closed immersion of codimension $n$ (Section~\ref{sec:ts-fiber}). The
\emph{restricted potential} is $V=f\boxplus_Zg=(f\boxplus g)\circ h$.

The key observation is elementary calculus. A point $p$ of $T$ is critical
for $V$ when the differential of $W=f\boxplus g$ at $h(p)$ is normal to
$h(T)$; the normal covector is a \emph{Lagrange multiplier} $\lambda(p)$
(Lemma~\ref{lem:lagrange}). If $\lambda(p)=0$, the point $h(p)$ was already
critical for $W$; if $\lambda(p)\neq0$, the critical point only appears
after restricting. So the critical points of $V$ come in two kinds: a set
$C_0$, where the multiplier vanishes, and a set $L$, where it does not. The
sum only sees the first kind: for $W$ flat, the singular locus of the fiber
$W^{-1}(c)$ meets $h(T)$ in $h(C_0\cap V^{-1}(c))$. When $V$ is flat and the
multiplier separates the two kinds, the category of $V$ splits accordingly,
\[
\overline{\MF_c(T,V)}\simeq\overline{\MF_c^{C_0}(T,V)}\oplus
\overline{\MF_c^{L}(T,V)}
\]
(Proposition~\ref{prop:lagrange-decomposition}), and pushforward along $h$
gives a functor $\widetilde{Rh_*}$ into the category of $W$ supported on
$h(T)$. Our first result says what this functor does on $C_0$.

\begin{theorem}[Supported Thom--Sebastiani comparison; Theorem~\ref{thm:supported-ts-comparison}]
In the setting above, with $X$, $Y$, $T$ quasi-projective, $W$ and $V$ flat,
and the multiplier separating the critical locus of $V$ over $c$, suppose
that along $h(C_0)$ the ambient potential is formally the glued one plus a
function of the normal directions: $\widehat W-c$ is contact-equivalent to
$(\widehat V-c)+U(u)$, by an equivalence preserving $F=h(T)=\{u=0\}$, where
$u=(u_1,\ldots,u_n)$ are formal normal coordinates to $F$ and
$U\in(u_1,\ldots,u_n)^2$ has an isolated critical point at the origin. Then,
after idempotent completion,
\[
\overline{\MF_c^{F}(X\times Y,W)}\simeq
\overline{\MF_c^{C_0}(T,V)\widehat\otimes_{\mathbf C}
\MF_0\bigl(\operatorname{Spf}\mathbf C[[u]],U\bigr)},
\]
and, under this identification, on $\MF_c^{C_0}(T,V)$ the functor
$\widetilde{Rh_*}$ is $E\mapsto\psi^*E\boxtimes k_U$, for an
autoequivalence $\psi^*$ and the residue field $k_U$ of the normal
singularity.
\end{theorem}

In words: along $C_0$, the category of the sum supported on $h(T)$ is the
category of the glued potential times the category of the normal
singularity. When $U$ is a nondegenerate quadratic form, the normal factor is
just $\MorseCat{n}$ (Corollary~\ref{cor:lagrange-decomposition}). A
Thom--Sebastiani theorem relative to a base, for the action of quadratic
bundles, also appears in the gluing of categories of matrix factorizations
over $(-1)$-shifted symplectic stacks
\cite[\S3.6]{HennionHolsteinRobalo2025}; there the local categories of
Darboux charts are glued, and the restriction of an ambient potential to a
fiber product, with the resulting change of category, is not considered.

What about $L$, the part the sum does not see? It comes back through
Kn\"orrer periodicity \cite{knorrer1987cohen,Isik2013,Shipman2012,Hirano2017}.
When $Z$ is $\mathbf A^n$ or $(\mathbf C^*)^n$, $X$ and $Y$ are
quasi-projective and $V$ is flat,
$\MF_c(T,V)\simeq\MF_c\bigl(X\times Y\times\mathbf A^n,W+\sum_ks_kv_k\bigr)$,
where $s=\varphi_X\circ\pi_X-\varphi_Y\circ\pi_Y$ vanishes exactly on $h(T)$.
The new coordinate $v$ turns out to be minus the multiplier (an analogous
identification, for level sets of units, in logarithmic coordinates and near
isolated critical points, appears in \cite[Appendix~B]{FutakiSanda2021}), so,
when the
multiplier separates the critical locus, this equivalence sends the
$C_0$-part to the critical points on the slice $\{v=0\}$ and the $L$-part to
those off it, after idempotent completion
(Proposition~\ref{prop:knorrer-lagrange}). This is a precise version, in our
setting, of Teleman's heuristic remark that the category of a restricted
potential is not the restriction of the ambient category to the submanifold,
but is computed by its conormal bundle \cite[\S3.2, item~1]{Teleman2014}.

\subsection*{The gluing functor}
Graph potentials (apart from loops) are glued along a shared torus, so this
is the case we look at, allowing in addition a translation of the diagonal.
Let $X$ and $Z$ be smooth irreducible quasi-projective varieties, let
$A=X\times Y$ and $B=Y\times Z$ with $Y=(\mathbf C^*)^m$, $m\geq1$, let $f$
on $A$ and $g$ on $B$ be nonconstant regular functions, and glue along the
graph $Y_\kappa$ of the translation by $\kappa\in Y$. The glued potential is
\[
\phi_\kappa(x,y,z)=f(x,y)+g(\kappa y,z)
\qquad\text{on }T=X\times Y\times Z,
\]
and pushing forward along $h_\kappa:T\to A\times B$ gives the \emph{gluing
functor}
\[
G_\kappa:\MF_c(T,\phi_\kappa)\longrightarrow\MF_c(A\times B,f\boxplus g).
\]
For $\kappa=1$, when $f$ and $g$ are vertex potentials of trivalent vertices
and $1\leq m\leq3$, $\phi_1$ is the graph potential, in the version with
half-edges \cite{BelmansGalkinMukhopadhyayTQFT}, of two vertices joined by
$m$ edges, the variables $x$ and $z$ being half-edges; for general $f$ and
$g$ it only has the shape of such a potential.

\begin{theorem}[Gluing functor; Theorem~\ref{thm:gluing-general}]
Suppose that $\phi_\kappa$ is nonconstant. The Lagrange multiplier of a
critical point of $\phi_\kappa$ is minus the logarithmic derivative of $g$
in the glued directions (in the frame $dy'_k/y'_k$), so the critical points
with vanishing multiplier are exactly the pairs of critical points of $f$
and $g$ matched by the translation. If $f$ and $g$ have finitely many
critical points, this happens only for $\kappa$ in a finite set
$K(f,g)\subset Y$, and for $\kappa$ outside it the category of $f\boxplus g$
supported on the image of $h_\kappa$ is zero. When the multiplier separates
the critical locus, $G_\kappa$ kills the summand $\MF_c^L$. If the common
points are finitely many, each coming from nondegenerate critical points of
$f$ and $g$ and each a Morse point of $\phi_\kappa$, the category supported
on the image of $h_\kappa$ at $c$ is, after idempotent completion, a sum of
copies of $\MorseCat{\dim A+\dim B}$, one for each common point over $c$. The whole
category of $\phi_\kappa$, including $\MF_c^L$, is recovered by the global
Kn\"orrer form.
\end{theorem}

So, when $f$ and $g$ have finitely many critical points, $\kappa$ is not a
free parameter: the gluing functor only sees something at finitely many
special translations.

\subsection*{Gluing toric surfaces}
Our main examples are the Hori--Vafa potentials $W_0,\ldots,W_4$ of the five
toric del Pezzo surfaces $\mathbf P^2$, $\mathbf P^1\times\mathbf P^1$ and
$\mathrm{Bl}_k\mathbf P^2$, $k=1,2,3$ \cite{HoriVafa2000,Givental1998}: each
is the sum of the monomials given by the primitive ray generators of the
fan. Gluing two of them along one edge variable, by $w=\kappa x$, gives
fifteen glued potentials $\phi_{ij,\kappa}$, Laurent polynomials in three
variables. Where do they come from? From a toric quotient.

\begin{theorem}[Gluing as a toric quotient; Proposition~\ref{prop:toric-quotient}]
Let $u=e_x-e_w$, and let $\lambda_u$ be the circle acting with weight $1$ in
the direction $x$ of $S_i$ and weight $-1$ in the direction $w$ of $S_j$.
The slice of the moment polytope of $S_i\times S_j$ at level $0$ is the polar
of the Newton polytope $\Delta_{ij}$ of the glued potential, the GIT quotient
$(S_i\times S_j)/\!\!/_0\lambda_u(\mathbf C^*)$ is the toric threefold
$X_{\Delta_{ij}}$, and for $\kappa>0$ the term of $\phi_{ij,\kappa}$
indexed by an inequality $\langle m',\pi(v)\rangle\geq-\lambda_v$ of the
slice at level $\log\kappa$ has coefficient $e^{1-\lambda_v}$, terms with the
same normal being added.
\end{theorem}

That restricting a toric Landau--Ginzburg potential to a level set of a
character corresponds to a toric quotient is the principle behind the
constructions of Givental and of Hori and Vafa
\cite{Givental1998,HoriVafa2000}; and slicing a product of polytopes along
shared coordinates is the polytope analogue of a toric fiber product in the
sense of Sullivant \cite{Sullivant2007}, as for the polytopes of graph
potentials \cite{Manon2012,BelmansGalkinMukhopadhyaySymplectic}. We make it
explicit for the gluing, coefficients included, and relate it to Teleman's
conjecture on torus quotients in Remark~\ref{rem:teleman}. The same
construction works along tori of higher dimension
(Remark~\ref{rem:gluing-higher-tori}). Other constructions that produce
Fano threefolds together with Laurent polynomial mirrors from combinatorial
data are the products of a del Pezzo mirror with that of $\mathbf P^1$
\cite{CoatesCortiGalkinKasprzyk2016}, Laurent inversion
\cite{CoatesKasprzykPrince2019} and cracked polytopes
\cite{Prince2020,Prince2020b}; to our knowledge, none of them is formulated as gluing
two del Pezzo mirrors along a torus, nor relates the resulting categories of
matrix factorizations.

The simplest pair already shows what to expect. For
$S_i=S_j=\mathbf P^1\times\mathbf P^1$ and $\kappa=1$ we get
\[
\phi_{11}=2x+\frac2x+y+\frac1y+z+\frac1z,
\]
which is the Hori--Vafa potential of $(\mathbf P^1)^3$ with the coefficients
of $x^{\pm1}$ doubled. Its eight critical points $(\pm1,\pm1,\pm1)$ are
Morse, and all of them are common critical points, so the gluing functor
kills nothing. Compare with $W_{(\mathbf P^1)^3}=x+x^{-1}+y+y^{-1}+z+z^{-1}$:
\[
\begin{array}{c|c|c}
 & \text{critical values (multiplicity)} & \overline{\MF} \\ \hline
\phi_{11} & 8\,(1),\ 4\,(2),\ 0\,(2),\ -4\,(2),\ -8\,(1) &
\MorseCat{1}^{\oplus8}\\
W_{(\mathbf P^1)^3} & 6\,(1),\ 2\,(3),\ -2\,(3),\ -6\,(1) &
\MorseCat{1}^{\oplus8}.
\end{array}
\]
Both categories are sums of eight copies of $\MorseCat{1}$, so they are
equivalent, but no affine change of the critical value matches the two
decompositions. Ten of the fifteen pairs behave like this. To decide which
threefold to compare with, we use the Laurent polynomials attached to Fano
threefolds by Coates, Corti, Galkin and Kasprzyk
\cite{CoatesCortiGalkinKasprzyk2016}.

\begin{theorem}[Equivalences for the toric pairs; Proposition~\ref{prop:toric-equivalences}]
For each of the fifteen pairs, at $\kappa=1$, let $X$ be the Fano threefold
whose regularized quantum period agrees with the period sequence of the
Minkowski polynomial $f_{\Delta_{ij}}$ (to order~$9$, which determines $X$),
and $W_X$ the Laurent polynomial of $X$ in
\cite{CoatesCortiGalkinKasprzyk2016}.
\begin{enumerate}[label=(\alph*)]
\item In the eleven pairs where $\operatorname{Newt}(W_X)\cong\Delta_{ij}$
up to $\mathrm{GL}_3(\mathbb Z)$, both potentials are Morse with the same
total Milnor number $\mu$, and $\MF(\phi_{ij})\simeq\MF(W_X)\simeq
\MorseCat{1}^{\oplus\mu}$; in the seven of them in which $X_{\Delta_{ij}}$
is smooth, $\mu=3!\operatorname{Vol}(\Delta_{ij})=\chi(X_{\Delta_{ij}})$.
\item For $\mathrm{Bl}_1\mathbf P^2+\mathrm{Bl}_1\mathbf P^2$,
$\mathrm{Bl}_1\mathbf P^2+\mathrm{Bl}_2\mathbf P^2$ and
$\mathrm{Bl}_2\mathbf P^2+\mathrm{Bl}_2\mathbf P^2$ the Newton polytopes
differ, and $\MF(\phi_{ij})\not\simeq\MF(W_X)$.
\item Only for $\mathbf P^2+\mathbf P^2$, where $X$ is the quadric
threefold, does the equivalence of~(a) respect the critical values up to an
affine map.
\end{enumerate}
\end{theorem}

The remaining pair, $\mathrm{Bl}_3\mathbf P^2+\mathrm{Bl}_3\mathbf P^2$, is
harder: both potentials have critical curves. Using the localization
sequences of \cite{eladji-formal-completions} we decompose both categories up
to the categories of the critical curves. The glued potential has two
untwisted Morse--Bott curves meeting at two points, plus six Morse points;
$W_X$ has one twisted Morse--Bott curve with a point of type $u^2v+w^2$, an
$A_3$ point and a Morse point (Remark~\ref{rem:bl3bl3}). Whether the two
categories are equivalent is left open. At the other end,
$\mathbf P^2+\mathbf P^2$ is as nice as possible: the toric quotient is the
nodal quadric cone $\{X_0X_4=X_2X_3\}\subset\mathbf P^4$, a flat degeneration
of the quadric threefold, and the glued potential is, up to rescaling the
variables and the potential, the Laurent polynomial of the quadric
(Example~\ref{ex:toric-p2p2}).

Nothing forces us to glue along a single variable. Gluing the mirrors of
$\mathbf P^3$ and $\mathbf P^2$ along the two-dimensional subtorus
$\{x=\kappa x',\ y=\delta y'\}$ gives
\[
\phi_{\kappa,\delta}=(1+\kappa)x'+(1+\delta)y'+z'+\frac{1}{\kappa\delta\,x'y'}
+\frac{1}{x'y'z'}
\]
(Example~\ref{ex:p2p3}). The special translations are the twelve pairs
$(w,w)$ with $w^{12}=1$, each with a single common critical point. For
$(\kappa,\delta)=(1,1)$ this point is $(1,1,1)$, at the critical value $7$,
and the gluing functor is faithful, but not full, on its category
$\MorseCat{1}$. For $\kappa,\delta\neq-1$ the Newton polytope of
$\phi_{\kappa,\delta}$ gives the blow-up of $\mathbf P^3$
along a line, $MM_{2-33}$, and $\MF(\phi_{1,1})\simeq\MorseCat{1}^{\oplus6}$
is the category of its Givental mirror; but $\phi_{1,1}$ has a different
period, and is not that mirror up to rescaling.

\begin{remark}[Scope]
As in \cite{eladji-formal-completions}, everything concerns specific
Laurent polynomials on a specific torus: the critical points we count are
those in $(\mathbf C^*)^3$, and Laurent polynomials with the same period
sequence can have critical loci of different shapes on their tori, as the
two Laurent polynomials of Remark~\ref{rem:bl3bl3} show (their period
sequences agree to order~$8$).
\end{remark}

\subsection*{Organization of the paper}
Section~\ref{sec:preliminaries} recalls singularity categories, supported
categories, formal completions, contact invariance and the Morse
contributions from \cite{eladji-formal-completions}.
Section~\ref{sec:ts-fiber} sets up the restricted potential on a fiber
product, proves the Lagrange decomposition and the supported
Thom--Sebastiani comparison, explains what Kn\"orrer periodicity does to the
decomposition, and builds the gluing functor
(\S\ref{subsec:gluing-functor-general}). Section~\ref{sec:toric} is about
the toric del Pezzo surfaces: the glued potentials and their Newton
polytopes (\S\ref{subsec:toric-surfaces}), the toric quotient
(\S\ref{subsec:toric-quotient}), the comparison with the Laurent polynomials
of Fano threefolds (\S\ref{subsec:toric-equivalences}), and examples
(\S\ref{subsec:toric-examples}).

All computations of Section~\ref{sec:toric} (Newton polytopes, volumes,
Milnor numbers, critical values, the exact certificates for the critical
loci and for the comparison of critical values, and the periods) are in the
public repository \cite{GluingComputations}, together with the Python and
Perl scripts that reproduce them in exact arithmetic; each script is cited
by name where it is used.

\subsection*{Acknowledgements}
The author would like to thank his advisor, Sergey Galkin, and Alex Junior
Gomez Saltachin for valuable discussions and guidance throughout the
development of this work. The author also gratefully acknowledges the
support of CNPq and PUC-Rio.

\section{Preliminaries}
The background and matrix-factorization results in this section are drawn from the author's paper \cite{eladji-formal-completions}.

\label{sec:preliminaries}

\subsection{Singularity categories and matrix factorizations}
\label{sec:matrix_factorizations}
Idempotent completion is the categorical operation of adding the direct
summands determined by projectors which need not already be represented by
objects of the category. We use it throughout when comparing supported
categories of matrix factorizations with categories on formal completions
\cite{happel1988triangulated,balmer2001idempotent,maclane1998categories}.

\begin{definition}
\label{def:idempotent_completion}
An idempotent $e=e^2:X\to X$ in a category $\mathcal C$ \emph{splits} if there
are morphisms $i:Y\to X$ and $p:X\to Y$ with $p\circ i=\mathrm{id}_Y$ and
$i\circ p=e$, and $\mathcal C$ is \emph{idempotent complete} if every
idempotent splits. The \emph{idempotent completion}, or \emph{Karoubi
envelope}, $\overline{\mathcal C}$ has as objects the pairs $(X,e)$ with $e$ an
idempotent of $X$; a morphism $(X,e)\to(Y,e')$ is a morphism $f:X\to Y$ with
$f=e'\circ f\circ e$.
\end{definition}

The functor $\mathcal C\to\overline{\mathcal C}$, $X\mapsto(X,\mathrm{id}_X)$,
is fully faithful, and every functor from $\mathcal C$ to an idempotent
complete category factors through it uniquely up to unique isomorphism. In
particular, a fully faithful functor whose target objects are all direct
summands of objects in its image becomes an equivalence after idempotent
completion.

\begin{theorem}[Balmer--Schlichting, \cite{balmer2001idempotent}]
If $\mathcal T$ is a triangulated category, then $\overline{\mathcal T}$
carries a natural triangulated structure for which the canonical functor
$\mathcal T\to\overline{\mathcal T}$ is exact.
\end{theorem}

Let $X$ be a separated Noetherian scheme of finite type over $\mathbf C$, and
write $\Db(X)=\Db(\Coh(X))$. A complex in $\Db(X)$ is \emph{perfect} if it is
locally quasi-isomorphic to a bounded complex of locally free sheaves of
finite rank; perfect complexes form the full triangulated subcategory
$\operatorname{Perf}(X)$. We say that $X$ satisfies $(\mathrm{ELF})$ if it is
separated, Noetherian, of finite Krull dimension, and every coherent sheaf on
$X$ is a quotient of a locally free sheaf of finite rank \cite{Orlov2004}; for
instance, every quasi-projective variety and every affine Noetherian scheme of
finite Krull dimension satisfies $(\mathrm{ELF})$.

\begin{definition}[Orlov, \cite{Orlov2004}]
The \emph{derived category of singularities} of $X$ is the Verdier quotient
\[
        \Db_{\mathrm{sg}}(X):=\frac{\Db(X)}{\operatorname{Perf}(X)}.
\]
\end{definition}

If $X$ is smooth, every bounded coherent complex is perfect and
$\Db_{\mathrm{sg}}(X)=0$; in general $\Db_{\mathrm{sg}}(X)$ records the
contribution of the singular locus.

We use the two-periodic formalism of Eisenbud and Orlov and its dg refinements
\cite{Dyckerhoff2011,eisenbud1980homological,Orlov2004,PolishchukVaintrob2012}.
Let $X$ be a scheme over $\mathbf C$, let $W:X\to\mathbf A^1_{\mathbf C}$ be a
regular function, and let $c\in\mathbf C$.

\begin{definition}
A \emph{matrix factorization} of $(X,W-c)$ is a pair of locally free sheaves
of finite rank with maps
\[
        E=\left(E_1 \overset{e_1}{\underset{e_0}{\rightleftarrows}} E_0\right),
        \qquad
        e_1e_0=(W-c)\mathrm{id}_{E_0},
        \qquad
        e_0e_1=(W-c)\mathrm{id}_{E_1}.
\]
Matrix factorizations form a $\mathbf Z/2$-graded dg category whose morphism
complexes are $\bigoplus_{i,j\in\mathbf Z/2}\operatorname{Hom}(E_i,F_j)$ with
differential $\phi\mapsto d_F\circ\phi-(-1)^{|\phi|}\phi\circ d_E$, where
$d_E=e_0+e_1$. Its homotopy category is triangulated, with shift
$E[1]=(E_0\rightleftarrows E_1)$ given by $-e_0,-e_1$ and with the usual cones.
The triangulated category of matrix factorizations $\MF_{c}(X,W)$ is the
quotient of this homotopy category by the thick subcategory generated by
totalizations of acyclic complexes of matrix factorizations, and
\[
        \MF(X,W):=\bigoplus_{c\in\mathbf A^1}\MF_{c}(X,W),
\]
where only singular fibers contribute.
\end{definition}

\begin{theorem}[Orlov, \cite{Orlov2004,Orlov_2011}]
\label{thm:orlov_mf_dsg}
If $X$ is regular and satisfies $(\mathrm{ELF})$, $c\in\mathbf C$, and $W-c$ is flat
near the fiber $X_{c}=W^{-1}(c)$, then
\[
        \MF_{c}(X,W)\simeq \Db_{\mathrm{sg}}(X_{c}).
\]
In particular, if $X_{c}$ is smooth, then $\MF_{c}(X,W)=0$.
\end{theorem}

\subsection{Supported categories and formal completions}
\label{sec:support_mf}
We isolate the part of $\MF_{c}(X,W)$ supported on a closed subscheme and
identify it with a category on the formal completion. This use of support,
Verdier localization, and formal completions follows
\cite{neeman2001triangulated,ORLOV2011206,Orlov_2011,thomason1990higher,verdier1996categories,PolishchukVaintrob2012,Preygel2011,Hirano2017};
the supported quotient below is the category denoted
$\Db_{\mathrm{Sing}}(Y,T)$ by Efimov--Positselski
\cite{EfimovPositselski2015}, see also \cite{Chen2010Orlov,WuXuZhou2025}.

Let $X$ be a Noetherian scheme and let $Y\hookrightarrow X$ be a closed
subscheme with ideal sheaf $\cI\subset\cO_X$. The \emph{formal completion}
$\XhatY$ of $X$ along $Y$ is the formal scheme with underlying space $Y$ and
structure sheaf $\varprojlim_n\cO_X/\cI^n$
\cite{atiyah1969introduction,EGAIII1,stacks-project}.

\begin{definition}
\label{def:supported_derived}
Let $\Coh_Y(X)$ be the category of coherent sheaves on $X$ supported in $Y$,
and let $\Coh_t(\XhatY)$ be the category of coherent sheaves on $\XhatY$
annihilated, locally on $Y$, by a power of $\cI\cO_{\XhatY}$. Put
\[
\begin{aligned}
        \Db_Y(X)&:=\{E\in\Db(X)\mid \Supp\cH^i(E)\subseteq Y\},\\
        \Db_t(\XhatY)&:=\Db\bigl(\Coh_t(\XhatY)\bigr),
\end{aligned}
\]
and $\operatorname{Perf}_Y(X):=\operatorname{Perf}(X)\cap\Db_Y(X)$.
\end{definition}

\begin{theorem}[Formal torsion equivalence, {\cite[Lemma~2.1 and Proposition~2.8]{ORLOV2011206}}]
\label{thm:formal_torsion_equiv}
The completion functor induces an equivalence of abelian categories
\[
        \Coh_Y(X)\simeq \Coh_t(\XhatY).
\]
Since $\Db(\Coh_Y(X))\simeq\Db_Y(X)$ \cite[Lemma~2.1]{ORLOV2011206}, it
induces an equivalence of triangulated categories
\[
        \Db_Y(X)\simeq \Db_t(\XhatY).
\]
\end{theorem}

\begin{definition}[Perfect complexes with torsion]
\label{def:formal_perfect_torsion}
Assume that $X$ satisfies $(\mathrm{ELF})$ (separated, Noetherian, of
finite Krull dimension, with enough locally free sheaves; for instance, $X$
smooth and quasi-projective). Under the equivalence of
Theorem~\ref{thm:formal_torsion_equiv}, define
$\operatorname{Perf}_t(\XhatY)$ to be the essential image of
$\operatorname{Perf}_Y(X)$. By Orlov's intrinsic characterization
\cite[Lemma~2.4]{ORLOV2011206}, this subcategory is determined inside the
torsion derived category and does not depend on the chosen algebraic
presentation of the formal completion.
\end{definition}

\begin{definition}
\label{def:supported_mf}
Let $X$ be a regular $\mathbf C$-scheme, $W:X\to\mathbf A^1_{\mathbf C}$ a flat
morphism, $c\in\mathbf C$, and $Z\subset X$ a closed subscheme. The
\emph{supported} category of
matrix factorizations is
\[
    \MF^{Z}_{c}(X,W)=\frac{\Db_{Z\cap W^{-1}(c)}(W^{-1}(c))}{\Perf_{Z\cap W^{-1}(c)}(W^{-1}(c))}.
\]
\end{definition}

\begin{proposition}[Disjoint supported components, {\cite{eladji-formal-completions}; cf.\ \cite[Lemma~2.6 and Proposition~2.7]{ORLOV2011206}}]\label{prop:disjoint_supports}
Let $X$ be a regular $\mathbf C$-scheme satisfying $(\mathrm{ELF})$, let
$W:X\to\mathbf A^1_{\mathbf C}$ be a flat morphism, fix $c\in\mathbf C$,
and set $Y=W^{-1}(c)$. Let
\[
S=\coprod_{\alpha=1}^m Z_\alpha\subset Y
\]
be a finite disjoint union of closed subsets. Then
\[
\MF^S_{c}(X,W)
\simeq
\bigoplus_{\alpha=1}^m \MF^{Z_\alpha}_{c}(X,W).
\]
If $\operatorname{Sing}(Y)\subseteq S$ set-theoretically, then
\[
\overline{\MF_{c}(X,W)}
\simeq
\bigoplus_{\alpha=1}^m
\overline{\MF^{Z_\alpha}_{c}(X,W)}.
\]
\end{proposition}

\begin{lemma}[Supported reduction to the singular locus, {\cite{eladji-formal-completions}; cf.\ \cite[Lemmas~2.2 and~2.6]{ORLOV2011206}}]
\label{lem:supported_reduction_singular}
Let $Y$ be a separated scheme of finite type over $\mathbf C$ satisfying
$(\mathrm{ELF})$, let $T\subset Y$ be a closed subset, and put
$R=T\cap\operatorname{Sing}(Y)$. Then $R$ is closed, and the natural functor
\[
\frac{\Db_R(\operatorname{coh}Y)}{\operatorname{Perf}_R(Y)}
\longrightarrow
\frac{\Db_T(\operatorname{coh}Y)}{\operatorname{Perf}_T(Y)}
\]
is fully faithful and dense. Equivalently, every object of the target is a
direct summand of an object in the source. In particular, the idempotent
completions of these categories are equivalent.
\end{lemma}

For applications of the formal-completion results below one should use the
reduced support of the singular locus, or a smooth reduced closed support
containing it: for a fiber with local equation $u^n=0$, $n\geq3$, the
scheme-theoretic singular locus $u^{n-1}=0$ is nonreduced.
Proposition~\ref{prop:disjoint_supports} applies only to genuinely disjoint
closed components; a stratification by punctured curves and their
intersection points does not produce a direct-sum decomposition.

\begin{definition}
\label{def:formal_mf}
Let $X$ be a smooth variety, $W:X\to\mathbf A^1$ a flat morphism,
$c\in\mathbf C$, $Y=W^{-1}(c)$, and $Z\hookrightarrow X$ a closed embedding,
with formal completion $\mathfrak X_Z$ and induced potential $\widehat W$. The
torsion and the unrestricted formal categories of matrix factorizations are
\[
\MF_{c}^t(\mathfrak{X}_{Z},\widehat{W})
:=
\frac{\Db_t(\widehat{W}^{-1}(c))}{\operatorname{Perf}_t(\widehat{W}^{-1}(c))},
\qquad
\MF_{c}(\mathfrak X_Z,\widehat W)
:=
\frac{\Db(\operatorname{coh}\widehat W^{-1}(c))}
{\operatorname{Perf}(\widehat W^{-1}(c))},
\]
where a perfect complex on the formal fiber is one locally quasi-isomorphic to
a bounded complex of finite-rank locally free modules. The completion of an
object of $\operatorname{Perf}_{Z\cap Y}(Y)$ is perfect in this sense, so the
inclusion of torsion complexes induces an exact functor
\[
\iota_Z:
\MF^t_{c}(\mathfrak X_Z,\widehat W)
\longrightarrow
\MF_{c}(\mathfrak X_Z,\widehat W).
\]
\end{definition}

\begin{remark}[Meaning of the formal notation]
\label{rem:formal_mf_meaning}
Both categories are, by convention, singularity quotients of the formal fiber;
Orlov's scheme-theoretic theorem is not applied directly to a formal scheme. If
the formal fiber is affine, $\operatorname{Spf}B$ for a complete Noetherian
ring $B$, the unrestricted category is
$\Db_{\mathrm{sg}}(\operatorname{Spec}B)=\Db(\operatorname{mod}B)/\operatorname{Perf}(B)$
and the torsion category is the corresponding quotient supported on the ideal
of definition. Thus every use of Orlov's density results is made on
$\operatorname{Spec}B$, while $\operatorname{Spf}B$ records the chosen formal
neighborhood.
\end{remark}

\begin{corollary}[Supported formal-local principle, {\cite{eladji-formal-completions}; cf.\ \cite[Lemma~2.4 and Corollary~2.9]{ORLOV2011206}}]
\label{cor:supported_formal_local}
Let $Y$ and $Y'$ be separated schemes of finite type over $\mathbf C$
satisfying $(\mathrm{ELF})$, and let $T\subset Y$ and $T'\subset Y'$ be closed
subsets. Put
\[
R=T\cap\operatorname{Sing}(Y),
\qquad
R'=T'\cap\operatorname{Sing}(Y').
\]
If the formal completions $\widehat Y_R$ and $\widehat{Y'}_{R'}$ are
isomorphic, then
\[
\overline{
\frac{\Db_T(\operatorname{coh}Y)}{\operatorname{Perf}_T(Y)}}
\cong
\overline{
\frac{\Db_{T'}(\operatorname{coh}Y')}{\operatorname{Perf}_{T'}(Y')}}.
\]
\end{corollary}

\begin{proposition}[Supported formal excision, {\cite{eladji-formal-completions}; cf.\ \cite[Lemma~2.1 and Proposition~2.8]{ORLOV2011206}}]
\label{prop:supported_formal_excision}
Let $X$ be a smooth quasi-projective variety over $\mathbf C$, let
$W:X\to\mathbf A^1_{\mathbf C}$ be flat, fix $c\in\mathbf C$, and put
$Y=W^{-1}(c)$. For any closed embedding $Z\hookrightarrow X$, let
$T=Z\cap Y$ and let $\mathfrak X_Z$ be the formal completion of $X$ along
$Z$. Then completion induces an equivalence
\[
\MF^Z_{c}(X,W)
\xrightarrow{\sim}
\MF^t_{c}(\mathfrak X_Z,\widehat W).
\]
No smoothness assumption on $Z$, affineness assumption on the formal fiber, or
condition on the singular locus of the completed fiber is required.
\end{proposition}

\begin{lemma}[Affine formal generation
{\cite[Lemma~2.6 and Proposition~2.7]{ORLOV2011206};
\cite[Proposition~1.2 and Corollary~2.4]{Chen2010Orlov};
cf.\ \cite[Proposition~4.1.6]{Preygel2011}}]
\label{lem:affine_formal_generation}
Let $B$ be a Noetherian ring of finite Krull dimension, complete with respect
to an ideal $J$. Assume that $B$ is excellent and that
\[
\operatorname{Sing}(\operatorname{Spec}B)\subseteq V(J).
\]
Then the natural exact functor
\[
\frac{\Db_{J\text{-}\mathrm{tor}}(B)}
{\operatorname{Perf}_{J\text{-}\mathrm{tor}}(B)}
\longrightarrow
\frac{\Db(\operatorname{mod}B)}{\operatorname{Perf}(B)}
\]
is fully faithful, and every object of the target is a direct summand of an
object in its essential image.
\end{lemma}

Here $\operatorname{Spec}B$ is Noetherian, affine and of finite Krull
dimension, so Orlov's condition $(\mathrm{ELF})$ holds. Full faithfulness is
\cite[Lemma~2.6]{ORLOV2011206}, for any closed subset. The statement on
summands is \cite[Proposition~2.7]{ORLOV2011206} when
$V(J)=\operatorname{Sing}(\operatorname{Spec}B)$, and in general, for
$\operatorname{Sing}(\operatorname{Spec}B)\subseteq V(J)$, it follows from
\cite[Proposition~1.2 and Corollary~2.4]{Chen2010Orlov}, since
$\Db_{J\text{-}\mathrm{tor}}(B)$ is the thick closure of the finitely
generated $J$-torsion modules.

\begin{theorem}[Upgrade to the unrestricted formal category, {\cite{eladji-formal-completions}}]\label{thm:general_formal}
Let $X$ be a smooth quasi-projective variety over $\mathbf C$, let
$W:X\to\mathbf A^1_{\mathbf C}$ be a flat potential, fix $c\in\mathbf C$,
and put $Y=W^{-1}(c)$. Let
$Z\hookrightarrow X$ be a closed embedding and let $\mathfrak X_Z$ be
the formal completion of $X$ along $Z$, with induced potential $\widehat W$.
Assume that the formal fiber is affine,
\[
\widehat W^{-1}(c)=\operatorname{Spf}B,
\]
where $B$ is an excellent Noetherian ring of finite Krull dimension that is
$J$-adically complete, and where
$J\subset B$ is the ideal of definition induced by the ideal of
$T=Z\cap Y$ in $Y$. Assume that
\[
\operatorname{Sing}(\operatorname{Spec}B)\subseteq V(J).
\]
Then
\[
\overline{\MF^Z_{c}(X,W)}
\cong
\overline{\MF_{c}(\mathfrak X_Z,\widehat W)}.
\]
If, moreover, $\operatorname{Sing}(Y)\subseteq Z\cap Y$, then
\[
\overline{\MF_{c}(X,W)}
\cong
\overline{\MF_{c}(\mathfrak X_Z,\widehat W)}.
\]
\end{theorem}

The hypothesis $\operatorname{Sing}(\operatorname{Spec}B)\subseteq V(J)$
cannot be omitted in general, and every application of
Theorem~\ref{thm:general_formal} below verifies it for the completed fiber in
question; without it, the justified conclusion is the torsion category.

\subsection{Contact equivalence and local models}
\label{sec:mather_yau}

\begin{definition}
Let $f,g\in \mathbf{C}\{x_1,\dotsc,x_n\}$. We say that $f$ and $g$ are
\textbf{contact equivalent}, denoted by $f\overset{\mathcal K}{\sim}g$, if there exists
an automorphism $\phi\in \mathrm{Aut}(\mathbf{C}\{x_1,\dotsc,x_n\})$ and a unit
$u\in \mathbf{C}\{x_1,\dotsc,x_n\}^*$ such that $f=u\cdot \phi (g)$. The same
definition is used for formal power series, and, along a closed subset, for
functions on a formal neighborhood (with an automorphism of the formal
neighborhood and a unit on it); Step~2 of the proof of
Theorem~\ref{thm:supported-ts-comparison} spells out the version used there.
\end{definition}

This relation preserves the hypersurface singularity defined by the potential,
up to coordinate change and multiplication by a unit
\cite{arnold1985singularities,greuel2007introduction}, and matrix
factorizations are insensitive to it \cite{Dyckerhoff2011,Orlov2004}. In the
supported setting this takes the following form.

\begin{corollary}[Supported contact invariance, {\cite{eladji-formal-completions}}]\label{cor:supported_contact}
For $i=1,2$, let $X_i$ be a smooth quasi-projective variety over $\mathbf C$,
let $W_i:X_i\to\mathbf A^1_{\mathbf C}$ be flat, put
$Y_i=W_i^{-1}(c_i)$, and let $Z_i\subset X_i$ be a closed reduced support.
Suppose that there are an isomorphism of formal schemes
\[
\phi:\widehat{X_1}_{Z_1}\xrightarrow{\sim}\widehat{X_2}_{Z_2}
\]
and a unit $U\in\Gamma(\widehat{X_1}_{Z_1},\mathcal O^*)$ such that
\[
\phi^*(\widehat W_2-c_2)=U(\widehat W_1-c_1).
\]
Then
\[
\overline{\MF^{Z_1}_{c_1}(X_1,W_1)}
\simeq
\overline{\MF^{Z_2}_{c_2}(X_2,W_2)}.
\]
\end{corollary}

\begin{definition}[Quadratic local categories]\label{def:quadratic_categories}
For a nondegenerate quadratic form of rank $r$ over $\mathbf C$, write
\[
\MorseCat{r}:=\operatorname{Perf}_{\mathbf Z/2}(\Cliff_r)
\]
for the two-periodic category of finite-dimensional supermodules over its
complex Clifford algebra \cite{BuchweitzEisenbudHerzog1987,KuznetsovQuadric2008}.
\end{definition}

\begin{proposition}[Morse contributions, {\cite{eladji-formal-completions}; cf.\ \cite{BuchweitzEisenbudHerzog1987,KapustinRozanskySaulina2009,TelemanMorseBott}}]
\label{prop:morse_bott_clifford}
An isolated nondegenerate critical point in an ambient space of dimension $r$
contributes $\MorseCat{r}$.
\end{proposition}

Kn\"orrer periodicity removes a hyperbolic pair, $\MF(f)\simeq\MF(f+xy)$
\cite{knorrer1987cohen}. A single quadratic variable is instead encoded by the
rank-one Clifford factor $\MorseCat{1}$ and cannot in general be replaced by a
shift. The graded Clifford algebra of an orthogonal sum is the graded tensor
product, so $\MorseCat{r}\widehat\otimes\MorseCat{s}\simeq\MorseCat{r+s}$, and
over $\mathbf C$ graded Clifford periodicity gives
$\MorseCat{r+2}\simeq\MorseCat{r}$.

\begin{definition}[The periodic $A$-type category]\label{def:periodic_A_type}
Let $Z$ be a smooth variety and put
\[
Z^{(n)}=\operatorname{Spec}_Z(\mathcal O_Z[u]/(u^n)).
\]
We define
\[
\Aper{Z}{n-1}:=\overline{\Db_{\mathrm{sg}}(Z^{(n)})}.
\]
When a formal line coordinate $u$ has been fixed, this is the idempotent
completion of the two-periodic matrix-factorization category of the formal
potential $u^n$ over $Z$ (Remark~\ref{rem:formal_mf_meaning}). If the
completed potential is $au^n$ for a global unit $a$, contact multiplication by
$a^{-1}$ identifies it with $u^n$.
\end{definition}

\section{Thom--Sebastiani Sum for Fiber Products of Matrix Factorizations}
\label{sec:ts-fiber}
This section compares the category of the restricted potential on a fiber
product with the category of the ambient potential supported on it
(\S\ref{subsec:lagrange}), describes the decomposition under Kn\"orrer
periodicity, and specializes to the gluing functor
(\S\ref{subsec:gluing-functor-general}).

Let $X$, $Y$, and $Z$ be schemes over $\mathbf{C}$, with morphisms
$\varphi_X:X\to Z$ and $\varphi_Y:Y\to Z$. Let
$f:X\to\mathbf{A}^1_{\mathbf{C}}$ and
$g:Y\to\mathbf{A}^1_{\mathbf{C}}$ be regular functions. Write
$\pi_X$ and $\pi_Y$ for the projections from $X\times Y$ and
$p_X$ and $p_Y$ for the projections from the fiber product
$X\times_ZY$. The diagram below also displays the canonical map
$h:X\times_ZY\to X\times Y$.

\[
\begin{tikzcd}
&& {\mathbf{A}^1_{\mathbf{C}}} && \\
&& {X\times Y} \\
X && {X\times_{Z}Y} && Y \\
&& Z
\arrow["{f\boxplus g}", from=2-3, to=1-3]
\arrow["{\pi_{X}}"', from=2-3, to=3-1]
\arrow["{\pi_{Y}}", from=2-3, to=3-5]
\arrow["f", bend left=15, from=3-1, to=1-3]
\arrow["\varphi_X"', from=3-1, to=4-3]
\arrow["{\exists! h}", from=3-3, to=2-3]
\arrow["{p_{X}}"', from=3-3, to=3-1]
\arrow["{p_{Y}}", from=3-3, to=3-5]
\arrow["g"', bend right=15, from=3-5, to=1-3]
\arrow["\varphi_Y", from=3-5, to=4-3]
\end{tikzcd}
\]

The Thom--Sebastiani potential on $X\times Y$ is
\[
f\boxplus g := f\circ\pi_X+g\circ\pi_Y,
\]
where the addition is the usual addition on $\mathbf{A}^1_{\mathbf{C}}$.
On the fiber product, define the relative Thom--Sebastiani potential by
\[
f\boxplus_Z g := f\circ p_X+g\circ p_Y = h^*(f\boxplus g).
\]
Here we compose the projections $p_X$ and $p_Y$ with $f$ and $g$,
respectively, then apply the addition morphism
$+\colon\mathbf{A}^1_{\mathbf{C}}\times\mathbf{A}^1_{\mathbf{C}}\to
\mathbf{A}^1_{\mathbf{C}}$.
The map $h$ is the base change of the diagonal
$\Delta_Z:Z\to Z\times Z$ along
$\varphi_X\times\varphi_Y:X\times Y\to Z\times Z$. Consequently, $h$ is a
closed immersion whenever $Z$ is separated over $\mathbf{C}$; in
particular, this holds for varieties in the usual separated convention
\cite[Tag 01KR]{stacks-project}. If $Z$ is smooth and separated, its diagonal is a
regular closed immersion \cite[Tag 0FDP]{stacks-project}, but smoothness
of $Z$ alone does not guarantee that $X\times_ZY$ is smooth. Thus a
smooth separated $\mathbf{C}$-variety is a natural choice for $Z$;
projectivity is not required, and transversality (or a smooth structure
map) is still needed for smoothness of the fiber product.

Assume now that $X$, $Y$, and $Z$ are smooth varieties over $\mathbf{C}$.
A sufficient condition for $X\times_ZY$ to be smooth is that $\varphi_X$
and $\varphi_Y$ be transverse: for every $(x,y)$ with
$\varphi_X(x)=\varphi_Y(y)=z$, the map
\[
d\varphi_X|_x-d\varphi_Y|_y:T_xX\oplus T_yY\longrightarrow T_zZ
\]
is surjective. Then the fiber product is smooth of the expected
dimension $\dim X+\dim Y-\dim Z$, and $h$ is a regular embedding.
A stronger, often convenient sufficient condition is that either
$\varphi_X$ or $\varphi_Y$ be smooth. For example, if $\varphi_X$ is smooth,
then $p_Y$ is its base change and is smooth; since $Y$ is smooth over
$\mathbf{C}$, so is $X\times_ZY$ \cite[Tags 01VB and 01VA]{stacks-project}.

The smoothness assumption on $Z$ cannot replace transversality. For
example, if $X=Y=Z=\mathbf{A}^1_{\mathbf{C}}$ and both maps are given by
squaring, then $X\times_ZY$ is the singular curve
$V(x^2-y^2)\subset\mathbf{A}^2_{\mathbf{C}}$.

The formal-local comparison used below holds after idempotent completion
\cite[Corollary~3.8]{eladji-formal-completions}: it gives a fully faithful
functor that is dense up to direct summands (Lemma~3.9 of the same paper),
which becomes an equivalence only after idempotents are split
(\S\ref{sec:matrix_factorizations}). This is why the statements below are
formulated with overlines.

\subsection{Lagrange multipliers and a decomposition}
\label{subsec:lagrange}
The critical points of the restricted potential split according to their
Lagrange multipliers, and only those with vanishing multiplier are seen by
the ambient potential.

\begin{lemma}[Lagrange criterion]
\label{lem:lagrange}
Let $X$, $Y$, $Z$ be smooth, let $T=X\times_ZY$ be smooth with $h$ a regular
closed immersion of codimension $n=\dim Z$, and let $p=(x,y)\in T$ lie over
$z=\varphi_X(x)=\varphi_Y(y)$. Then $p$ is a critical point of
$V=f\boxplus_Zg$ if and only if there is $\lambda\in T^*_zZ$ with
\[
df(x)=\lambda\circ d\varphi_X(x),\qquad dg(y)=-\lambda\circ d\varphi_Y(y),
\]
and such a $\lambda=\lambda(p)$, the \emph{Lagrange multiplier} of $p$, is
unique. Moreover $h(p)$ is a critical point of $W=f\boxplus g$ if and only
if $\lambda(p)=0$, that is, if and only if $x\in\CritLoc(f)$ and
$y\in\CritLoc(g)$.
\end{lemma}

\begin{proof}
The subvariety $h(T)$ is the preimage of the diagonal under
$\varphi_X\times\varphi_Y$. Since $T$ is smooth and $h$ is regular of
codimension $n$, the map $d\varphi_X(x)-d\varphi_Y(y):T_xX\oplus T_yY\to
T_zZ$ is surjective with kernel $T_pT$, so the conormal space of $h(T)$ at
$h(p)$ is the image of the injective map $T^*_zZ\to T^*_xX\oplus T^*_yY$,
$\lambda\mapsto(\lambda\circ d\varphi_X(x),-\lambda\circ d\varphi_Y(y))$.
The point $p$ is critical for $V=W\circ h$ exactly when
$dW(h(p))=(df(x),dg(y))$ vanishes on $T_pT$, that is, lies in the conormal
space; this gives $\lambda$, unique by injectivity. Finally $h(p)$ is
critical for $W$ exactly when $(df(x),dg(y))=0$, which, by injectivity, is
$\lambda(p)=0$.
\end{proof}

For instance, for $X=\mathbf A^2_{x,u}$, $Y$ a point, $Z=\mathbf A^1$,
$\varphi_X=u$, $\varphi_Y=0$ and $f=x^2(x-1)^2+xu$, one has $T=\{u=0\}$ and
$V=x^2(x-1)^2$, whose critical points on $V^{-1}(0)$ are $x=0$ and $x=1$;
their multipliers are $\lambda=\partial_uf=x$, that is, $0$ and $1$. So both
kinds occur in the same fiber.

In the rest of the section we use the following notation. Let
$T=X\times_ZY$, $W=f\boxplus g$, and $V=f\boxplus_Z g$, and put
$F=h(T)\subset X\times Y$ and $W_F=W|_F$, so that $h$ identifies $(T,V)$
with $(F,W_F)$. Fix $c\in\mathbf{C}$ and set $F_V=V^{-1}(c)$,
$F_W=W^{-1}(c)$, $S=h(F_V)=F\cap F_W$, and
\[
R=\Sing(F_V),\qquad
C_0=\{p\in R:\lambda(p)=0\},\qquad L=\{p\in R:\lambda(p)\neq0\},
\]
with their reduced structures. The set $C_0=R\cap h^{-1}(\Sing F_W)$ is
always closed in $R$; we say that \emph{the multiplier separates $R$} if it
is also open, so that $C_0$ and $L$ are both closed (for instance, if $R$ is
finite).

\begin{proposition}[Decomposition by the Lagrange multiplier]
\label{prop:lagrange-decomposition}
Let $X$, $Y$, $T$ be smooth and quasi-projective over $\mathbf C$, let $W$
and $V$ be flat, let $Z$ be smooth of pure dimension $n\geq1$, and let $h$ be
a regular closed immersion of codimension $n$. Suppose that the multiplier
separates $R$. Then:
\begin{enumerate}[label=(\alph*)]
\item $\overline{\MF_c(F,W_F)}\simeq\overline{\MF_c^{C_0}(F,W_F)}\oplus
\overline{\MF_c^{L}(F,W_F)}$;
\item $S\cap\Sing(F_W)=h(C_0)$;
\item pushforward along $h$ induces an exact functor
\[
\widetilde{Rh_*}:\MF_c(F,W_F)\longrightarrow\MF_c^{F}(X\times Y,W),
\]
which vanishes on $\MF_c^{L}(F,W_F)$.
\end{enumerate}
\end{proposition}

\begin{proof}
(a) $C_0$ and $L$ are disjoint closed subsets of $F_V$ whose union is
$\Sing(F_V)$, so Proposition~\ref{prop:disjoint_supports}, applied to
$(T,V)$, gives the decomposition.

(b) Since $W$ is flat on the smooth variety $X\times Y$, the hypersurface
$F_W$ is singular exactly at the critical points of $W$ in it. A point
$h(q)$ with $q\in F_V$ is critical for $W$ only if $q$ is critical for
$V=W\circ h$, and then, by Lemma~\ref{lem:lagrange}, exactly when
$\lambda(q)=0$.

(c) By Theorem~\ref{thm:orlov_mf_dsg},
$\MF_c(F,W_F)\simeq\MF_c(T,V)\simeq\Db_{\mathrm{sg}}(F_V)$, and by
definition $\MF_c^F(X\times Y,W)=\Db_S(F_W)/\Perf_S(F_W)$. Since
$W\circ h=V$, the scheme-theoretic preimage $h^{-1}(F_W)$ is $F_V$, so $h$
restricts to a closed immersion $j:F_V\to F_W$ with image $S$. Locally on
$X\times Y$, $h(T)$ is cut out by a regular sequence $s_1,\ldots,s_n$ (the
pullbacks of local equations of the diagonal of the smooth variety $Z$), and
$F_V$ is cut out in $F_W$ by the same functions. At a point of $F_V$ the
local ring of $F_W$ is Cohen--Macaulay, as a hypersurface in a smooth
variety, and its dimension exceeds that of the local ring of $F_V$ by $n$,
since $h$ is regular of codimension $n$ and $V-c$, $W-c$ are
nonzerodivisors by flatness. Hence $s_1,\ldots,s_n$ is a regular sequence on
$F_W$, and $j$ is a regular immersion. Thus $j_*$ sends coherent complexes
to complexes supported on $S$, and sends perfect complexes to perfect ones,
since locally $j_*\mathcal O_{F_V}$ is resolved by the Koszul complex of
$s$. So $j_*$ induces the exact functor $\widetilde{Rh_*}$.

An object of $\MF_c^L(F,W_F)$ is represented by a complex $E$ supported in
$L$. By (b), $F_W$ is regular at every point of $h(L)$, where $j_*E$ is
therefore perfect; away from $h(L)$, $j_*E$ vanishes. Hence $\widetilde{Rh_*}E=j_*E$ is
perfect and zero in $\MF_c^F(X\times Y,W)$; by exactness this persists after
idempotent completion.
\end{proof}

\begin{theorem}[Thom--Sebastiani comparison with a separated normal potential]
\label{thm:supported-ts-comparison}
In the notation above, assume the following.
\begin{enumerate}[label=(\roman*)]
\item The hypotheses of Proposition~\ref{prop:lagrange-decomposition} hold:
$X$, $Y$ and $T$ are smooth and quasi-projective over $\mathbf C$, $W$ and
$V$ are flat, $Z$ is smooth of pure dimension $n\geq1$, the canonical map
$h:T\to X\times Y$ is a regular closed immersion of codimension $n$, and the
multiplier separates $R$.
\item The normal potential separates along $h(C_0)$: there are formal normal
coordinates $u=(u_1,\ldots,u_n)$ to $F$ along $h(C_0)$ and a contact
equivalence, preserving the zero section $F=\{u=0\}$,
\[
\widehat W-c\ \overset{\mathcal K}{\sim}\ (\widehat V-c)+U(u_1,\ldots,u_n),
\]
where $U\in(u_1,\ldots,u_n)^2$ has an isolated critical point at the origin.
\end{enumerate}
Let $k_U=\mathbf C[[u_1,\ldots,u_n]]/(u_1,\ldots,u_n)$ be the residue field,
viewed as an object of $\MF_0(\operatorname{Spf}\mathbf C[[u_1,\ldots,u_n]],U)$,
and let $A_U$ be its $\mathbf Z/2$-graded dg endomorphism algebra, so that
$\overline{\MF_0(\operatorname{Spf}\mathbf C[[u_1,\ldots,u_n]],U)}\simeq
\Perf_{\mathbf Z/2}(A_U)$ is the category of the normal potential at its
critical value $0$. Then, after idempotent completion:
\begin{enumerate}[label=(\alph*)]
\item \emph{(The supported category.)} There is an equivalence
\[
\overline{\MF_c^{F}(X\times Y,W)}
\simeq
\overline{\MF_c^{C_0}(F,W_F)\widehat\otimes_{\mathbf C}
\Perf_{\mathbf Z/2}(A_U)},
\]
where $\widehat\otimes_{\mathbf C}$ denotes the $\mathbf Z/2$-graded dg
tensor product.
\item \emph{(The pushforward.)} Under this equivalence, the functor
$\widetilde{Rh_*}$ of Proposition~\ref{prop:lagrange-decomposition}(c) is
\[
E\longmapsto\psi^*E\boxtimes k_U\qquad\text{on }\MF_c^{C_0}(F,W_F),
\]
for an autoequivalence $\psi^*$ of $\MF_c^{C_0}(F,W_F)$ induced by the
contact equivalence of~(ii), and it vanishes on $\MF_c^{L}(F,W_F)$.
\item \emph{(No other critical points.)} If every critical point of $V$ on
$F_V$ is critical for $W$, that is $C_0=R$, then the first factor in~(a) is
$\overline{\MF_c(F,W_F)}$.
\end{enumerate}
\end{theorem}

If $U$ is a nondegenerate quadratic form, then $A_U$ is formal with
cohomology $\Cliff_n$, and the normal factor is $\MorseCat{n}$
(Corollary~\ref{cor:lagrange-decomposition}); this is the case of the gluing
at common Morse points (Theorem~\ref{thm:gluing-general}(d)). Even when
$C_0=R$, as in
Example~\ref{ex:toric-p1p1}, $\widetilde{Rh_*}$ is not an
equivalence when $\MF_c(F,W_F)\neq0$, since morphisms between pure tensors
in the dg tensor product are tensor products of morphisms, so that
$\operatorname{End}(\psi^*E\boxtimes k_U)\simeq\operatorname{End}(E)\otimes A_U$,
and $\dim\Cliff_1=2$. No hypothesis on the formal completions is needed:
Step~2 works with torsion categories, for which
Proposition~\ref{prop:supported_formal_excision} needs no hypothesis.

\begin{proof}
\emph{Step 1: reduction to the singular supports.} Put
$R'=S\cap\Sing(F_W)=h(C_0)$ (Proposition~\ref{prop:lagrange-decomposition}(b)).
The functor $\widetilde{Rh_*}$ is
induced by the pushforward $j_*$ along the regular immersion $j:F_V\to F_W$
of the proof of Proposition~\ref{prop:lagrange-decomposition}(c), and $j_*$
maps $\Db_{C_0}(F_V)$ to $\Db_{R'}(F_W)$, since $R'=h(C_0)$. By
Lemma~\ref{lem:supported_reduction_singular}, the inclusion
$\MF_c^{R'}(X\times Y,W)\to\MF_c^{F}(X\times Y,W)$ becomes an equivalence
after idempotent completion, because $S\cap\Sing(F_W)=R'$. By
Proposition~\ref{prop:lagrange-decomposition}(a) and~(c), $\widetilde{Rh_*}$ factors,
after idempotent completion, through the projection onto
$\overline{\MF_c^{C_0}(F,W_F)}$. So it suffices to study the functor
$\MF^{C_0}_c(T,V)\to\MF^{R'}_c(X\times Y,W)$ induced by $j_*$.

\emph{Step 2: an algebraic product model.} Explicitly, (ii) means that
there is an isomorphism of formal neighborhoods
$\widehat{X\times Y}_{h(C_0)}\cong\widehat T_{C_0}\widehat\times_{\mathbf C}
\operatorname{Spf}\mathbf C[[u_1,\ldots,u_n]]$ carrying $F$ to the zero
section $I=(u_1,\ldots,u_n)$ and restricting there to the inverse of the
completion of $h$, a continuous automorphism $\varphi$ of the formal product
with $\varphi^*(I)=I$ (not necessarily fixing the base pointwise), and a unit
$\epsilon$, such that $\varphi^*(\widehat W-c)=\epsilon\bigl(
\operatorname{pr}_T^*(\widehat V-c)+\operatorname{pr}_u^*U\bigr)$, where
$\widehat W$ and $\widehat V$ are the completed potentials. Since $U$ has an isolated
critical point, it is finitely determined: there is an automorphism $\rho$
of $\mathbf C[[u_1,\ldots,u_n]]$ with $U\circ\rho=U_0$ a polynomial,
namely a truncation of the Taylor series of $U$
(the finite determinacy theorem of \cite[\S I.2]{greuel2007introduction} is
stated for convergent series; its proof applies verbatim in
$\mathbf C[[u_1,\ldots,u_n]]$, since it only uses that the Jacobian ideal of
$U$ is primary to the maximal ideal). Since $\rho$ fixes the maximal ideal,
it fixes $k_U$, and composing $\varphi$ with $\mathrm{id}\widehat\times\rho$
we may assume $U=U_0$. Consider the algebraic Landau--Ginzburg pair
$(T\times\mathbf A^n,\ (V-c)\boxplus U_0)$, with the zero section
$j_0:F_V=F_V\times\{0\}\hookrightarrow((V-c)\boxplus U_0)^{-1}(0)$. Its
formal completion along $C_0\times\{0\}$ is the formal product of (ii),
with potential $P=\operatorname{pr}_T^*(\widehat V-c)+U_0$.

By Proposition~\ref{prop:supported_formal_excision}, completion identifies
$\MF_c^{R'}(X\times Y,W)$ with the torsion category of the completed fiber
$\{\widehat W=c\}$ along $R'=h(C_0)$, and
$\MF_0^{C_0\times\{0\}}(T\times\mathbf A^n,(V-c)\boxplus U_0)$ with the
torsion category of $\{P=0\}$ along $C_0\times\{0\}$; likewise
$\MF_c^{C_0}(T,V)$ is identified with the torsion category of
$\{\widehat V=c\}$ along $C_0$. These identifications are given by
completion of coherent sheaves, and they intertwine $j_*$ and $j_{0*}$ with
the pushforwards along the completed immersions, since $j$ and $j_0$ are
finite with $j^{-1}(R')=C_0$ and $j_0^{-1}(C_0\times\{0\})=C_0$. The
automorphism $\varphi$ maps the fiber $\{P=0\}$ isomorphically onto
$\{\widehat W=c\}$, since $\epsilon$ is a unit, and it preserves the zero
section, on which $\widehat W$ restricts to $\widehat V$ by (ii) and $P$
restricts to $\widehat V-c$, because $U_0\in I^2$. Hence $\varphi$ restricts
to an automorphism $\psi$ of the completed fiber $\{\widehat V=c\}$
preserving $C_0$, and $\widehat j\circ\psi=\varphi\circ\widehat j_0$. Since
$\varphi^*(\widehat W-c)=\epsilon P$ with $\epsilon$ a unit, $\varphi^*$
carries the ideal of $\{\widehat W=c\}$ onto that of $\{P=0\}$, so $\varphi$
is an isomorphism of completed fibers carrying $C_0\times\{0\}$ to $R'$,
and $\varphi_*$ is an exact equivalence of the two torsion categories,
already before idempotent completion. Hence
$\widehat j_*=\varphi_*\circ\widehat j_{0*}\circ(\psi^{-1})_*$.
Altogether, the functor induced by $j_*$ on $\MF_c^{C_0}(T,V)$ is identified with
$j_{0*}\circ\psi^*$, where $\psi^*:=(\psi^{-1})_*$ is the autoequivalence
of $\MF_c^{C_0}(T,V)$ induced by $\psi$. All functors used here and below
are induced by exact functors of abelian categories (pushforward,
completion, pullback by an isomorphism), so they lift to the dg enhancements
given by Drinfeld quotients; the statements about dg tensor products are
made at that level.

\emph{Step 3: Thom--Sebastiani.} The zero section factors as
\[
F_V\times\{0\}\hookrightarrow
F_V\times U_0^{-1}(0)\overset{\sigma}{\hookrightarrow}
((V-c)\boxplus U_0)^{-1}(0),
\]
and the first pushforward sends $E$ to $E\boxtimes k_U$. By Preygel's
Thom--Sebastiani theorem with supports \cite[Theorem~4.1.3(ii)]{Preygel2011},
applied to the smooth pairs $(T,V-c)$ and $(\mathbf A^n,U_0)$ with the
closed subsets $C_0\subseteq F_V$ and $\{0\}\subseteq U_0^{-1}(0)$, the
functor refining $(E,N)\mapsto\sigma_*(E\boxtimes N)$ is an equivalence
\[
\overline{\overline{\MF^{C_0}_c(T,V)}\widehat\otimes_{\mathbf C}
\overline{\MF^{\{0\}}_0(\mathbf A^n,U_0)}}
\xrightarrow{\ \sim\ }
\overline{\MF^{C_0\times\{0\}}_0(T\times\mathbf A^n,(V-c)\boxplus U_0)}.
\]
Here Preygel's categories are $\mathbf C((\beta))$-linear with
$\deg\beta=-2$, that is, $2$-periodic; we read them as $\mathbf Z/2$-graded
dg categories, and his supported categories as the idempotent completions of
ours, by \cite[Proposition~3.4.1]{Preygel2011}, whose description of the
kernel (the perfect objects) applies to objects supported in a closed subset
(for supports equal to the whole fibers and without the explicit functor,
see also \cite[Theorem~4.23]{LuntsSchnurer2016}). Therefore
$j_{0*}E=\sigma_*(E\boxtimes k_U)$, which, with Step 2, is the description
of $\widetilde{Rh_*}$ in~(b); its vanishing on $\MF_c^L(F,W_F)$ is
Proposition~\ref{prop:lagrange-decomposition}(c). By Proposition~\ref{prop:supported_formal_excision}
and Lemma~\ref{lem:affine_formal_generation}, applied to the complete local
ring $\mathbf C[[u]]/(U_0)$, identified with $\mathbf C[[u]]/(U)$ by
$\rho$ and singular only at its closed point because the Jacobian ideal of
$U_0$ is primary to the maximal ideal, we get
$\overline{\MF^{\{0\}}_0(\mathbf A^n,U_0)}\simeq
\overline{\MF_0(\operatorname{Spf}\mathbf C[[u_1,\ldots,u_n]],U)}$. Since $U$
has an isolated critical point, $k_U$ generates the latter up to direct
summands \cite[Theorem~4.1 and Corollary~4.12]{Dyckerhoff2011}, so it is
$\Perf_{\mathbf Z/2}(A_U)$ \cite[Theorem~5.2(3)]{Dyckerhoff2011}, the
$2$-periodic form of Keller's theorem \cite[\S3.6]{Keller2006dg}. Combined with Step 1, this
gives the equivalence~(a). For~(c), if $C_0=R$, then
$\overline{\MF_c^{C_0}(F,W_F)}=\overline{\MF_c(F,W_F)}$ by
Lemma~\ref{lem:supported_reduction_singular}.
\end{proof}

When $U$ is quadratic the comparison can be inverted, and together with the
decomposition it describes the whole category of the restricted potential.

\begin{corollary}[The restricted category for a quadratic normal potential]
\label{cor:lagrange-decomposition}
Assume (i) and (ii) of Theorem~\ref{thm:supported-ts-comparison}, and
that $U$ is equivalent to a nondegenerate quadratic form. (With $\varphi$,
$\epsilon$ and $\psi$ as in Step~2 of the proof of
Theorem~\ref{thm:supported-ts-comparison}: by (ii), at
$p\in C_0$ the Hessian of $W$ at $h(\psi(p))$, with $\psi$ the restriction of
$\varphi$ to the zero section, is congruent to
$\epsilon(p,0)(\operatorname{Hess}_pV\oplus\operatorname{Hess}_0U)$;
restricting (ii) to $u=0$ gives $\psi^*(\widehat V-c)=\epsilon|_{u=0}
(\widehat V-c)$, so $\operatorname{Hess}_{\psi(p)}V$ is a nonzero multiple of
$\operatorname{Hess}_pV$, and since nonzero scalars can be absorbed over
$\mathbf C$, $\operatorname{Hess}_{h(p)}W\cong\operatorname{Hess}_pV\oplus
\operatorname{Hess}_0U$ for every $p\in C_0$. So this holds exactly
when $\operatorname{Hess}_{h(p)}W$ and its restriction
$\operatorname{Hess}_pV$ to $T_pT$ have the same corank, for one, or
equivalently every, $p\in C_0$.) Then
\[
\overline{\MF_c^{F}(X\times Y,W)}\simeq
\overline{\MF_c^{C_0}(F,W_F)\widehat\otimes_{\mathbf C}\MorseCat{n}}
\]
and
\[
\overline{\MF_c(F,W_F)}\simeq
\overline{\MF_c^{F}(X\times Y,W)\widehat\otimes_{\mathbf C}\MorseCat{n}}
\ \oplus\ \overline{\MF_c^{L}(F,W_F)}.
\]
\end{corollary}

\begin{proof}
By the formal Morse lemma we may take $U=u_1^2+\cdots+u_n^2$, after a change
of the coordinates $u$ fixing the origin, which fixes $k_U$. Then $A_U$ is
formal with $H^\bullet(A_U)\cong\Cliff_n$
\cite{BuchweitzEisenbudHerzog1987}, \cite[\S5.5]{Dyckerhoff2011}, so
$\Perf_{\mathbf Z/2}(A_U)\simeq\MorseCat{n}$
(Proposition~\ref{prop:morse_bott_clifford}), and
Theorem~\ref{thm:supported-ts-comparison} gives the first equivalence.
Tensoring it with $\MorseCat{n}$ and using
$\MorseCat{n}\widehat\otimes_{\mathbf C}\MorseCat{n}\simeq\MorseCat{2n}\simeq
\MorseCat{0}$, the unit (Section~\ref{sec:mather_yau}), gives
$\overline{\MF_c^{C_0}(F,W_F)}\simeq\overline{\MF_c^F(X\times Y,W)
\widehat\otimes_{\mathbf C}\MorseCat{n}}$. Combined with
Proposition~\ref{prop:lagrange-decomposition}(a), this is the second
equivalence.
\end{proof}

Only the parity of $n$ matters, since $\MorseCat{n+2}\simeq\MorseCat{n}$:
for $n$ even the first summand is $\overline{\MF_c^F(X\times Y,W)}$, and for
$n$ odd it carries the factor $\MorseCat{1}$. The second summand is
invisible to the supported category of $W$. The hypothesis that $U$ be
quadratic cannot be dropped from the second equivalence, which inverts the
first by $\MorseCat{n}\widehat\otimes_{\mathbf C}\MorseCat{n}\simeq\MorseCat{0}$: for a
general $U$, Theorem~\ref{thm:supported-ts-comparison} gives only
$\overline{\MF_c^F(X\times Y,W)}\simeq\overline{\MF_c^{C_0}(F,W_F)
\widehat\otimes_{\mathbf C}\Perf_{\mathbf Z/2}(A_U)}$, and $\Perf_{\mathbf Z/2}(A_U)$
need not be invertible under the tensor product. For example, for
$X=\mathbf A^2_{x,u}$, $Y$ a point, $\varphi_X=u$, $\varphi_Y=0$ and
$f=x^2+u^3$, one has $V=x^2$, $C_0=\{0\}$ and (ii) with $U=u^3$; then
$\MF_0^{C_0}(V)=\MorseCat{1}$ has Hochschild homology of dimension $1$,
while $\MF_0^F(W)\widehat\otimes_{\mathbf C}\MorseCat{1}
\simeq\MF_0(u^3)\widehat\otimes_{\mathbf C}\MorseCat{2}\simeq\MF_0(u^3)$ has Hochschild
homology of dimension $\mu(u^3)=2$ \cite{Dyckerhoff2011}, so the two are
not equivalent. In the example after Lemma~\ref{lem:lagrange}, with $n=1$:
$\MF^{C_0}_0(V)=\MorseCat{1}$ from the Morse point $x=0$; the Hessian of $f$
at the origin, $\left(\begin{smallmatrix}2&1\\1&0\end{smallmatrix}\right)$,
is nondegenerate, although $\partial_u^2f(0)=0$, so
$\MF_0^F(W)=\MorseCat{2}\simeq\MorseCat{0}$ and
$\MorseCat{0}\widehat\otimes_{\mathbf C}\MorseCat{1}=\MorseCat{1}$; and
$\MF_0^L(V)=\MorseCat{1}$ from the Morse point $x=1$, in accordance with
$\MF_0(V)=\MorseCat{1}\oplus\MorseCat{1}$.

Theorem~\ref{thm:supported-ts-comparison} needs hypothesis~(ii) at each
critical value and only sees the summand $\MF_c^{C_0}(F,W_F)$. Hirano's
derived Kn\"orrer periodicity \cite{Hirano2017} gives a statement about all
of $\MF_c(T,V)$, at every critical value, at the price of changing the
ambient potential (Theorem~\ref{thm:global-knorrer}), and it respects the
decomposition by the multiplier (Proposition~\ref{prop:knorrer-lagrange}).

\begin{theorem}[Global Kn\"orrer form, after {\cite[Theorem~4.2]{Hirano2017}}]
\label{thm:global-knorrer}
In the notation above, let $Z$ be $\mathbf A^n$ or the torus
$(\mathbf C^*)^n$, assume that $X$, $Y$ and $T$ are smooth and
quasi-projective over $\mathbf C$, that $h$ is a regular closed immersion of
codimension $n$, and that $V$ is flat. Put
\[
s=(s_1,\ldots,s_n):=\varphi_X\circ\pi_X-\varphi_Y\circ\pi_Y:
X\times Y\longrightarrow\mathbf A^n,
\]
so that $F=h(T)$ is the zero scheme of $s$, and
\[
M=X\times Y\times\mathbf A^n_v,\qquad
\widetilde W=W+\sum_{k=1}^n s_kv_k:\ M\longrightarrow\mathbf A^1 .
\]
Then, for every $c\in\mathbf C$,
\[
\MF_c(T,V)\simeq\MF_c(M,\widetilde W).
\]
\end{theorem}

\begin{proof}
Write $\mathrm D^{\mathrm{coh}}(-,-)$ for Hirano's derived factorization
category. Apply \cite[Theorem~4.2]{Hirano2017} with trivial group and
trivial character, to the smooth quasi-projective variety $X\times Y$, the
trivial bundle $E=\mathcal O^{\oplus n}$, the regular section $s$, whose zero
scheme is $F\cong T$, and the potential $W-c$, whose restriction $V-c$ to $T$
is flat. Then $\mathbf V(E)=M$ and $Q_s=\sum_ks_kv_k$, which gives
\[
\mathrm D^{\mathrm{coh}}(T,V-c)\simeq\mathrm D^{\mathrm{coh}}(M,\widetilde W-c).
\]
With trivial group and character, the category of finite-rank locally free
factorizations of $W-c$ modulo the thick hull of totalizations of short
exact sequences is $\MF_c$ as defined in
Section~\ref{sec:matrix_factorizations}, and on a smooth variety it is
equivalent to the derived factorization category
\cite[Lemma~2.13]{Hirano2017}. Applying this to the smooth varieties $T$ and
$M$, with the flat potentials $V$ and $\widetilde W$ ($\widetilde W$ is
flat by the remark below), gives the theorem.
\end{proof}

For a smooth quasi-projective variety and a flat potential, the derived
factorization category is also the singularity category of the zero fiber
(\cite[Theorem~3.6]{Hirano2017} and the remark after
\cite[Proposition~3.2]{Hirano2017}), in accordance with
Theorem~\ref{thm:orlov_mf_dsg}. The ambient potential
$\widetilde W$ is automatically flat: it is linear and nonconstant in $v$ on
each component of the smooth variety $M$, since the regular section $s$
vanishes identically on no component of $X\times Y$. Smoothness of $T$, on
the other hand, is needed: without it Hirano's theorem still gives
$\mathrm D^{\mathrm{coh}}(T,V-c)\simeq\mathrm D^{\mathrm{coh}}(M,\widetilde W-c)$,
but the left-hand side is then the relative singularity category of
$V^{-1}(c)$ in $T$ rather than $\MF_c(T,V)$.

\begin{proposition}[The Lagrange decomposition under Kn\"orrer periodicity]
\label{prop:knorrer-lagrange}
In the notation of Theorem~\ref{thm:global-knorrer}, fix $c\in\mathbf C$,
let $R=\Sing(F_V)=C_0\sqcup L$ be as in
Proposition~\ref{prop:lagrange-decomposition}, and suppose that the
multiplier separates $R$. Read the multiplier $\lambda(p)\in T^*_{z}Z$ in
$\mathbf C^n$ through the coordinates of $\mathbf A^n$, and put
\[
\gamma:R\longrightarrow M,\qquad \gamma(p)=\bigl(h(p),-\lambda(p)\bigr),
\qquad \Gamma_0=\gamma(C_0),\qquad \Gamma_L=\gamma(L),
\]
so that $\Gamma_0$ lies on the slice $\{v=0\}$ and $\Gamma_L$ off it. Then,
after idempotent completion, the equivalence
$\MF_c(T,V)\simeq\MF_c(M,\widetilde W)$ of Theorem~\ref{thm:global-knorrer}
restricts to equivalences
\[
\overline{\MF_c^{C_0}(T,V)}\simeq\overline{\MF_c^{\Gamma_0}(M,\widetilde W)},
\qquad
\overline{\MF_c^{L}(T,V)}\simeq\overline{\MF_c^{\Gamma_L}(M,\widetilde W)}.
\]
In other words, it carries the decomposition
$\overline{\MF_c(T,V)}\simeq\overline{\MF_c^{C_0}}\oplus\overline{\MF_c^{L}}$
of Proposition~\ref{prop:lagrange-decomposition}(a) (whose proof uses only
that $T$ is smooth and $V$ flat) to the decomposition
$\overline{\MF_c(M,\widetilde W)}\simeq\overline{\MF_c^{\Gamma_0}}\oplus
\overline{\MF_c^{\Gamma_L}}$ by supports.
\end{proposition}

\begin{proof}
The equivalence of Theorem~\ref{thm:global-knorrer} is
$\Xi=i_*\operatorname{pr}^*$, with $\operatorname{pr}:T\times\mathbf A^n_v\to T$
the projection and
$i=h\times\mathrm{id}:T\times\mathbf A^n_v\to M$, composed with the
identifications of \cite[Lemma~2.13 and Theorem~3.6]{Hirano2017}.

The critical points of $\widetilde W$ satisfy
$\partial_v\widetilde W=s=0$ and $dW+\sum_kv_k\,ds_k=0$ along $h(T)$; since
$ds_k=(d\varphi_{X,k},-d\varphi_{Y,k})$, Lemma~\ref{lem:lagrange} identifies
them with the points $\gamma(p)=(h(p),-\lambda(p))$, $p\in R$, and
$\widetilde W(\gamma(p))=W(h(p))=V(p)$. The map $\gamma$ is a morphism on the
reduced scheme $R$ (where an $n\times n$ minor of the matrix of the $ds_k$
is invertible, $\lambda$ is its inverse applied to the corresponding
components of $dW$, and these expressions glue since $\lambda$ is unique) and
a section of $h(R)\times\mathbf A^n\to h(R)$, hence a closed immersion; as
$\lambda=0$ on $C_0$ and $\lambda\neq0$ on $L$, $\Gamma_0$ lies on the slice
and $\Gamma_L$ off it. So $\Sing(\widetilde W^{-1}(c))=\Gamma_0\sqcup
\Gamma_L$ with both parts closed, and Proposition~\ref{prop:disjoint_supports}
gives $\overline{\MF_c(M,\widetilde W)}\simeq\overline{\MF_c^{\Gamma_0}}\oplus
\overline{\MF_c^{\Gamma_L}}$.

The functors $\operatorname{pr}^*$ and $i_*$ are exact and
commute with restriction to open subsets, and so do the identifications of
\cite[Lemma~2.13 and Theorem~3.6]{Hirano2017} with $\MF_c$ and with
singularity categories, since they are induced by inclusions and
totalizations that commute with pullback along open immersions. Hence, for
an open $U\subseteq T$ and $M_U=M\setminus\bigl(h(T\setminus U)\times
\mathbf A^n\bigr)$, $\Xi$ commutes with restriction to $U$ and to $M_U$. Let
$E\in\MF_c^{C_0}(T,V)$ and $U=T\setminus C_0$; then
$M_U=M\setminus(h(C_0)\times\mathbf A^n)$ is an open neighborhood of
$\Gamma_L\subseteq h(L)\times\mathbf A^n$, and $\Xi(E)|_{M_U}=0$. Write
$\Xi(E)\cong A_0\oplus A_L$ according to the decomposition above; $A_L|_{M_U}$
is a summand of $\Xi(E)|_{M_U}=0$, so $A_L$ vanishes, because an object supported
in a closed $K$ that vanishes on an open neighborhood of $K$ is zero: the
supported category depends only on a neighborhood of $K$
(Proposition~\ref{prop:supported_formal_excision}) and embeds fully
faithfully in $\MF_c$ \cite[Lemma~2.6]{ORLOV2011206}. Every object of
$\overline{\MF_c^{C_0}(T,V)}$ is a summand of some such $E$, so its image is a
summand of $\Xi(E)\cong A_0$, and $\overline{\MF_c^{\Gamma_0}}$ is closed
under summands as an orthogonal summand; thus $\Xi$ maps
$\overline{\MF_c^{C_0}(T,V)}$ into $\overline{\MF_c^{\Gamma_0}}$, and in the
same way, with $U=T\setminus L$, $\overline{\MF_c^{L}(T,V)}$ into
$\overline{\MF_c^{\Gamma_L}}$.

An equivalence $A_1\oplus A_2\to B_1\oplus B_2$ of
additive categories mapping $A_\alpha$ into $B_\alpha$ restricts to
equivalences $A_\alpha\simeq B_\alpha$: it is fully faithful on each
$A_\alpha$, and if $b\in B_1$ is $\Xi(a_1\oplus a_2)$, then $\Xi(a_2)$ is
a summand of $b$ lying in $B_2$, hence zero. Applied to the decompositions of
Proposition~\ref{prop:lagrange-decomposition}(a) and above, this gives the
proposition.
\end{proof}

\begin{remark}[Comparison with Theorem~\ref{thm:supported-ts-comparison}]
\label{rem:knorrer-vs-ts}
Theorem~\ref{thm:global-knorrer} holds at every critical value of $V$,
including values at which $V$ has critical points that are not critical for
$W$, or positive-dimensional critical loci. It does not remove
hypothesis~(ii) from
Theorem~\ref{thm:supported-ts-comparison} itself: the two theorems describe
different ambient categories, the supported category of $W$ on $X\times Y$
in Theorem~\ref{thm:supported-ts-comparison}, and the category of
$W+\sum_ks_kv_k$ on $X\times Y\times\mathbf A^n$ here. The second explains
why the extra variables make (ii) automatic. Suppose that near $T$ there
is a retraction $r$ onto $T$ such that $(r,t)$, with $t_k=s_k$, is a product
chart; this holds formally along $C_0$ under the product isomorphism of
hypothesis~(ii), and globally for the gluing of
\S\ref{subsec:gluing-functor-general}, with the retraction $r$ defined
there and $t=s=\kappa y-y'$. Put $\widetilde V=V\circ r$. Then $W-\widetilde V$ lies in
$(t_1,\ldots,t_n)$, say $W=\widetilde V+\sum_kt_ka_k$, and the translation
$v_k'=v_k+a_k$, which does not change $t$, gives
\[
W+\sum_kt_kv_k=\widetilde V+\sum_kt_kv_k'.
\]
This is the separated form of hypothesis~(ii) for $T$ embedded in
$X\times Y\times\mathbf A^n$ at $t=v'=0$, in codimension $2n$, with the
hyperbolic normal potential $H=\sum_kt_kv_k'$; this matches Hirano's
functor $i_*p^*$, which passes through $T\times\mathbf A^n_v$. 
By Kn\"orrer periodicity
\cite{knorrer1987cohen}, $H$ contributes the trivial factor
$\MorseCat{2n}\simeq\MorseCat{0}$ rather than $\MorseCat{n}$. At the
critical values where both theorems apply, with the normal potential $U$ of
Theorem~\ref{thm:supported-ts-comparison}, they combine to
\[
\overline{\MF_c^{F}(X\times Y,W)}\simeq
\overline{\mathcal K_c^{\Gamma_0}\,\widehat\otimes_{\mathbf C}\,
\Perf_{\mathbf Z/2}(A_U)},
\]
where $\mathcal K_c^{\Gamma_0}:=\MF_c^{\Gamma_0}\bigl(X\times Y\times\mathbf A^n,\,W+\sum_ks_kv_k\bigr)$
is the summand of Proposition~\ref{prop:knorrer-lagrange}, with the
idempotent completion taken over the tensor product, as in
Theorem~\ref{thm:supported-ts-comparison}. The whole category
$\MF_c(X\times Y\times\mathbf A^n,W+\sum_ks_kv_k)$ appears here only when
$C_0=R$; otherwise its summand $\mathcal K_c^{\Gamma_L}$ is not seen by the
supported category of $W$.
\end{remark}

\subsection{The gluing functor}
\label{subsec:gluing-functor-general}
We now specialize to two Landau--Ginzburg models that share a toric factor,
glued along a translate of its diagonal. In this subsection the letters
$X$, $Y$, $Z$ have a new meaning.

\paragraph{The setting.}
Let $X$ and $Z$ be smooth irreducible quasi-projective varieties over
$\mathbf C$ (possibly points), let $Y=(\mathbf C^*)^m$ with $m\geq1$, and put
\[
A=X\times Y,\qquad B=Y\times Z,
\]
with coordinates $(x,y)$ on $A$ and $(y',z)$ on $B$, where
$y=(y_1,\ldots,y_m)$ and $y'=(y'_1,\ldots,y'_m)$ are coordinates on the two
copies of $Y$. Let $f:A\to\mathbf A^1$ and $g:B\to\mathbf A^1$ be regular
functions. For $\kappa=(\kappa_1,\ldots,\kappa_m)\in Y$ write $\kappa y$ for
the product in the torus, and let
\[
Y_\kappa=\{(y,y')\in Y\times Y:\ y'=\kappa y\}
\]
be the graph of translation by $\kappa$; for $\kappa=1$ it is the diagonal.
Apply the construction at the beginning of this section with $(A,f)$, $(B,g)$
and the base $Y$ in the roles of $(X,f)$, $(Y,g)$ and $Z$, and with
\[
\varphi_A(x,y)=\kappa y,\qquad \varphi_B(y',z)=y'.
\]
Then the fiber product is
\[
T=A\times_YB\cong X\times Y\times Z,\qquad
h_\kappa:T\to A\times B,\quad (x,y,z)\mapsto(x,y,\kappa y,z),
\]
whose image is $F_\kappa=X\times Y_\kappa\times Z$, the ambient potential is
$W=f\boxplus g$ on $A\times B$, and the restricted potential is the
\emph{glued potential}
\[
\phi_\kappa(x,y,z):=W(h_\kappa(x,y,z))=f(x,y)+g(\kappa y,z).
\]
We write $\phi=\phi_1$. Since $\varphi_B$ is smooth, $T$ is smooth, and
$h_\kappa$ is a regular closed immersion of codimension $m$, cut out by the
regular section $s=\kappa y-y'$; in the coordinates
$(x,y,z,t)$, $t=y'-\kappa y$, on $A\times B$ the subvariety $F_\kappa$ is
$\{t=0\}$, and $r(x,y,y',z)=(x,y,z)$ is a retraction onto $T$.
So $\dim T=\dim A+\dim B-m$; for instance, two surfaces glued along
$Y=\mathbf C^*$ give a threefold.

\paragraph{Multipliers and the normal derivative.}
Use the logarithmic derivatives $\theta_{y'_k}=y'_k\partial_{y'_k}$ and put
\[
\nu_\kappa(x,y,z):=\bigl(\theta_{y'_1}g,\ldots,\theta_{y'_m}g\bigr)(\kappa y,z)
\in\mathbf C^m,
\]
the \emph{normal derivative} of $W$ along $F_\kappa$. Fix $c\in\mathbf C$, and
let $R_c=\Sing(\phi_\kappa^{-1}(c))=C_0\sqcup L$ be the set $R$ of
Proposition~\ref{prop:lagrange-decomposition} for $(T,\phi_\kappa)$, split
by the multiplier.

\begin{theorem}[Gluing functor]
\label{thm:gluing-general}
In the setting above, assume that $f$, $g$ and $\phi_\kappa$ are nonconstant.
\begin{enumerate}[label=(\alph*)]
\item \emph{(Multiplier.)} A critical point $p=(x,y,z)$ of $\phi_\kappa$ has
Lagrange multiplier $\lambda(p)=-\nu_\kappa(p)$, in the logarithmic frame of
$T^*Y$. Hence
\[
\begin{gathered}
C_0=R_c\cap\{\nu_\kappa=0\},\qquad L=R_c\cap\{\nu_\kappa\neq0\},\\
C_0=\{(x,y,z)\in R_c:\ (x,y)\in\CritLoc(f),\ (\kappa y,z)\in\CritLoc(g)\}.
\end{gathered}
\]
\item \emph{(Special translations.)} Suppose that $\CritLoc(f)$ and
$\CritLoc(g)$ are finite, and let
\[
K(f,g)=\bigl\{\,y_B\,y_A^{-1}\ :\ (x_A,y_A)\in\CritLoc(f),\
(y_B,z_B)\in\CritLoc(g)\,\bigr\}\subset Y,
\]
a finite set. If $\kappa\notin K(f,g)$, then $C_0=\varnothing$ and
$\MF_c^{F_\kappa}(A\times B,W)=0$ for every $c\in\mathbf C$.
\item \emph{(The functor.)} The functor $\widetilde{Rh_{\kappa*}}$ of
Proposition~\ref{prop:lagrange-decomposition}(c), followed by the inclusion
of the supported category, is an exact functor
\[
G_\kappa:\ \MF_c(T,\phi_\kappa)\xrightarrow{\ \widetilde{Rh_{\kappa*}}\ }
\MF_c^{F_\kappa}(A\times B,W)\hookrightarrow\MF_c(A\times B,W),
\]
whose second arrow is fully faithful. If the multiplier separates $R_c$, then
$G_\kappa$ vanishes on the summand $\MF_c^L(T,\phi_\kappa)$ of the
decomposition $\overline{\MF_c(T,\phi_\kappa)}\simeq
\overline{\MF_c^{C_0}(T,\phi_\kappa)}\oplus\overline{\MF_c^L(T,\phi_\kappa)}$
of Proposition~\ref{prop:lagrange-decomposition}(a). The target is, after
idempotent completion (the sum being finite, since a regular function on a
smooth complex variety has finitely many critical values),
\[
\overline{\MF_c(A\times B,W)}\simeq
\bigoplus_{a+b=c}\overline{\overline{\MF_a(A,f)}\widehat\otimes_{\mathbf C}
\overline{\MF_b(B,g)}}.
\]
\item \emph{(Morse common points.)} Suppose that $C_0$ is finite, and that
each of its points $(x,y,z)$ comes from nondegenerate critical points
$(x,y)$ of $f$ and $(\kappa y,z)$ of $g$ and is a Morse point of
$\phi_\kappa$. Then the multiplier separates $R_c$, and hypothesis~(ii) of
Theorem~\ref{thm:supported-ts-comparison} holds along $C_0$ with the normal
coordinates $t=y'-\kappa y$ and the quadratic normal potential
$U=t_1^2+\cdots+t_m^2$:
\[
\widehat W-c\ \overset{\mathcal K}{\sim}\ (\widehat\phi_\kappa-c)+t_1^2+\cdots+t_m^2,
\]
by an equivalence preserving $F_\kappa=\{t=0\}$. Consequently, on
$\MF_c^{C_0}(T,\phi_\kappa)$ the functor $\widetilde{Rh_{\kappa*}}$ is
$E\mapsto\psi^*E\boxtimes k_U$ for an autoequivalence $\psi^*$, and
\[
\overline{\MF_c^{F_\kappa}(A\times B,W)}\simeq
\overline{\MF_c^{C_0}(T,\phi_\kappa)\widehat\otimes_{\mathbf C}\MorseCat{m}}
\simeq\MorseCat{\dim A+\dim B}^{\oplus m_c},
\]
with $m_c$ the number of points of $C_0$. Moreover
\[
\overline{\MF_c(T,\phi_\kappa)}\simeq
\overline{\MF_c^{F_\kappa}(A\times B,W)\widehat\otimes_{\mathbf C}\MorseCat{m}}\oplus
\overline{\MF_c^L(T,\phi_\kappa)}.\]
\item \emph{(Global form.)} Let $M$ and $\widetilde W$ be as in
Theorem~\ref{thm:global-knorrer}, for the regular section $s=\kappa y-y'$:
\[
M=A\times B\times\mathbf A^m_v,\qquad
\widetilde W=W+\sum_{k=1}^m(\kappa_ky_k-y'_k)\,v_k .
\]
Then $\MF_c(T,\phi_\kappa)\simeq\MF_c(M,\widetilde W)$ for every
$c\in\mathbf C$, and, where the multiplier separates $R_c$, this equivalence
restricts, after idempotent completion, to
$\overline{\MF_c^{C_0}(T,\phi_\kappa)}\simeq
\overline{\MF_c^{\Gamma_0}(M,\widetilde W)}$ and
$\overline{\MF_c^{L}(T,\phi_\kappa)}\simeq
\overline{\MF_c^{\Gamma_L}(M,\widetilde W)}$, with $\Gamma_0$ on the slice
$\{v=0\}$ and $\Gamma_L$ off it as in
Proposition~\ref{prop:knorrer-lagrange}.
\end{enumerate}
\end{theorem}

\begin{proof}
The varieties $A$, $B$, $T$ and $A\times B$ are smooth and irreducible, so
the nonconstant functions $W$ and $\phi_\kappa$ are flat, and the hypotheses
of Lemma~\ref{lem:lagrange}, Proposition~\ref{prop:lagrange-decomposition}
and Theorem~\ref{thm:global-knorrer} on the spaces and maps hold, with base
the torus $Y$.

(a) Here $d\varphi_B=dy'$ and $d\varphi_A=\kappa\,dy$. By
Lemma~\ref{lem:lagrange}, $p$ is critical with multiplier $\lambda$ exactly
when $d_xf=0$, $d_zg=0$, $d_{y'}g(\kappa y,z)=-\lambda$ and
$d_yf(x,y)=\lambda\circ\kappa$. In the logarithmic frames
$dy_k/y_k$ and $dy'_k/y'_k$, which correspond under $y'=\kappa y$, this says
$\lambda=-\nu_\kappa(p)$ and $\theta_yf(x,y)=-\nu_\kappa(p)$. So
$\lambda(p)=0$ exactly when $(x,y)$ and $(\kappa y,z)$ are critical for $f$
and $g$.

(b) By (a), a point of $C_0$ has $(x,y)=(x_A,y_A)\in\CritLoc(f)$ and
$(\kappa y,z)=(y_B,z_B)\in\CritLoc(g)$, so $\kappa=y_By_A^{-1}\in K(f,g)$.
If $\kappa\notin K(f,g)$, then $C_0=\varnothing$ at every $c$, so
$S\cap\Sing(F_W)=h_\kappa(C_0)=\varnothing$ by
Proposition~\ref{prop:lagrange-decomposition}(b), and the supported category
vanishes by Lemma~\ref{lem:supported_reduction_singular}.

(c) Exactness of $\widetilde{Rh_{\kappa*}}$ is the first paragraph of the proof of
Proposition~\ref{prop:lagrange-decomposition}(c), which does not use the
separation of $R_c$, and the vanishing on $\MF_c^L$ is the rest of~(c). The
inclusion $\MF^{F_\kappa}_c\to\MF_c$ is the functor
$\Db_S(F_W)/\Perf_S(F_W)\to\Db_{\mathrm{sg}}(F_W)$, which is fully faithful
\cite[Lemma~2.6]{ORLOV2011206}. The description of the target is the
Thom--Sebastiani theorem \cite[Theorem~4.1.3]{Preygel2011}.

(d) Each point of $C_0$ is a Morse point of $\phi_\kappa$, hence isolated in
$R_c$, so the finite set $C_0$ is open and closed in $R_c$. Let $p\in C_0$,
and use formal coordinates $q$ on $T$ centered at $p$ together with $t$. The
Hessian of $W$ at $h_\kappa(p)$ is the block sum of the Hessians of $f$ and
$g$ at nondegenerate critical points, so it is nondegenerate, and its
restriction $\partial_q^2W(0,0)=\operatorname{Hess}_p\phi_\kappa$ is
nondegenerate by hypothesis. By the implicit function theorem there is a
unique formal $\sigma(t)$ with $\sigma(0)=0$ and $\partial_qW(\sigma(t),t)=0$.
Put $q'=q-\sigma(t)$ and $e(t)=W(\sigma(t),t)-c$, so that
$W-c=e(t)+Q(q',t)$ with $Q\in(q')^2$ and $Q(q',0)=\phi_\kappa-c$; the
change $(q,t)\mapsto(q',t)$ is the identity on $\{t=0\}$. The Hessian of
$W$ in the coordinates $(q',t)$ is the block sum of $\partial^2_{q'}Q(0,0)$
and $\operatorname{Hess}_0e$, since $Q\in(q')^2$; as $de(0)=
\partial_tW(h_\kappa(p))=0$, because $h_\kappa(p)$ is critical for $W$, the
function $e$ has a nondegenerate critical point at $0$. By the parametric formal Morse lemma
there are formal automorphisms $\Psi_t$ of the $q'$-space, depending on $t$,
with $Q(\Psi_t(q''),t)$ independent of $t$; replacing $\Psi_t$ by
$\Psi_t\circ\Psi_0^{-1}$ we get $Q(\Psi_t(q''),t)=Q(q'',0)=
\phi_\kappa(q'')-c$, with $\Psi_0=\mathrm{id}$. Finally the formal Morse
lemma in the variables $t$ alone carries $e$ to $t_1^2+\cdots+t_m^2$. The
composite coordinate change preserves $\{t=0\}$ and is the identity on it.
This is hypothesis~(ii) of Theorem~\ref{thm:supported-ts-comparison} with
$U=\sum_kt_k^2$; hypothesis~(i) was checked above. Theorem~\ref{thm:supported-ts-comparison}
and Corollary~\ref{cor:lagrange-decomposition} give the description of
$\widetilde{Rh_{\kappa*}}$ and the two equivalences. Each point of $C_0$ contributes
$\MorseCat{\dim T}$ to $\overline{\MF_c^{C_0}}$ by
Proposition~\ref{prop:disjoint_supports}, applied to the finite set $C_0$,
Lemma~\ref{lem:supported_reduction_singular} and
Proposition~\ref{prop:morse_bott_clifford}, and
$\MorseCat{\dim T}\widehat\otimes_{\mathbf C}\MorseCat{m}\simeq\MorseCat{\dim T+m}$,
the Clifford superalgebra of an orthogonal sum being the graded tensor
product; $\dim T+m=\dim A+\dim B$.

(e) Apply Theorem~\ref{thm:global-knorrer} with base $Y=(\mathbf C^*)^m$ and
the regular section $s=\kappa y-y'$, and
Proposition~\ref{prop:knorrer-lagrange}.
\end{proof}

At the common Morse points the functor $G_\kappa$ is the exterior product
with the residue field of the normal square, which sends a morphism $a$ to
$a\otimes1$ in $\operatorname{Hom}\otimes\Cliff_m$; it is therefore
faithful, and not full when $C_0\neq\varnothing$.

\begin{remark}
\label{rem:gluing-variants}
The same construction works for any smooth irreducible quasi-projective
variety $Y$ and any automorphism
$\tau$ of $Y$, with $\varphi_A=\tau\circ\operatorname{pr}_Y$ and $Y_\tau$ the
graph of $\tau$; parts (a), (c) and (d) hold with $\nu$ the derivative of $g$
in the $Y$-directions, and (e) holds whenever $Y$ is $\mathbf A^m$ or a
torus. If $X$ is a point, then $A=Y$; if moreover $Z$ is a point and $B=Y$,
the glued potential $f(y)+g(\kappa y)$ lives on $Y$ itself.
\end{remark}

\begin{lemma}[Gluing with a split potential]
\label{lem:gluing-split}
In the setting above, suppose that $g(y',z)=g_Y(y')+g_Z(z)$. Then
\[
\phi_\kappa=f'_\kappa\boxplus g_Z\quad\text{on }T=A\times Z,\qquad
f'_\kappa(x,y)=f(x,y)+g_Y(\kappa y),
\]
and, after idempotent completion, if $f'_\kappa$ and $g_Z$ are nonconstant,
\[
\overline{\MF_c(T,\phi_\kappa)}\simeq\bigoplus_{a+b=c}
\overline{\overline{\MF_a(A,f'_\kappa)}\widehat\otimes_{\mathbf C}
\overline{\MF_b(Z,g_Z)}}.
\]
\end{lemma}

\begin{proof}
The first statement is the definition of $\phi_\kappa$, and the second is
the Thom--Sebastiani theorem \cite[Theorem~4.1.3]{Preygel2011}; the sum is
finite, as in Theorem~\ref{thm:gluing-general}(c).
\end{proof}

\section{Gluing Toric Surfaces}
\label{sec:toric}

We apply the gluing functor of \S\ref{subsec:gluing-functor-general} to the
Landau--Ginzburg models of the five toric del Pezzo surfaces, glued along a
translate of a one-dimensional diagonal. The glued potentials are Laurent
polynomials in three variables, and their Newton polytopes define toric
threefolds. We first record which glued potentials have the same category of
matrix factorizations as the mirror of the corresponding Fano threefold
(\S\ref{subsec:toric-equivalences}), and then work out examples in which a
toric threefold is obtained from two toric surfaces
(\S\ref{subsec:toric-examples}).

\subsection{The toric del Pezzo surfaces and their gluing}
\label{subsec:toric-surfaces}
The toric del Pezzo surfaces are $S_0=\mathbf P^2$,
$S_1=\mathbf P^1\times\mathbf P^1$ and $S_{k+1}=\mathrm{Bl}_k\mathbf P^2$,
$k=1,2,3$. Their Laurent potentials on $(\mathbf C^*)^2$, as in
\cite{eladji-formal-completions}, are
\[
\begin{gathered}
W_0=x+y+\frac1{xy},\qquad
W_1=x+\frac1x+y+\frac1y,\qquad
W_2=x+y+xy+\frac1{xy},\\
W_3=(1+x+y)\Bigl(1+\frac1{xy}\Bigr)-1,\qquad
W_4=(1+x)(1+y)\Bigl(1+\frac1{xy}\Bigr)-2.
\end{gathered}
\]
The exponents of $W_i$ are the primitive generators of the rays of the fan of
$S_i$: $e_1,e_2,-e_1-e_2$ for $\mathbf P^2$; $\pm e_1,\pm e_2$ for
$\mathbf P^1\times\mathbf P^1$; $e_1,e_2,e_1+e_2,-e_1-e_2$ for
$\mathrm{Bl}_1\mathbf P^2$; $\pm e_1,\pm e_2,-e_1-e_2$ for
$\mathrm{Bl}_2\mathbf P^2$; and $\pm e_1,\pm e_2,\pm(e_1+e_2)$ for
$\mathrm{Bl}_3\mathbf P^2$. So $W_i$ is the Hori--Vafa mirror of $S_i$
\cite{HoriVafa2000}. Writing
$\mathcal F_{i,c}=\overline{\MF_c((\mathbf C^*)^2,W_i)}$, the
categories computed in \cite{eladji-formal-completions} are
\begin{description}[leftmargin=2.4cm,style=nextline]
\item[$i=0$, $\mathbf P^2$]
$\mathcal F_{0,3\zeta}\simeq\MorseCat{2}$ for $\zeta^3=1$;
\item[$i=1$, $\mathbf P^1\times\mathbf P^1$]
$\mathcal F_{1,\pm4}\simeq\MorseCat{2}$ and
$\mathcal F_{1,0}\simeq\MorseCat{2}^{\oplus2}$;
\item[$i=2$, $\mathrm{Bl}_1\mathbf P^2$]
$\mathcal F_{2,3r+2r^2}\simeq\MorseCat{2}$ for $r^4+r^3-1=0$;
\item[$i=3$, $\mathrm{Bl}_2\mathbf P^2$]
$\mathcal F_{3,3r+1/r}\simeq\MorseCat{2}$ for $r^3-r-1=0$, and
$\mathcal F_{3,-1}\simeq\MorseCat{2}^{\oplus2}$;
\item[$i=4$, $\mathrm{Bl}_3\mathbf P^2$]
$\mathcal F_{4,6}\simeq\MorseCat{2}$,
$\mathcal F_{4,-3}\simeq\MorseCat{2}^{\oplus2}$, and
$\mathcal F_{4,-2}\simeq\MorseCat{2}^{\oplus3}$,
\end{description}
and $\mathcal F_{i,c}=0$ at all other $c$. In each case all
critical points are Morse and their number is $\chi(S_i)=3,4,4,5,6$.

\paragraph{The gluing.}
For $0\leq i\leq j\leq4$ apply Theorem~\ref{thm:gluing-general} with
\[
X=\mathbf C^*_y,\quad Y=\mathbf C^*_x,\quad Z=\mathbf C^*_z,\qquad
f=W_i(x,y),\quad g=W_j(z,w),
\]
where $w$ is the coordinate on the second copy of $Y$; thus $x$ and $w$
play the roles of $y$ and $y'$ in \S\ref{subsec:gluing-functor-general}. Then
$A\times B=(\mathbf C^*)^4$, the subvariety $F_\kappa=\{w=\kappa x\}$ is a
multiplicative diagonal, $W=\Phi_{ij}:=W_i(x,y)+W_j(z,w)$, and the glued
potential is the Laurent polynomial in three variables
\[
\phi_{ij,\kappa}(x,y,z)=W_i(x,y)+W_j(z,\kappa x),\qquad
\phi_{ij}:=\phi_{ij,1}.
\]
By Theorem~\ref{thm:gluing-general}(b), the gluing functor is nonzero only
for $\kappa$ in the finite set
$K_{ij}=K(W_i,W_j)=\{w_j/x_i\}$, the quotients of the $w$-coordinate of a
critical point of $W_j$ by the $x$-coordinate of a critical point of $W_i$,
and then by part~(d), at every critical value at which the common critical
points are Morse points of $\phi_{ij,\kappa}$, each of them contributes
$\MorseCat{3}\widehat\otimes_{\mathbf C}\MorseCat{1}\simeq\MorseCat{4}\simeq\MorseCat{2}$
to the $F_\kappa$-supported category of $\Phi_{ij}$.

The Newton polytope $\Delta_{ij}=\operatorname{Newt}(\phi_{ij})$ is the
convex hull of the exponents of $W_i$, placed in the plane of $(x,y)$, and of
those of $W_j$, placed in the plane of $(x,z)$ with the exponent of $w$ on
the $x$-axis. Since all nonconstant coefficients of $W_0,\ldots,W_4$ are
positive, no monomial cancels in $\phi_{ij,\kappa}$ for $\kappa>0$, and
$\operatorname{Newt}(\phi_{ij,\kappa})=\Delta_{ij}$. When $\Delta_{ij}$ is
reflexive, its spanning fan defines a toric Fano threefold
$X_{\Delta_{ij}}$; in this way gluing two toric surfaces produces a toric
threefold. Table~\ref{tab:toric-polytopes} lists the vertices.

\begingroup
\scriptsize
\sloppy
\begin{longtblr}[
  caption = {Vertices of the Newton polytopes $\Delta_{ij}$ of the glued potentials of the toric del Pezzo surfaces.},
  label = {tab:toric-polytopes},
]{
  width = \textwidth,
  colspec = {Q[l,wd=0.26\textwidth]Q[l,wd=0.68\textwidth]},
  colsep = 2pt,
  rowhead = 1,
  row{1} = {font=\bfseries},
  rowsep = 2pt,
  hline{1,2,Z} = {0.4pt},
}
Pair & $\operatorname{Vert}(\Delta_{ij})$ \\
$\mathbf{P}^2+\mathbf{P}^2$ & $\begin{gathered}\{(-1,-1,0),\;(-1,0,-1),\;(0,0,1),\;(0,1,0)\\\quad (1,0,0)\}\end{gathered}$ \\
$\mathbf{P}^2+\mathbf{P}^1\times\mathbf{P}^1$ & $\begin{gathered}\{(-1,-1,0),\;(-1,0,0),\;(0,0,-1),\;(0,0,1)\\\quad (0,1,0),\;(1,0,0)\}\end{gathered}$ \\
$\mathbf{P}^2+\mathrm{Bl}_{1}\mathbf{P}^2$ & $\begin{gathered}\{(-1,-1,0),\;(-1,0,-1),\;(0,0,1),\;(0,1,0)\\\quad (1,0,0),\;(1,0,1)\}\end{gathered}$ \\
$\mathbf{P}^2+\mathrm{Bl}_{2}\mathbf{P}^2$ & $\begin{gathered}\{(-1,-1,0),\;(-1,0,-1),\;(-1,0,0),\;(0,0,-1)\\\quad (0,0,1),\;(0,1,0),\;(1,0,0)\}\end{gathered}$ \\
$\mathbf{P}^2+\mathrm{Bl}_{3}\mathbf{P}^2$ & $\begin{gathered}\{(-1,-1,0),\;(-1,0,-1),\;(-1,0,0),\;(0,0,-1)\\\quad (0,0,1),\;(0,1,0),\;(1,0,0),\;(1,0,1)\}\end{gathered}$ \\
$\mathbf{P}^1\times\mathbf{P}^1+\mathbf{P}^1\times\mathbf{P}^1$ & $\begin{gathered}\{(-1,0,0),\;(0,-1,0),\;(0,0,-1),\;(0,0,1)\\\quad (0,1,0),\;(1,0,0)\}\end{gathered}$ \\
$\mathbf{P}^1\times\mathbf{P}^1+\mathrm{Bl}_{1}\mathbf{P}^2$ & $\begin{gathered}\{(-1,0,-1),\;(-1,0,0),\;(0,-1,0),\;(0,0,1)\\\quad (0,1,0),\;(1,0,0),\;(1,0,1)\}\end{gathered}$ \\
$\mathbf{P}^1\times\mathbf{P}^1+\mathrm{Bl}_{2}\mathbf{P}^2$ & $\begin{gathered}\{(-1,0,-1),\;(-1,0,0),\;(0,-1,0),\;(0,0,-1)\\\quad (0,0,1),\;(0,1,0),\;(1,0,0)\}\end{gathered}$ \\
$\mathbf{P}^1\times\mathbf{P}^1+\mathrm{Bl}_{3}\mathbf{P}^2$ & $\begin{gathered}\{(-1,0,-1),\;(-1,0,0),\;(0,-1,0),\;(0,0,-1)\\\quad (0,0,1),\;(0,1,0),\;(1,0,0),\;(1,0,1)\}\end{gathered}$ \\
$\mathrm{Bl}_{1}\mathbf{P}^2+\mathrm{Bl}_{1}\mathbf{P}^2$ & $\begin{gathered}\{(-1,-1,0),\;(-1,0,-1),\;(0,0,1),\;(0,1,0)\\\quad (1,0,0),\;(1,0,1),\;(1,1,0)\}\end{gathered}$ \\
$\mathrm{Bl}_{1}\mathbf{P}^2+\mathrm{Bl}_{2}\mathbf{P}^2$ & $\begin{gathered}\{(-1,-1,0),\;(-1,0,-1),\;(-1,0,0),\;(0,0,-1)\\\quad (0,0,1),\;(0,1,0),\;(1,0,0),\;(1,1,0)\}\end{gathered}$ \\
$\mathrm{Bl}_{1}\mathbf{P}^2+\mathrm{Bl}_{3}\mathbf{P}^2$ & $\begin{gathered}\{(-1,-1,0),\;(-1,0,-1),\;(-1,0,0),\;(0,0,-1)\\\quad (0,0,1),\;(0,1,0),\;(1,0,0),\;(1,0,1)\\\quad (1,1,0)\}\end{gathered}$ \\
$\mathrm{Bl}_{2}\mathbf{P}^2+\mathrm{Bl}_{2}\mathbf{P}^2$ & $\begin{gathered}\{(-1,-1,0),\;(-1,0,-1),\;(-1,0,0),\;(0,-1,0)\\\quad (0,0,-1),\;(0,0,1),\;(0,1,0),\;(1,0,0)\}\end{gathered}$ \\
$\mathrm{Bl}_{2}\mathbf{P}^2+\mathrm{Bl}_{3}\mathbf{P}^2$ & $\begin{gathered}\{(-1,-1,0),\;(-1,0,-1),\;(-1,0,0),\;(0,-1,0)\\\quad (0,0,-1),\;(0,0,1),\;(0,1,0),\;(1,0,0)\\\quad (1,0,1)\}\end{gathered}$ \\
$\mathrm{Bl}_{3}\mathbf{P}^2+\mathrm{Bl}_{3}\mathbf{P}^2$ & $\begin{gathered}\{(-1,-1,0),\;(-1,0,-1),\;(-1,0,0),\;(0,-1,0)\\\quad (0,0,-1),\;(0,0,1),\;(0,1,0),\;(1,0,0)\\\quad (1,0,1),\;(1,1,0)\}\end{gathered}$ \\
\end{longtblr}
\endgroup

\subsection{Gluing as a toric quotient}
\label{subsec:toric-quotient}
On the side of the surfaces, the gluing along $F_\kappa=\{w=\kappa x\}$ is a
quotient by a one-dimensional subtorus. Let $N=\mathbb Z^4$ be the lattice of
exponents of $(x,y,z,w)$, with dual coordinates $(m_x,m_y,m_z,m_w)$ on
$M_{\mathbb R}=\mathbb R^4$, and let
\[
P_i=\bigl\{m\in\mathbb R^2:\ \langle m,v\rangle\geq-1\ \text{for every
exponent }v\text{ of }W_i\bigr\}
\]
be the anticanonical polygon of $S_i$; since the exponents of $W_i$ are the
primitive ray generators of its fan, $P_i$ is the moment polygon of $S_i$
for the monotone class $c_1(S_i)$. Then $P_i\times P_j\subset M_{\mathbb R}$,
with $P_j$ in the coordinates $(m_z,m_w)$, is the moment polytope of
$S_i\times S_j$. Put
\[
u=e_x-e_w\in N,\qquad
\pi:N\to\mathbb Z^3,\quad (a,b,c,d)\mapsto(a+d,b,c),
\]
so that $\ker\pi=\mathbb Zu$, and $\pi$ records the substitution $w=x$ on
exponents: $x^ay^bz^cw^d\mapsto x^{a+d}y^bz^c$. The one-parameter subgroup
$\lambda_u(\tau)=(\tau,1,1,\tau^{-1})$ of the torus of $S_i\times S_j$ acts
with weight $1$ in the direction $x$ of $S_i$ and weight $-1$ in the direction
$w$ of $S_j$, and the corresponding component of the moment map is
$\langle m,u\rangle=m_x-m_w$.

Throughout, an \emph{exponent} $v$ means the exponent vector in $N$ of a
monomial of $W_i$ or of $W_j$: a monomial $x^ay^b$ of $W_i$ gives
$v=(a,b,0,0)$, and a monomial $z^cw^d$ of $W_j$ gives $v=(0,0,c,d)$. Since all
coefficients of the Hori--Vafa potentials are $1$,
$W_i(x,y)+W_j(z,w)=\sum_v x^ay^bz^cw^d$, the sum over these $v$; they are the
primitive ray generators of the fan of $S_i\times S_j$, so each $v$ also
indexes the facet $\langle m,v\rangle\geq-1$ of $P_i\times P_j$. Write
$t^{(a,b,c)}=x^ay^bz^c$ for the monomials in the coordinates $t=(x,y,z)$ of
the glued torus.

\begin{proposition}[Gluing as a toric quotient]
\label{prop:toric-quotient}
Let $0\leq i\leq j\leq4$, and for $\ell\in\mathbb R$ let
\[
Q_\ell=\{m\in P_i\times P_j:\ m_x-m_w=\ell\},
\]
identified with a polytope in $\mathbb R^3$ by $m\mapsto(m_x,m_y,m_z)$.
For an exponent $v=(a,b,c,d)\in N$ of $W_i$ or of $W_j$, put
\[
d(v)=d,\qquad \pi(v)=(a+d,b,c)\in\mathbb Z^3:
\]
$d(v)$ is the exponent of the glued variable $w$ in the monomial of $v$ (so
$d(v)=0$ for the exponents of $W_i$), and $\pi(v)$ is the exponent of the
monomial obtained by setting $w=x$, so that
$t^{\pi(v)}=x^{a+d}y^bz^c$.
\begin{enumerate}[label=(\alph*)]
\item \[
Q_\ell=\bigl\{m'\in\mathbb R^3:\ \langle m',\pi(v)\rangle\geq
-1+d(v)\,\ell\bigr\},\]
the inequalities running over the exponents $v$ of $W_i$ and of $W_j$.
In particular $Q_0=\Delta_{ij}^\circ$ is the polar polytope of
$\Delta_{ij}=\operatorname{Newt}(\phi_{ij})$, a lattice polytope with normal
fan the face fan of $\Delta_{ij}$.
\item The GIT quotient of $S_i\times S_j$ by $\lambda_u(\mathbf C^*)$, for
the torus-linearization of $-K_{S_i\times S_j}$ in which the invariant
section with divisor $\sum_vD_v$ has weight $0$ (so that its weight polytope
is $P_i\times P_j$) and the trivial character, is the toric variety of $Q_0$:
\[
(S_i\times S_j)/\!\!/_0\,\mathbf C^*\ \cong\ X_{\Delta_{ij}}.
\]
\item The glued potential is
\[
\phi_{ij,\kappa}=\sum_v\kappa^{d(v)}\,t^{\pi(v)},
\]
the sum over the exponents $v$ of $W_i$ and of $W_j$: the substitution
$w=\kappa x$ turns the monomial $x^ay^bz^cw^d$ of $v$ into
$\kappa^{d}x^{a+d}y^bz^c=\kappa^{d(v)}t^{\pi(v)}$, so $d(v)$ is the power of
$\kappa$ and $\pi(v)$ the exponent of the resulting monomial. So, for $\kappa>0$, the
terms of $\phi_{ij,\kappa}$ are indexed by the inequalities
$\langle m',\pi(v)\rangle\geq-\lambda_v$, $\lambda_v=1-d(v)\log\kappa$, that
define $Q_{\log\kappa}$ in~(a), and the term coming from $v$ has coefficient
$e^{-(\lambda_v-1)}$. The exponents $e_x$ of $W_i$ and $e_w$ of $W_j$ have
the same image under $\pi$, and their terms add to $(1+\kappa)x$; likewise
$-e_x$ and $-e_w$, when both occur ($i,j\in\{1,3,4\}$), give
$(1+\kappa^{-1})x^{-1}$.
\end{enumerate}
\end{proposition}

\begin{proof}
(a) A point $m\in M_{\mathbb R}$ with $m_x-m_w=\ell$ is
$m=(m_x,m_y,m_z,m_x-\ell)$. For an exponent $v=(a,b)$ of $W_i$, placed as
$(a,b,0,0)$, one has $\langle m,v\rangle=am_x+bm_y=\langle m',\pi(v)\rangle$.
For an exponent $z^cw^d$ of $W_j$, placed as $v=(0,0,c,d)$, one has
$\langle m,v\rangle=cm_z+dm_x-d\ell=\langle m',\pi(v)\rangle-d\ell$, with
$\pi(v)=(d,0,c)$. So the inequalities defining $P_i\times P_j$ become those
in~(a). For $\ell=0$ they read $\langle m',p\rangle\geq-1$ for every $p$ in
the finite set $\pi(\text{exponents})$, whose convex hull is $\Delta_{ij}$;
this is the polar of $\Delta_{ij}$. Since $\Delta_{ij}$ is reflexive for the
fifteen toric pairs (\texttt{toric\_quotient\_check.py} and
\texttt{ksmatch.pl} in~\cite{GluingComputations}), its polar is a
lattice polytope, and the normal fan of $\Delta_{ij}^\circ$ is the face fan of
$\Delta_{ij}$ (\texttt{toric\_quotient\_check.py} in~\cite{GluingComputations} confirms that the
vertices of $Q_0$ are lattice points of $P_i\times P_j$ for all fifteen
pairs).

(b) With $L=-K_{S_i\times S_j}$ so linearized, $H^0(S_i\times S_j,kL)$ has
the basis of characters $\chi^m$, $m\in kP\cap M$, $P=P_i\times P_j$, and
$\lambda_u$ acts on $\chi^m$ by the weight $\langle m,u\rangle$. Hence
\[
(S_i\times S_j)/\!\!/_0\,\mathbf C^*=
\operatorname{Proj}\bigoplus_{k\geq0}H^0(kL)^{\mathbf C^*}
=\operatorname{Proj}\bigoplus_{k\geq0}\mathbf C\bigl[kQ_0\cap(M\cap u^\perp)
\bigr].
\]
The lattice $M\cap u^\perp=\{m_x=m_w\}$ is identified with $\mathbb Z^3$ by
$(m_x,m_y,m_z)$, dual to $N/\mathbb Zu$ through $\pi$, and $Q_0$ is
three-dimensional because $0$ is an interior point of $P$. The graded ring is
the normal semigroup ring of the cone over the lattice polytope $Q_0$, so its
$\operatorname{Proj}$ is the projective toric variety of $Q_0$, whose normal
fan is the face fan of $\Delta_{ij}$ by~(a). No regularity of the level $0$
is needed. This is also
\cite[Proposition~3.5(a)]{KapranovSturmfelsZelevinsky1991}: the level $0$
lies in the interior of the image $\langle P,u\rangle$, so the linearization
is admissible, and the quotient is the toric variety whose fan is the normal
fan of the fiber $Q_0$.

(c) Substituting $w=\kappa x$ in a monomial $x^ay^bz^cw^d$ gives
$\kappa^dx^{a+d}y^bz^c=\kappa^{d(v)}t^{\pi(v)}$, with $v=(a,b,c,d)$. With $\kappa=e^{\ell}$, the
coefficient $\kappa^{d(v)}=e^{d(v)\ell}=e^{-(\lambda_v-1)}$. The exponents
$e_x=(1,0,0,0)$ and $e_w=(0,0,0,1)$ both map to $(1,0,0)$, with $d=0$ and
$d=1$, and $-e_x$, $-e_w$ both map to $(-1,0,0)$, with $d=0$ and $d=-1$.
\end{proof}

So gluing the mirrors along $w=\kappa x$ corresponds to the quotient of
$S_i\times S_j$ by the antidiagonal circle acting on the $x$-direction of the
first factor and on the $w$-direction of the second, at the level
$\ell=\log\kappa$: at $\ell=0$ the Newton polytope of the glued potential is
the polar of the reduced moment polytope, and for every $\kappa>0$ its
coefficients are the exponentials of the constants of the inequalities that
define the reduced polytope, normalized so that the monotone constant $1$
gives the coefficient $1$, with the terms of inequalities with the same
normal added. This is the correspondence of Hori
and Vafa between restricting the mirror to a level set of a character and
reducing the gauged linear sigma model by the corresponding circle
\cite[\S5.2]{HoriVafa2000}: the mirror of $\mathbf C^N/\!\!/U(1)^k$ is the
subtorus $\sum_iQ_{ia}Y_i=t_a$ of the mirror $(\mathbf C^*)^N$ of $\mathbf
C^N$, with the restriction of $\sum_i e^{-Y_i}$, where $t_a=r_a-i\theta_a$
combines the level $r_a$ and the $\theta$-angle (see also
\cite[\S0]{Givental1998}). At $\kappa=1$ the reduced polytope
$Q_0=\Delta_{ij}^\circ$ is the monotone polytope of $X_{\Delta_{ij}}$, but
$\phi_{ij}$ is not the potential $f_{\Delta_{ij}}$ with all coefficients
$1$: the two facets of $P_i\times P_j$ with normals $e_x$ and $e_w$ become a
single facet of $Q_0$, and their monomials add to $2x$. This is the
coefficient $2$ in the glued potentials, for instance $\phi_{11}=2(x+x^{-1})+y+y^{-1}+z+z^{-1}$.

For instance, $(\mathbf P^1)^4/\!\!/_0\mathbf C^*=(\mathbf P^1)^3$, since
$\mathbf P^1\times\mathbf P^1/\!\!/\mathbf C^*=\mathbf P^1$ for the
antidiagonal action, in accordance with Example~\ref{ex:toric-p1p1}; and
$(\mathbf P^2\times\mathbf P^1\times\mathbf P^1)/\!\!/_0\mathbf C^*=
\mathrm{Bl}_1\mathbf P^2\times\mathbf P^1$, in accordance with
Example~\ref{ex:toric-p2p1p1}. For $\mathbf P^2\times\mathbf P^2$ the quotient
is the nodal toric threefold $X_{\Delta_{00}}$ of
Example~\ref{ex:toric-p2p2}, with $(-K)^3=54$.

\begin{remark}[Gluing along higher-dimensional tori]
\label{rem:gluing-higher-tori}
Proposition~\ref{prop:toric-quotient} and the argument of its proof, except
for the lattice property of $Q_0$, do not depend on gluing along a single
$\mathbf C^*$; the gluing functor of
\S\ref{subsec:gluing-functor-general} is already stated for $Y=(\mathbf
C^*)^m$, $m\geq1$. Let $S$ and $S'$ be Gorenstein (for instance smooth)
toric Fano varieties of dimensions $n$ and $n'$, with Hori--Vafa potentials
$W(x,y)$ on $(\mathbf C^*)^{n-r}\times(\mathbf C^*)^r$ and $W'(y',z)$ on
$(\mathbf C^*)^r\times(\mathbf C^*)^{n'-r}$ (the sums of the monomials of
the primitive ray generators), for some $1\leq r\leq\min(n,n')$; the Fano
condition makes $P=\{m:\langle m,v\rangle\geq-1\}$ and $P'$ the moment
polytopes of $S$ and $S'$ for $-K$, which is ample. Let $\kappa\in(\mathbf
C^*)^r$, write $\kappa^d=\prod_k\kappa_k^{d_k}$, and let $t=(x,y,z)$ be the
coordinates on $(\mathbf C^*)^{n+n'-r}$. Gluing along $y'=\kappa y$ gives
the potential $\phi_\kappa(t)=W(x,y)+W'(\kappa y,z)$. On the side of the
varieties, the vectors $u_k=e_{y_k}-e_{y'_k}$, $k=1,\ldots,r$, span a
saturated sublattice $U\subset\mathbb Z^{n+n'}$, whose torus $T_U\cong(\mathbf
C^*)^r$ acts antidiagonally on $S\times S'$ with moment map
$m_y-m_{y'}\in\mathbb R^r$; the map $\pi:\mathbb Z^{n+n'}\to\mathbb
Z^{n+n'-r}$, $(a,b,b',c)\mapsto(a,b+b',c)$, is surjective with kernel $U$
and records the substitution $y'=y$ on exponents, and the lattice
$\{m_y=m_{y'}\}$ of characters invariant under $T_U$ is dual to $\mathbb
Z^{n+n'-r}$ through $\pi$. With $u$ replaced by $u_1,\ldots,u_r$, the
argument of Proposition~\ref{prop:toric-quotient} gives:
\begin{itemize}
\item the slice $Q_\ell$ of $P\times P'$ at $m_y-m_{y'}=\ell\in\mathbb R^r$
identified with a polytope in $\mathbb R^{n+n'-r}$ by $m\mapsto
(m_x,m_y,m_z)$, is cut out by $\langle m',\pi(v)\rangle\geq-1+\langle d(v),\ell\rangle$,
where $d(v)\in\mathbb Z^r$ is the $y'$-component of the exponent $v$, and
$Q_0$ is the polar of
$\Delta=\operatorname{Newt}(\phi_1)=\operatorname{conv}\pi(\text{exponents})$;
\item since $0$ is an interior point of $P\times P'$, $Q_0$ is a bounded
polytope of dimension $n+n'-r$ with $0$ in its interior, so $0$ is also an
interior point of $\Delta$, and $(S\times S')/\!\!/_0T_U$, for the linearization of $-K$ of
Proposition~\ref{prop:toric-quotient}(b) (the section with divisor
$\sum_vD_v$ of weight $0$, so that the weight polytope is $P\times P'$, and
the trivial character), is the toric
variety of $Q_0$, whose fan is the face fan of $\Delta$. Here $Q_0$ is in
general only a rational polytope, a lattice polytope exactly when $\Delta$
is reflexive; the proof of (b) still applies after replacing the graded ring
$R=\bigoplus_k\mathbf C[kQ_0\cap\mathbb Z^{n+n'-r}]$ by its Veronese
subring $R^{(e)}$ with $eQ_0$ a lattice polytope, since $\operatorname{Proj}
R\cong\operatorname{Proj}R^{(e)}$;
\item $\phi_\kappa=\sum_v\kappa^{d(v)}t^{\pi(v)}$, with the terms of the
exponents of $W$ and $W'$ that have the same image under $\pi$ added; for
$\kappa\in\mathbb R^r_{>0}$ no coefficient vanishes,
$\operatorname{Newt}(\phi_\kappa)=\Delta$, and $\kappa$ corresponds to the
level $\ell=\log\kappa$.
\end{itemize}
The degenerate case $r=0$, which is outside \S\ref{subsec:gluing-functor-general},
is the Thom--Sebastiani sum $W\boxplus W'$, with quotient $S\times S'$. For
$r=n=n'$ the potential $\phi_\kappa=W(y)+W'(\kappa y)$ lives on a single
torus of dimension $n$, and $\Delta$ is the convex hull of
$\operatorname{Newt}W$ and $\operatorname{Newt}W'$; for instance, gluing two
copies of $\mathbf P^2$ along all of $(\mathbf C^*)^2$ gives
$(1+\kappa_1)x+(1+\kappa_2)y+(1+\kappa_1^{-1}\kappa_2^{-1})(xy)^{-1}$, the
quotient $(\mathbf P^2\times\mathbf P^2)/\!\!/_0(\mathbf C^*)^2$ being
$\mathbf P^2$. In general, gluing toric Fano varieties of dimensions $n$
and $n'$ along $(\mathbf C^*)^r$ gives a toric variety of dimension
$n+n'-r$, so toric threefolds also arise from a toric surface and a toric
threefold glued along $(\mathbf C^*)^2$, or from two toric threefolds glued
along $(\mathbf C^*)^3$. The comparison of
\S\ref{subsec:toric-equivalences} could be carried out for these as well;
we do not do so here.
\end{remark}

\begin{remark}[Relation with Teleman's conjecture]
\label{rem:teleman}
Proposition~\ref{prop:toric-quotient} and the gluing functor are related to
Teleman's picture of mirror symmetry for Hamiltonian torus actions
\cite[\S4]{Teleman2014}. In its first, $\mathbb Z$-graded approximation,
which Teleman describes as nearly right and to be corrected, a Hamiltonian
action of a torus on a symplectic manifold $\mathcal X$ with mirror
$\mathcal X^\vee$ is mirrored by a holomorphic map from $\mathcal X^\vee$ to
the complexified dual torus; \cite[Conjecture~4.2]{Teleman2014} predicts that
the part of the Fukaya category of $\mathcal X$ lying over a point $\eta$ of
the dual torus is the Fukaya category of the symplectic reduction of
$\mathcal X$ at the level $\operatorname{Re}\log\eta$, with $B$-field
$\operatorname{Im}\log\eta$, and
\cite[Remark~4.3]{Teleman2014} adds that this is not yet meaningful at
singular values of the moment map. Parts of this picture have since been
established or extended: Lau, Leung and Li relate, at a regular level, the
disc potentials of an invariant Lagrangian and of its reduction
\cite{LauLeungLi2023}, and Lekili and Segal formulate conjectures, supported
by examples, for singular values of the moment map \cite{LekiliSegal2023}. For reductions of $\mathbf C^N$ by
subtori \cite[Example~4.5]{Teleman2014}, following the construction of
Givental \cite[\S0]{Givental1998} and of Hori and Vafa
\cite[\S5.2]{HoriVafa2000}, the mirror of the reduction is the fiber of
this map, with the restricted potential.

Since $S_i\times S_j$ is itself a toric reduction of some $\mathbf C^N$, this
applies in stages to $\mathcal X=S_i\times S_j$, with mirror $\bigl((\mathbf
C^*)^4,W_i\boxplus W_j\bigr)$ (up to the overall factor $e^{-1}$ of the
monotone normalization), and the circle $\lambda_u(S^1)$, with
complexification $\mathbf C^*_u=\lambda_u(\mathbf C^*)$. The map dual to the inclusion of $\mathbf C^*_u$ in the torus of
$\mathcal X$ is the character $xw^{-1}:(\mathbf C^*)^4\to\mathbf C^*$ of $u$;
its fibers are the subvarieties $F_\kappa=\{w=\kappa x\}$ along which we
glue, and the restricted potential is $\phi_{ij,\kappa}$. For $\kappa>0$,
part~(c) of Proposition~\ref{prop:toric-quotient} matches $\kappa$ with the
level $\ell=\log\kappa$ through the coefficients of $\phi_{ij,\kappa}$, as in
the Givental--Hori--Vafa construction recalled in
\cite[Example~4.5]{Teleman2014}, with the sign convention below; for complex
$\kappa$ the level is $\log|\kappa|$ and $\arg\kappa$ is the $B$-field. (The
fiber $F_\kappa$ lies over $\eta=\kappa^{-1}$, so
$\operatorname{Re}\log\eta=-\log|\kappa|$ and
$\operatorname{Im}\log\eta=-\arg\kappa$; both signs are those of the
convention $z=e^{-Y}$, compare the cut-off $|z_k|<1$ in
\cite[Example~4.5]{Teleman2014}, under which the level is
$-\operatorname{Re}\log\eta$ and the $B$-field is
$-\operatorname{Im}\log\eta$.) Every gluing with $|\kappa|=1$, however,
is at a singular level: the preimage $D_x\times D_w$ of the face
$\{m_x=-1\}\times\{m_w=-1\}$ of $P_i\times P_j$, which exists for all
fifteen pairs since every $W_i$ contains the monomials $x$ and $y$ (so
$P_i$ has the facet $\{m_x=-1\}$ and $P_j$ the facet $\{m_w=-1\}$), lies in
$\{m_x-m_w=0\}$ and is fixed pointwise by $\mathbf C^*_u$, so Teleman's
Conjecture~4.2 makes no prediction there. This includes $\kappa=1$ and, for
$i,j\in\{0,1\}$, every $\kappa\in K(W_i,W_j)$, since the critical points of
$W_0$ and $W_1$ have coordinates of modulus $1$. At $\kappa=1$, $\phi_{ij}$
is not the Hori--Vafa potential $f_{\Delta_{ij}}$ of $Q_0$ (it has the
coefficient $2$, as explained after Proposition~\ref{prop:toric-quotient});
part~(b) of
Proposition~\ref{prop:toric-quotient} concerns the GIT quotient, which needs
no regularity of the level. In particular the equivalences of
Proposition~\ref{prop:toric-equivalences}(a), which hold at $\kappa=1$ and,
except for $\mathbf P^2+\mathbf P^2$ (part~(c)), match only the number of
Morse points, are not predicted by the conjecture.

Teleman also points out that the restriction of a matrix factorization
category $\MF(L',\Psi)$ to a submanifold $M'\subset L'$ is not
$\MF(M',\Psi|_{M'})$: the latter is computed by the conormal bundle of $M'$
against the graph of $d\Psi$ in $T^*L'$, whereas the restriction only sees
the zero section, and vanishes when the critical locus of $\Psi$ misses $M'$
\cite[\S3.2, item~1]{Teleman2014}. Section~\ref{sec:ts-fiber} gives an
analogue in our setting: the Lagrange multiplier is the conormal coordinate
and, up to sign, the Kn\"orrer coordinate
(Lemma~\ref{lem:lagrange}, Theorem~\ref{thm:gluing-general}(e)); the
supported category $\MF_c^{F_\kappa}(A\times B,W)$ sees only the part $C_0$
on the zero section, while $\MF_c(T,\phi_\kappa)$ also contains the summand
$\MF_c^L$, which $G_\kappa$ kills (Theorem~\ref{thm:gluing-general}). By
\cite[Example~4.5]{Teleman2014}, the algebraic Givental--Hori--Vafa
candidate for the mirror of the reduction at a regular level is the model
$(T,\phi_\kappa)$, whose category is $\MF(T,\phi_\kappa)$ (the sum of the
$\overline{\MF_c}$ over $c$, as in \S\ref{subsec:toric-equivalences}), and by
\cite[Remark~4.4]{Teleman2014} only its unitary part should count, namely
the summands at critical points whose image under $-\operatorname{Log}$ lies
in the interior of $Q_{\log|\kappa|}$: for $\log|\kappa|$ outside the image
of $m_x-m_w$ the reduction is empty, while for $\kappa>0$ the potential
$\phi_\kappa$ still has a nondegenerate critical point, its unique minimum
on $(\mathbf R_{>0})^3$. Indeed, in logarithmic coordinates
$\phi_\kappa(e^s)=\sum_p c_p\,e^{\langle p,s\rangle}$ with all $c_p>0$. Its
exponents $p$ are the points $\pi(v)$; those coming from $W_i$, which are
$(a,b,0)$, positively span the plane $\langle e_1,e_2\rangle$ and those
coming from $W_j$, which are $(d,0,c)$, positively span the plane
$\langle e_1,e_3\rangle$, since in each case they are the ray
generators of a complete fan. So they positively span $\mathbb R^3$, and
$0$ lies in the interior of their convex hull $\Delta_{ij}$. Hence the
function is strictly convex and proper on $\mathbb R^3$, with positive
definite Hessian $\sum_pc_pe^{\langle p,s\rangle}pp^{\mathsf T}$. Since the
coefficients are real, its minimum is a holomorphic critical point of
$\phi_\kappa$ whose complex Hessian is this real one; and $\exp$ is a local
biholomorphism, so the point is a Morse critical point of $\phi_\kappa$ on
$(\mathbf C^*)^3$ (\texttt{teleman\_offimage\_crit.py} in~\cite{GluingComputations} computes this point
for all fifteen pairs at levels on both sides of the image). So,
at regular levels, if the conjecture holds and the reduction is mirror to
the unitary part of its Givental--Hori--Vafa model (Teleman's Remark~4.4,
applied to the reduced space), the mirror of the part over $\eta$ would be
the unitary part of $\MF(T,\phi_\kappa)$, not the supported category
$\MF_c^{F_\kappa}$, in line with Teleman's Lesson~1. We do not use the conjecture as
an input, and none of our proofs depends on it.
\end{remark}

\subsection{Equivalences with the mirrors of Fano threefolds}
\label{subsec:toric-equivalences}
A Laurent polynomial $f$ on $(\mathbf C^*)^3$ with isolated critical points
has
\[
\MF(f):=\bigoplus_{c\in\mathbf C}\overline{\MF_c\bigl((\mathbf C^*)^3,f\bigr)},
\]
and by supported contact invariance (Corollary~\ref{cor:supported_contact})
and Proposition~\ref{prop:disjoint_supports} this category depends only on
the contact classes of the germs of $f$ at its critical points, not on the
critical values. If all critical points of $f$ are Morse, then
$\MF(f)\simeq\MorseCat{3}^{\oplus\mu(f)}\simeq\MorseCat{1}^{\oplus\mu(f)}$,
with $\mu(f)$ the total Milnor number
(Proposition~\ref{prop:morse_bott_clifford}). By Bernstein's theorem
\cite[Theorem~B]{Bernstein1975}, which bounds the number of isolated
solutions in the torus, counted with multiplicity, by the mixed volume,
$\mu(f)\leq3!\operatorname{Vol}(\operatorname{Newt}f)$,
since the logarithmic derivatives of $f$ have Newton polytopes contained in
$\operatorname{Newt}f$, and by Kouchnirenko's theorem
\cite{Kouchnirenko1976} equality holds when the origin is an interior point
and the coefficients are nondegenerate with respect to the Newton polytope.

We compare $\phi_{ij}$ with the Laurent polynomial $W_X$ listed in
\cite[Table~1]{CoatesCortiGalkinKasprzyk2016} for a Fano threefold $X$
attached to the pair: $X$ is the Fano threefold whose regularized quantum
period $\widehat G_X$, as tabulated in \cite{CoatesCortiGalkinKasprzyk2016},
agrees to order~$9$ with the period sequence of the Laurent polynomial
$f_{\Delta_{ij}}=\sum_vx^v$, the sum over the vertices of $\Delta_{ij}$.
Here $f_{\Delta_{ij}}$ is a Minkowski polynomial, since $\Delta_{ij}$ is
reflexive with only unimodular triangles and unit parallelograms as facets,
and for each of the fifteen $f_{\Delta_{ij}}$ exactly one of the $105$
quantum periods $\widehat G_X$ of \cite{CoatesCortiGalkinKasprzyk2016} agrees
with its period sequence to order~$9$, so the comparison determines $X$; the
Minkowski period sequences are moreover pairwise distinct by order~$9$
(\texttt{ccgk\_compare.pl} and
\texttt{minkowski\_check.pl} in~\cite{GluingComputations}). In the rows marked $\ast$,
$f_{\Delta_{ij}}$ is $W_X$ up to $\mathrm{GL}_3(\mathbb Z)$, so
$\operatorname{Newt}(W_X)\cong\Delta_{ij}$.
Fano threefolds are named as in \cite{CoatesCortiGalkinKasprzyk2016}, with
$MM_{r-n}$ the Mori--Mukai family $r$--$n$; in Picard rank~$4$ this
numbering is shifted by one with respect to the corrected Mori--Mukai list
for $n\geq3$, since \cite{CoatesCortiGalkinKasprzyk2016} insert the family
missed by Mori and Mukai as $4$--$2$ (rather than as $4$--$13$), so that
$MM_{4-11}$ is $\mathbf P^1\times\mathrm{Bl}_2\mathbf P^2$, with
$(-K)^3=42$.

\begin{proposition}[Equivalences for the toric pairs]
\label{prop:toric-equivalences}
For the fifteen pairs of toric del Pezzo surfaces and $\kappa=1$, with the
data of Table~\ref{tab:toric-equivalence}:
\begin{enumerate}[label=(\alph*)]
\item For the eleven pairs marked $\ast$, $\phi_{ij}$ and $W_X$ have only
Morse critical points and the same total Milnor number $\mu$, so
\[
\MF(\phi_{ij})\simeq\MF(W_X)\simeq\MorseCat{1}^{\oplus\mu}.
\]
For the seven of them in which $\Delta_{ij}$ is smooth, $X_{\Delta_{ij}}$ is
a smooth toric Fano threefold and
$\mu=3!\operatorname{Vol}(\Delta_{ij})=\chi(X_{\Delta_{ij}})$.
\item For $\mathrm{Bl}_1\mathbf P^2+\mathrm{Bl}_1\mathbf P^2$,
$\mathrm{Bl}_1\mathbf P^2+\mathrm{Bl}_2\mathbf P^2$ and
$\mathrm{Bl}_2\mathbf P^2+\mathrm{Bl}_2\mathbf P^2$, the Newton polytopes of
$\phi_{ij}$ and $W_X$ have different volumes, both potentials are Morse, and
$\mu(\phi_{ij})\neq\mu(W_X)$, so $\MF(\phi_{ij})\not\simeq\MF(W_X)$.
\item Only for $\mathbf P^2+\mathbf P^2$ is the equivalence in~(a)
compatible with the critical values up to an affine map:
$\overline{\MF_c(\phi_{00})}\simeq\overline{\MF_{2^{-1/3}c}(W_Q)}$ for
every $c$. For the other ten pairs of~(a), no affine map $c\mapsto\beta
c+\gamma$, $\beta\neq0$, carries the critical values of $\phi_{ij}$, with
multiplicities, onto those of $W_X$.
\end{enumerate}
\end{proposition}

\begin{proof}
(a) Each Morse critical point in dimension three contributes $\MorseCat{3}$
(Proposition~\ref{prop:morse_bott_clifford}), the contributions of distinct
points form a direct sum (Proposition~\ref{prop:disjoint_supports}), and
$\MorseCat{3}\simeq\MorseCat{1}$ by graded Clifford periodicity. If
$\Delta_{ij}$ is smooth, its facets are unimodular triangles, so the cones
over them form a smooth complete fan with
$3!\operatorname{Vol}(\Delta_{ij})$ maximal cones, and the Euler
characteristic of a smooth complete toric variety is the number of its
maximal cones \cite{Fulton1993}; the equality
$\mu=3!\operatorname{Vol}(\Delta_{ij})$ is computed, not derived, since the
nondegeneracy required by Kouchnirenko's theorem is not checked. (b)
The categories $\MorseCat{1}^{\oplus
\mu}$ have exactly $\mu$ indecomposable objects up to isomorphism and shift,
and this number is invariant under any additive equivalence. (c) For
$\phi_{00}$ this is Example~\ref{ex:toric-p2p2}. The numbers $\mu$, the
Morse property and the critical values were computed exactly: $\mu(f)$ is
the dimension over $\mathbb Q$ of
$\mathbb Q[x,y,z,t]/(x\partial_xf,y\partial_yf,z\partial_zf,1-txyz)$
(numerators), $f$ is Morse exactly when this ideal together with the
numerator of the determinant of the logarithmic Hessian is the unit ideal,
and the critical values with multiplicity are the roots of the
characteristic polynomial of multiplication by $f$ on the quotient algebra
(\texttt{dk\_fano\_mf.py} in~\cite{GluingComputations}). An affine map preserves the multiset of
multiplicities of the roots, read off from the squarefree factorization of
this characteristic polynomial, and multiplies the centred power sums
$s_k=\sum(c-\bar c)^k$ of the roots, which are rational, by $\beta^k$. For
$\mathbf P^1\times\mathbf P^1+S_j$, $j=1,\dots,4$, the multiplicity
patterns of $\phi_{ij}$ and $W_X$ differ, and for the other six pairs
$s_2(W_X)^3s_3(\phi_{ij})^2\neq s_2(\phi_{ij})^3s_3(W_X)^2$; this decides
the ten pairs exactly (\texttt{affine\_exact.py} in~\cite{GluingComputations}, which also checks that
the invariants agree for $\mathbf P^2+\mathbf P^2$). The volumes are computed
in \texttt{toric\_volumes.py}~\cite{GluingComputations}.
\end{proof}

\begingroup
\scriptsize
\begin{longtblr}[
  caption = {The glued potentials $\phi_{ij}$ of the toric pairs and the mirrors $W_X$; $\mathrm{vol}$ is $3!\operatorname{Vol}$ of the Newton polytope.},
  label = {tab:toric-equivalence},
]{
  width = \textwidth,
  colspec = {Q[l,wd=0.24\textwidth]Q[l,wd=0.11\textwidth]Q[l,wd=0.09\textwidth]Q[c,wd=0.085\textwidth]Q[c,wd=0.085\textwidth]Q[c,wd=0.085\textwidth]Q[c,wd=0.085\textwidth]Q[c,wd=0.1\textwidth]},
  colsep = 2pt,
  rowhead = 1,
  row{1} = {font=\bfseries},
  rowsep = 2pt,
  hline{1,2,Z} = {0.4pt},
}
Pair & $X$ & $\Delta_{ij}$ & $\mathrm{vol}(\phi_{ij})$ & $\mathrm{vol}(W_X)$ & $\mu(\phi_{ij})$ & $\mu(W_X)$ & $\MF$ equiv. \\
$\mathbf{P}^2+\mathbf{P}^2$ & $Q$$^\ast$ & 1 node & 6 & 6 & 3 & 3 & yes \\
$\mathbf{P}^2+\mathbf{P}^1\times\mathbf{P}^1$ & $MM_{3-28}$$^\ast$ & smooth & 8 & 8 & 8 & 8 & yes \\
$\mathbf{P}^2+\mathrm{Bl}_1\mathbf{P}^2$ & $MM_{2-31}$$^\ast$ & 1 node & 8 & 8 & 6 & 6 & yes \\
$\mathbf{P}^2+\mathrm{Bl}_2\mathbf{P}^2$ & $MM_{4-12}$$^\ast$ & smooth & 10 & 10 & 10 & 10 & yes \\
$\mathbf{P}^2+\mathrm{Bl}_3\mathbf{P}^2$ & $MM_{5-2}$$^\ast$ & smooth & 12 & 12 & 12 & 12 & yes \\
$\mathbf{P}^1\times\mathbf{P}^1+\mathbf{P}^1\times\mathbf{P}^1$ & $MM_{3-27}$$^\ast$ & smooth & 8 & 8 & 8 & 8 & yes \\
$\mathbf{P}^1\times\mathbf{P}^1+\mathrm{Bl}_1\mathbf{P}^2$ & $MM_{4-11}$$^\ast$ & smooth & 10 & 10 & 10 & 10 & yes \\
$\mathbf{P}^1\times\mathbf{P}^1+\mathrm{Bl}_2\mathbf{P}^2$ & $MM_{4-11}$$^\ast$ & smooth & 10 & 10 & 10 & 10 & yes \\
$\mathbf{P}^1\times\mathbf{P}^1+\mathrm{Bl}_3\mathbf{P}^2$ & $MM_{5-3}$$^\ast$ & smooth & 12 & 12 & 12 & 12 & yes \\
$\mathrm{Bl}_1\mathbf{P}^2+\mathrm{Bl}_3\mathbf{P}^2$ & $MM_{4-6}$$^\ast$ & 2 nodes & 14 & 14 & 10 & 10 & yes \\
$\mathrm{Bl}_2\mathbf{P}^2+\mathrm{Bl}_3\mathbf{P}^2$ & $MM_{4-6}$$^\ast$ & 2 nodes & 14 & 14 & 10 & 10 & yes \\
$\mathrm{Bl}_1\mathbf{P}^2+\mathrm{Bl}_1\mathbf{P}^2$ & $MM_{2-29}$ & 2 nodes & 10 & 8 & 4 & 5 & no \\
$\mathrm{Bl}_1\mathbf{P}^2+\mathrm{Bl}_2\mathbf{P}^2$ & $MM_{4-9}$ & 1 node & 12 & 10 & 9 & 5 & no \\
$\mathrm{Bl}_2\mathbf{P}^2+\mathrm{Bl}_2\mathbf{P}^2$ & $MM_{4-9}$ & 1 node & 12 & 10 & 7 & 5 & no \\
$\mathrm{Bl}_3\mathbf{P}^2+\mathrm{Bl}_3\mathbf{P}^2$ & $MM_{4-3}$ & 4 nodes & 16 & 12 & $\infty$ & $\infty$ & open \\
\end{longtblr}
\endgroup
Here $\Delta_{ij}$ is reflexive in all fifteen rows, and its only lattice
points are its vertices and the origin; ``smooth'' means that
$X_{\Delta_{ij}}$ is smooth, and otherwise its singularities are ordinary
double points, one for each parallelogram facet. The symbol $\infty$ means
that the critical locus has a positive-dimensional component.

So among the fourteen decided rows the equivalence holds exactly in those in
which $\phi_{ij}$ and $W_X$ have the same Newton polytope. By
Proposition~\ref{prop:toric-quotient}, $\phi_{ij}$ is the potential of the toric
quotient $X_{\Delta_{ij}}=(S_i\times S_j)/\!\!/_0\mathbf C^*$, with the coefficients
produced by the quotient, while in the rows marked $\ast$ the mirror
$W_X=f_{\Delta_{ij}}$ is the potential of the same toric variety with all
coefficients $1$: the two differ only in their coefficients. The category
$\MF$ of a Morse potential depends only on $\mu$, and here
$\mu(\phi_{ij})=\mu(W_X)$ by computation; this would follow from a path of
coefficients joining them along which the critical points stay Morse and in
the torus, but we have not checked that such a path exists. In the smooth rows
$\mu$ equals the normalized volume of the common polytope, the value that
Kouchnirenko's theorem gives for nondegenerate coefficients; in the nodal
rows marked $\ast$ both potentials fall short of it by the same amount. In the three rows of~(b) the
mirror $W_X$ of \cite{CoatesCortiGalkinKasprzyk2016} has a smaller Newton
polytope than $\phi_{ij}$; another mirror of the same $X$, related to it by a
mutation, may have a different number of critical points on the torus. The
equivalence in~(a) is abstract: it forgets the critical values, and hence
the coefficients, which the periods do see. In terms of
Theorem~\ref{thm:gluing-general}, when the multiplier separates $R_c$ for
every $c$, an equivalence as in~(a) identifies $\MF(W_X)$ with
$\MF^{C_0}\oplus\MF^L$, of which the gluing functor sees only $\MF^{C_0}$.

\begin{remark}[The row $\mathrm{Bl}_3\mathbf P^2+\mathrm{Bl}_3\mathbf P^2$]
\label{rem:bl3bl3}
For this row both potentials have a positive-dimensional critical locus, and
Proposition~\ref{prop:toric-equivalences} does not compare them. Their
critical loci can be described completely, and the categories decomposed by
localization sequences as in \cite[\S5, (5.1)]{eladji-formal-completions}. Write
$\omega=e^{2\pi i/3}$,
\[
\begin{gathered}
\mathcal P_\times=\overline{\MF^t_0\bigl(\operatorname{Spf}\mathbf
C[[u,v,w]],u^2v^2+w^2\bigr)},\\
\mathcal P_D=\overline{\MF^t_0\bigl(\operatorname{Spf}\mathbf
C[[u,v,w]],u^2v+w^2\bigr)},\\
\mathcal A_3=\overline{\MF_0\bigl(\operatorname{Spf}\mathbf
C[[u,v,w]],u^4+v^2+w^2\bigr)},
\end{gathered}
\]
where $\MF^t_0$ denotes the torsion categories, supported at the closed
point: the germs defining $\mathcal P_\times$ and $\mathcal P_D$ have
non-isolated singularities, and the kernel of supported localization at a
point is the torsion category, as in \cite[\S5]{eladji-formal-completions}.
As there, $\MBcat{Z;[\delta]}$ is the split Morse--Bott category
$\Dtwo(Z;\Cliff(N,q))$ of a smooth critical curve $Z$ with quadratic normal
bundle $(N,q)$, labelled by the discriminant square class $[\delta]$ of $q$,
and the categories $\mathcal C$ below are the torsion formal categories
$\overline{\MF^t_c(\mathfrak X_S,\widehat W)}$ of the curves $S$ in their
fibres; the localization sequences hold after idempotent completion. The
transverse discriminants below are the determinants of the Hessian on a
normal frame $n_1,n_2$ with $\det[\tau,n_1,n_2]=1$, $\tau$ a tangent
vector (equivalently, as rational functions, $e_2/(\tau\cdot\tau)$, with
$e_2$ the sum of the principal $2\times2$ minors of the Hessian), whose
square class does not depend on the choices. Each of the punctured curves
$C_k^\circ$ and $C^\circ$ below, and the curve $\Gamma$, is a complete
intersection in an affine open subset of the torus, with nondegenerate
normal Hessian, so the Morse--Bott criterion for affine
complete intersections \cite[Lemma~4.10]{eladji-formal-completions} gives the
global splitting.
\begin{itemize}
\item \emph{The glued potential.} Here
$\phi_{44}=W_4(x,y)+W_4(z,x)=2x+xy+xz+y+z+\frac2x+\frac1y+\frac1z
+\frac1{xy}+\frac1{xz}$. Since $W_4+2=(1+x)(1+y)(1+\frac1{xy})$, the
potential is constant, equal to $-4$, on the plane $\{x=-1\}$, so that
$\phi_{44}+4=sG$ with $s=x+1$ and $G(0,y,z)=\partial_x\phi_{44}(-1,y,z)=
(y+z)(yz-1)/(yz)$. The critical locus is
\[
\begin{gathered}
C_1\cup C_2\cup\{(1,\pm1,\pm1),\ (\omega,\omega,\omega),\
(\bar\omega,\bar\omega,\bar\omega)\},\\
C_1=\{x=-1,\ yz=1\},\qquad C_2=\{x=-1,\ y=-z\}.
\end{gathered}
\]
The curves $C_1\cong C_2\cong\mathbf C^*$ lie in the critical value $-4$
and meet transversally at the two points $p_\pm=(-1,\pm i,\mp i)$. On
$C_k^\circ=C_k\setminus\{p_+,p_-\}$, a complete intersection, with ideal
$(x+1,yz-1)$ or $(x+1,y+z)$, in the affine open subset $\{y^2+1\neq0\}$ of
the torus, the transverse discriminant is $-(t^2+1)^2$ times a unit square,
$t=z$. A nondegenerate rank-$2$ form with square discriminant has two
isotropic line subbundles, so it is hyperbolic on $L\oplus L^{-1}$, and
$\operatorname{Pic}(C_k^\circ)=0$; so the Morse--Bott category is
untwisted, $\MBcat{C_k^\circ}$. At $p_\pm$ the function $G(0,y,z)$ has a node, and
$\frac12\partial_x^2\phi_{44}=-2\neq0$, so the splitting lemma in $s$ gives
the formal contact class of $u^2v^2+w^2$. The six isolated points are Morse,
with critical values $-4$ at $(1,-1,-1)$, $4$ at $(1,1,-1)$ and $(1,-1,1)$,
$12$ at $(1,1,1)$, and $-6$ at $(\omega,\omega,\omega)$ and
$(\bar\omega,\bar\omega,\bar\omega)$. Hence, with $\mathcal C_{\phi,-4}$ the
torsion category of $C_1\cup C_2$ in the fibre over $-4$, there is a
Verdier localization sequence
\[
\mathcal P_\times\oplus\mathcal P_\times\longrightarrow\mathcal C_{\phi,-4}
\longrightarrow\MBcat{C_1^\circ}\oplus\MBcat{C_2^\circ},
\qquad
\textstyle\bigoplus_c\overline{\MF_c(\phi_{44})}\simeq\mathcal
C_{\phi,-4}\oplus\MorseCat{3}^{\oplus6}.
\]
\item \emph{The mirror $W_X$ of $X=MM_{4-3}$ in
\cite{CoatesCortiGalkinKasprzyk2016}, the family with $(-K_X)^3=28$,}
\[
W_X=\frac{x^2}{y^2z}+x+\frac{2x}{y}+y+z+\frac{2y}{x}+\frac1x+\frac{y}{x^2},
\]
named in the CCGK numbering used throughout this section. Here
$z\partial_zW_X=0$ gives
$z=\pm x/y$. The branch $z=-x/y$ contains one curve, $C=\{x=-1,\ yz=1\}\cong
\mathbf C^*$, in the critical value $-2$; indeed
$W_X(-1,y,z)+2=(yz-1)^2/(y^2z)$. With $t=y$, the transverse discriminant
along $C$ is $4t(t-1)$ times a unit square. On $C^\circ=C\setminus\{p\}$,
$p=(-1,1,1)$, a complete intersection, with ideal $(x+1,yz-1)$, in the
affine open subset $\{y\neq1\}$ of the torus, the curve is Morse--Bott with
the nontrivial class $[t(t-1)]$ of
$\mathcal O(C^\circ)^*/\mathcal O(C^\circ)^{*2}$. At $p$ the transverse form drops to
rank~$1$. The splitting lemma gives $W_X+2\simeq w^2+g(u,v)$ with
$j^2g=0$; since the critical locus near $p$ is the smooth curve $C$, after a
change of coordinates $g=v^2k(u,v)$; the transverse discriminant is
$k(u,0)$ up to unit squares and has a simple zero, so $u'=k$ is a
coordinate and $g=u'v^2$. This is the formal contact class of $u^2v+w^2$. The branch $z=x/y$ contains the Morse point $(1,1,1)$, with
critical value $10$, and the point $(1,-1,-1)$, with critical value $-6$,
where the Hessian has corank~$1$ and the local Milnor number is~$3$, so that
the germ is of type $A_3$. Hence
\[
\begin{gathered}
\mathcal P_D\longrightarrow\mathcal C_{W_X,-2}\longrightarrow
\MBcat{C^\circ;[t(t-1)]},\\
\textstyle\bigoplus_c\overline{\MF_c(W_X)}\simeq\mathcal C_{W_X,-2}\oplus
\mathcal A_3\oplus\MorseCat{3}.
\end{gathered}
\]
\end{itemize}
The two decompositions have different shapes: two untwisted Morse--Bott
curves glued at two points of type $u^2v^2+w^2$, plus six Morse points, for
$\phi_{44}$; one twisted Morse--Bott curve completed by one point of type
$u^2v+w^2$, plus an $A_3$ point and one Morse point, for $W_X$. Turning this
into a proof that the two categories are not equivalent would require
invariants of the curve categories $\mathcal C_{\phi,-4}$ and
$\mathcal C_{W_X,-2}$, which are not split by the localization sequences in
general; we leave this open.

The decomposition also depends on the Laurent polynomial chosen as mirror of
$X$. The polynomial used for the same family in
\cite{eladji-formal-completions}, where $X$ is labelled $MM_{4-2}$, in the
corrected Mori--Mukai numbering (shifted by one from the CCGK numbering, as
recalled before Proposition~\ref{prop:toric-equivalences}),
$W'=x+\frac{2x}{yz}+\frac{x}{y^2z^2}+yz^2+2yz+y+\frac{2}{yz}+\frac1x$, has
the same period sequence as $W_X$ up to order~$8$ (computed), but its
critical locus is the curve
$\Gamma=\{z=-1,\ xy-x+y=0\}$, in the critical value $-2$, and the Morse point
$(\frac12,1,1)$, in the critical value $10$. With $t=y$, $\Gamma\cong\mathbf
C^*\setminus\{1\}$ and its transverse discriminant is $-4(t-1)^3/t^2$, which
does not vanish on $\Gamma$, so
$\bigoplus_c\overline{\MF_c(W')}\simeq\MBcat{\Gamma;[1-t]}\oplus\MorseCat{3}$,
as recorded in \cite{eladji-formal-completions}. In both cases the
discriminant vanishes at $y=1$: for $W'$ this point is not on the torus,
since $x=t/(1-t)$ on $\Gamma$, while for $W_X$ it is the point of type
$u^2v+w^2$, and $W_X$ has in addition an $A_3$ point. (These descriptions
were obtained by exact computation in~\cite{GluingComputations}:
\texttt{bl3bl3\_critlocus.py}, \texttt{bl3bl3\_localization.py}, and
\texttt{bl3bl3\_certificates.py},
which certifies the completeness of the critical loci, the local Milnor
numbers, the discriminants and the period of $W'$; \texttt{verify\_nonstar\_rows.py}
recomputes the volumes, Milnor numbers and periods of the four rows without
$\ast$.)
\end{remark}

\subsection{Examples: toric threefolds from toric surfaces}
\label{subsec:toric-examples}
When one of the two surfaces is $\mathbf P^1\times\mathbf P^1$, its
potential splits as $W_1(z,w)=(w+w^{-1})+(z+z^{-1})$, and
Lemma~\ref{lem:gluing-split} applies.

\begin{proposition}[Gluing with $\mathbf P^1\times\mathbf P^1$]
\label{prop:gluing-p1p1}
Let $S$ be a toric del Pezzo surface with potential $W_S(x,y)$, and let
$\kappa>0$. The gluing of $W_S$ with $W_1(z,w)$ along $w=\kappa x$ is
\[
W_S(x,y)+W_1(z,\kappa x)=W'_{S,\kappa}(x,y)+\Bigl(z+\frac1z\Bigr),
\qquad
W'_{S,\kappa}=W_S+\kappa x+\frac1{\kappa x}.
\]
Its Newton polytope is the free sum of $\operatorname{Newt}(W'_{S,\kappa})$
and the segment $[-1,1]e_3$, so the toric threefold it defines is
$S'\times\mathbf P^1$, where $S'$ is the toric surface whose fan has the rays
of $S$ together with $\pm e_1$. Moreover, after idempotent completion,
\[
\overline{\MF_c(\phi)}\simeq\bigoplus_{\varepsilon=\pm1}
\overline{\MF_{c-2\varepsilon}\bigl((\mathbf C^*)^2,W'_{S,\kappa}\bigr)}
\widehat\otimes_{\mathbf C}\MorseCat{1}.
\]
For $S=\mathbf P^2$, $\mathbf P^1\times\mathbf P^1$,
$\mathrm{Bl}_1\mathbf P^2$, $\mathrm{Bl}_2\mathbf P^2$,
$\mathrm{Bl}_3\mathbf P^2$, the surface $S'$ is $\mathrm{Bl}_1\mathbf P^2$,
$\mathbf P^1\times\mathbf P^1$, $\mathrm{Bl}_2\mathbf P^2$,
$\mathrm{Bl}_2\mathbf P^2$, $\mathrm{Bl}_3\mathbf P^2$, and the threefold
$S'\times\mathbf P^1$ is $MM_{3-28}$, $MM_{3-27}=(\mathbf P^1)^3$,
$MM_{4-11}$, $MM_{4-11}$, $MM_{5-3}$.
\end{proposition}

\begin{proof}
The displayed identity is the definition, and the category is
Lemma~\ref{lem:gluing-split} with $g_Z=z+z^{-1}$, whose critical points
$z=\pm1$ are Morse with values $\pm2$, each contributing $\MorseCat{1}$. The
Newton polytope of a sum of Laurent polynomials in disjoint sets of variables
is the free sum of their Newton polytopes, and the face fan of a free sum of
polytopes containing the origin in their interiors is the product of their
face fans; so the toric variety is the product. Since $\kappa>0$, the
coefficients $1+\kappa$ (when $W_S$ contains $x$) and $1+\kappa^{-1}$ (when
$W_S$ contains $x^{-1}$) do not vanish, and the exponents of $W'_{S,\kappa}$
are those of $W_S$ together with $\pm e_1$. For $\mathbf P^2$ this adds the
ray $-e_1$, which gives the fan of $\mathrm{Bl}_1\mathbf P^2$; for
$\mathrm{Bl}_1\mathbf P^2$, with rays $e_1,e_1+e_2,e_2,-e_1-e_2$, it adds
$-e_1$, which gives the five rays $e_1,e_1+e_2,e_2,-e_1,-e_1-e_2$ in cyclic
order; the relations $v_{k-1}+v_{k+1}=-(D_k^2)v_k$ give self-intersections
$0,-1,-1,-1,0$, which is the fan of $\mathrm{Bl}_2\mathbf P^2$; the fans of $\mathbf P^1\times\mathbf P^1$,
$\mathrm{Bl}_2\mathbf P^2$ and $\mathrm{Bl}_3\mathbf P^2$ already contain
$\pm e_1$. When the surface is the first factor, as in
$\mathbf P^1\times\mathbf P^1+S_j$, the first potential splits instead:
$\phi_{1j,\kappa}=(y+y^{-1})+\bigl(x+x^{-1}+W_j(z,\kappa x)\bigr)$, and the
Thom--Sebastiani theorem \cite[Theorem~4.1.3]{Preygel2011} applies in the
same way. Here $W_j$ is glued along its second variable, and the polygon of
$x+x^{-1}+W_j(z,\kappa x)$ is that of $W_j$ with the two coordinates
exchanged, together with $\pm$ the $w$-direction; since each of
$W_0,\ldots,W_4$ is symmetric in its two variables, this is again the fan of
$S_j$ with $\pm e_1$ added. The identification of $S'\times\mathbf P^1$ with the
listed families is Table~\ref{tab:toric-equivalence}: $MM_{3-28}$ is
$\mathbf P^1\times\mathrm{Bl}_1\mathbf P^2$, and $MM_{4-11}$ and $MM_{5-3}$
are the products of $\mathbf P^1$ with the del Pezzo surfaces of degree $7$
and $6$.
\end{proof}

In this way gluing with $\mathbf P^1\times\mathbf P^1$ along the diagonal
direction $x$ is a toric operation: it adds the rays $\pm e_1$ to the fan of
$S$ (a blowup of $S$ at a torus-fixed point, or nothing) and
multiplies by $\mathbf P^1$. At $\kappa=1$, where $\phi_{1j}$ and the
gluing of $W_j$ with $W_1$ agree after exchanging $y$ and $z$, the numbers of
critical points, $2\chi(S')=8,8,10,10,12$, are the values of $\mu$ in
Table~\ref{tab:toric-equivalence}.

\begin{example}[$\mathbf P^1\times\mathbf P^1+\mathbf P^1\times\mathbf P^1$
and $(\mathbf P^1)^3$]
\label{ex:toric-p1p1}
Here
\[
\phi_{11,\kappa}=(1+\kappa)x+\frac{1+\kappa^{-1}}{x}+y+\frac1y+z+\frac1z,
\]
the Hori--Vafa potential of $(\mathbf P^1)^3$ with the coefficients of
$x^{\pm1}$ changed. Put $q=(1+\kappa)(1+\kappa^{-1})=2+\kappa+\kappa^{-1}$.
For $q\neq0$, that is $\kappa\neq-1$, the eight critical points are Morse,
with critical values $\pm2\sqrt q\pm2\pm2$, so
$\MF(\phi_{11,\kappa})\simeq\MorseCat{1}^{\oplus8}$. For $\kappa=1$ the
values are $\pm4\pm2\pm2$, and for $\kappa=\omega$ a primitive cube root of
unity, $q=1$ and rescaling $x$ turns $\phi_{11,\omega}$ into the monotone
mirror $x+x^{-1}+y+y^{-1}+z+z^{-1}$ of $(\mathbf P^1)^3$.

The critical points of $W_1$ are $(\pm1,\pm1)$, so $K_{11}=\{1,-1\}$, and
$\kappa=-1$ is excluded. For $\kappa=1$, every critical point
$(\pm1,\pm1,\pm1)$ of $\phi_{11}$ is a common critical point: $C_0=R_c$ and
$L=\varnothing$ at every critical value. By
Theorem~\ref{thm:gluing-general}(d),
\[
\overline{\MF^{F_1}_c\bigl((\mathbf C^*)^4,\Phi_{11}\bigr)}\simeq
\overline{\MF_c(\phi_{11})\widehat\otimes_{\mathbf C}\MorseCat{1}}\simeq
\MorseCat{4}^{\oplus m_c},
\]
with $m_c=1,2,2,2,1$ at $c=8,4,0,-4,-8$, and conversely
$\overline{\MF_c(\phi_{11})}\simeq\overline{\MF_c^{F_1}(\Phi_{11})
\widehat\otimes_{\mathbf C}\MorseCat{1}}$: for this pair the gluing functor kills no
summand.
\end{example}

\begin{example}[$\mathbf P^2+\mathbf P^1\times\mathbf P^1$ and
$\mathbf P^1\times\mathrm{Bl}_1\mathbf P^2$]
\label{ex:toric-p2p1p1}
Here
\[
\phi_{01,\kappa}=\Bigl((1+\kappa)x+y+\frac1{xy}+\frac1{\kappa x}\Bigr)
+\Bigl(z+\frac1z\Bigr),
\]
and for $\kappa\neq-1$ the first summand is a Hori--Vafa potential of
$\mathrm{Bl}_1\mathbf P^2$, with rays $e_1,e_2,-e_1-e_2,-e_1$ (for
$\kappa=-1$ the monomial $x$ cancels). The critical
points of $W_0$ are $(\zeta,\zeta)$ with $\zeta^3=1$, and those of $W_1$ are
$(\pm1,\pm1)$, so $K_{01}=\{\varepsilon\zeta^{-1}:\varepsilon=\pm1,\
\zeta^3=1\}$, six values. For $\kappa=\varepsilon\zeta^{-1}$ the common
critical points are $(\zeta,\zeta,\pm1)$: indeed $\kappa\zeta=\varepsilon$
and $1/(\kappa\zeta)=\varepsilon$, so $(\zeta,\zeta)$ is still critical for
the first summand. The logarithmic Hessian of the first summand there is
\[
\begin{pmatrix}2\zeta+2\varepsilon&\zeta\\\zeta&2\zeta\end{pmatrix},
\qquad\det=\zeta(3\zeta+4\varepsilon)\neq0,
\]
since $|3\zeta|\neq|4\varepsilon|$, and $z=\pm1$ are Morse points of
$z+z^{-1}$. By Theorem~\ref{thm:gluing-general}(d), for each
$\kappa=\varepsilon\zeta^{-1}$,
\[
\overline{\MF^{F_\kappa}_c\bigl((\mathbf C^*)^4,\Phi_{01}\bigr)}\simeq
\MorseCat{4}\quad\text{at } c=3\zeta+2\varepsilon\pm2,
\]
and zero at all other $c$. For $\kappa=1$ these are $c=7$ and $c=3$; the
glued potential $\phi_{01}$ has eight Morse critical points, so the other
six form $L$, and the gluing functor kills them. All eight are recovered by
Theorem~\ref{thm:gluing-general}(e), and
$\MF(\phi_{01})\simeq\MorseCat{1}^{\oplus8}\simeq\MF(W_{MM_{3-28}})$ by
Proposition~\ref{prop:toric-equivalences}.
\end{example}

\begin{example}[$\mathbf P^2+\mathbf P^2$ and the quadric threefold]
\label{ex:toric-p2p2}
Here $\Phi_{00}=x+y+\frac1{xy}+z+w+\frac1{zw}$ has the nine Morse critical
points $(\zeta,\zeta,\eta,\eta)$, $\zeta^3=\eta^3=1$, so
$K_{00}=\{1,\omega,\omega^2\}$. For $\kappa^3=1$, the common critical points
are $(\zeta,\zeta,\kappa\zeta)$, with values $3(1+\kappa)\zeta$, and the
logarithmic Hessian of
$\phi_{00,\kappa}=(1+\kappa)x+y+z+\frac1{xy}+\frac{\kappa^2}{xz}$ there is
\[
\zeta\begin{pmatrix}2(1+\kappa)&1&\kappa\\1&2&0\\\kappa&0&2\kappa\end{pmatrix},
\qquad\det=6\kappa(1+\kappa)\zeta^3\neq0.
\]
By Theorem~\ref{thm:gluing-general}(d),
$\overline{\MF_c^{F_\kappa}(\Phi_{00})}\simeq\MorseCat{4}\simeq\MorseCat{2}$
at $c=3(1+\kappa)\zeta$ and zero elsewhere; taking the three translates
together, each of the nine critical points of $\Phi_{00}$ contributes one
$\MorseCat{4}$, on the divisor $F_\kappa$ with $\kappa=\eta/\zeta$. For
$\kappa=1$ the total Milnor number of $\phi_{00}$ is $3$, so $L=\varnothing$;
for $\kappa=\omega^{\pm1}$ it is $6$, and $L$ consists of three further Morse
points, at the values $c$ with $c^3=81$ (\texttt{dk\_mu.py} in~\cite{GluingComputations}).

For $\kappa=1$ the glued potential is a mirror of the quadric threefold $Q$:
with $\beta=2^{1/3}$, the substitution $(x,y,z)=(\beta X/2,\beta Y,\beta Z)$
gives
\[
\phi_{00}\Bigl(\frac{\beta X}2,\beta Y,\beta Z\Bigr)=\beta\,W_Q(X,Y,Z),
\qquad W_Q=X+Y+Z+\frac1{XY}+\frac1{XZ},
\]
the Laurent polynomial of $Q$ in \cite{CoatesCortiGalkinKasprzyk2016}, so
$\pi_{\phi_{00}}(t)=\widehat G_Q(\beta t)$, and pullback along the
substitution identifies $\overline{\MF_c(\phi_{00})}$ with
$\overline{\MF_{c/\beta}(W_Q)}$ for every $c$, the critical values being
$6\zeta$ and $6\beta^{-1}\zeta$. The toric threefold $X_{\Delta_{00}}$ is a
degeneration of $Q$. Indeed, by Proposition~\ref{prop:toric-quotient}(a),
\[
Q_0=\Delta_{00}^\circ=\{m_x,m_y,m_z\geq-1,\ m_x+m_y\leq1,\ m_x+m_z\leq1\}
=3R-(1,1,1),
\]
where $R=\{a,b,c\geq0,\ a+b\leq1,\ a+c\leq1\}$ is the pyramid over the unit
square with lattice points $0$, $e_1$, $e_2$, $e_3$, $e_2+e_3$ and no others.
The lattice polytope $R$ is normal, so it embeds $X_{\Delta_{00}}=X_R$ in
$\mathbf P^4$, with coordinates $X_0,X_1,X_2,X_3,X_4$ attached to these five
points, as the projectively normal toric variety cut out by the binomials of
the affine relations among them; up to multiples, the only one is that
the points $0$ and $e_2+e_3$ have the same sum as the points $e_2$ and $e_3$,
so, with $X_0,X_1,X_2,X_3,X_4$ attached to $0,e_1,e_2,e_3,e_2+e_3$,
\[
X_{\Delta_{00}}=\{X_0X_4=X_2X_3\}\subset\mathbf P^4,
\]
the quadric cone with vertex $[0:1:0:0:0]$, which is its node, and
$-K_{X_{\Delta_{00}}}=3H$ with $(-K)^3=54=(-K_Q)^3$. The family
$\{X_0X_4-X_2X_3+tX_1^2=0\}$ is a flat degeneration of the smooth quadric
$Q$, $t\neq0$, to $X_{\Delta_{00}}$. Thus two copies of the mirror of $\mathbf P^2$, glued along the
diagonal $w=x$, give the mirror of the quadric threefold, and the gluing
functor maps its three Morse summands faithfully, each tensored with
$\MorseCat{1}$, into the Thom--Sebastiani category of $\mathbf P^2\times\mathbf P^2$.
\end{example}

\begin{example}[$\mathbf P^2+\mathbf P^3$ along a two-dimensional torus]
\label{ex:p2p3}
Gluing also works along tori of higher dimension
(Remark~\ref{rem:gluing-higher-tori}). Let
\[
f(x',y',z')=x'+y'+z'+\frac{1}{x'y'z'},\qquad
g(x,y)=x+y+\frac{1}{xy}
\]
be the mirrors of $\mathbf P^3$ and $\mathbf P^2$, and glue them along the
subtorus $\{x-\kappa x'=0,\ y-\delta y'=0\}$, the zero scheme of
$(x-\kappa x',\,y-\delta y')$, for $(\kappa,\delta)\in(\mathbf C^*)^2$. In
the setting of Theorem~\ref{thm:gluing-general} this is $Y=(\mathbf C^*)^2$
with coordinates $(x',y')$, $X=\mathbf C^*_{z'}$ and $Z$ a point, so
$A=X\times Y=(\mathbf C^*)^3$, $B=Y=(\mathbf C^*)^2$, $m=2$, and the
translation is $(\kappa,\delta)$. The glued potential, on the torus with
coordinates $(x',y',z')$, is
\[
\phi_{\kappa,\delta}=f(x',y',z')+g(\kappa x',\delta y')
=(1+\kappa)x'+(1+\delta)y'+z'+\frac{1}{\kappa\delta\,x'y'}+\frac{1}{x'y'z'}.
\]

\emph{Critical points of the pieces.} The critical points of $f$ are
$(\eta,\eta,\eta)$ with $\eta^4=1$, with value $4\eta$, and those of $g$ are
$(\zeta,\zeta)$ with $\zeta^3=1$, with value $3\zeta$; all are
nondegenerate. A common critical point needs $(x',y')=(\eta,\eta)$ and
$(\kappa\eta,\delta\eta)=(\zeta,\zeta)$, so
\[
K(f,g)=\{(w,w):\ w^{12}=1\},
\]
twelve translations, and for $(\kappa,\delta)=(w,w)\in K(f,g)$ there is
exactly one common point, since $w=\zeta\eta^{-1}$ determines $\zeta$ and
$\eta$ ($\mu_{12}=\mu_3\times\mu_4$); its value is $3\zeta+4\eta$. For
$(\kappa,\delta)\notin K(f,g)$ the gluing functor is zero by
Theorem~\ref{thm:gluing-general}(b).

\emph{The translation $(1,1)$.} Here
$\phi_{1,1}=2x'+2y'+z'+(x'y')^{-1}+(x'y'z')^{-1}$. Its logarithmic
derivatives in $x'$ and $y'$ differ by $2x'-2y'$, so $x'=y'$; the
derivative in $z'$ gives $z'^2x'^2=1$; and the derivative in $x'$ then
gives $z'^3+z'^2=2$ if $x'z'=1$ and $z'^3+z'^2=-2$ if $x'z'=-1$. So
$\phi_{1,1}$ has six distinct critical points (the two cubics have
nonzero discriminants and no common root), which is the normalized volume
of its Newton polytope; by Bernstein's bound \cite[Theorem~B]{Bernstein1975},
recalled in \S\ref{subsec:toric-equivalences}, each has multiplicity one,
so they are all Morse. Exactly one of them has vanishing
multiplier: the point $(1,1,1)$, coming from the critical points $(1,1,1)$
of $f$ and $(1,1)$ of $g$, at the value $7$, which is a simple critical value
of $\phi_{1,1}$; at $(1,1,1)$ the logarithmic Hessian is
$\left(\begin{smallmatrix}4&2&1\\2&4&1\\1&1&2\end{smallmatrix}\right)$, of
determinant $20$. Theorem~\ref{thm:gluing-general}(d), with $m=2$ and
$\dim A+\dim B=5$, gives
\[
\overline{\MF_7^{F_{1,1}}(A\times B,f\boxplus g)}\simeq\MorseCat{5}\simeq
\MorseCat{1},\qquad
\overline{\MF_7(\phi_{1,1})}\simeq\MorseCat{3}\simeq\MorseCat{1},
\]
and $G_{1,1}$ is faithful and not full on $\MF_7(\phi_{1,1})$: by~(d) it is
$E\mapsto\psi^*E\boxtimes k_U$ with $U=t_1^2+t_2^2$, so on morphisms it is
$a\mapsto a\otimes1$ into $\operatorname{Hom}(E,E')\otimes\Cliff_2$, which is
injective and not surjective. At the five other critical values the
multiplier is nonzero and $G_{1,1}$ vanishes. At every $(w,w)\in K(f,g)$
with $w\neq-1$ the common point is again a Morse point of $\phi_{w,w}$, at
the value $3\zeta+4\eta$, so~(d) applies there too: the category of
$f\boxplus g$ supported on $F_{w,w}$ at that value is $\MorseCat{1}$, and
$G_{w,w}$ is faithful and not full on $\MF^{C_0}_{3\zeta+4\eta}(\phi_{w,w})$. At $w=-1$ the
coefficients $1+\kappa$ and $1+\delta$ vanish, and the common point is not
Morse.

\emph{The toric variety.} For $\kappa,\delta\neq-1$ the exponents of
$\phi_{\kappa,\delta}$ are $e_1$, $e_2$, $e_3$, $-e_1-e_2-e_3$ and
$-e_1-e_2$; the Newton polytope has no other lattice points than these and
the origin, and its six facets are unimodular triangles. The first four
exponents are the rays of the fan of $\mathbf P^3$, and
$-e_1-e_2=e_3+(-e_1-e_2-e_3)$ subdivides the cone spanned by $e_3$ and
$-e_1-e_2-e_3$; so the face fan of the Newton polytope is the fan of the
blow-up of $\mathbf P^3$ along a torus-invariant line, the Fano threefold
$MM_{2-33}$. But $\phi_{1,1}$ is not the Givental mirror of
$\mathrm{Bl}_{\mathrm{line}}\mathbf P^3$ for the monotone class, which has
all coefficients $1$:
under the rescalings of the torus and of the potential, the coefficients
$c$ of a Laurent polynomial with these five exponents have the single
invariant
\[
J=\frac{c_{e_1}\,c_{e_2}\,c_{-e_1-e_2}^{\,4}}{c_{e_3}^{\,3}\,
c_{-e_1-e_2-e_3}^{\,3}},
\qquad
J(\phi_{\kappa,\delta})=\frac{(1+\kappa)(1+\delta)}{(\kappa\delta)^4},
\]
attached to the relation $e_1+e_2+4(-e_1-e_2)=3e_3+3(-e_1-e_2-e_3)$, and
$J(\phi_{1,1})=4\neq1$. (Up to rescaling, $\phi_{\kappa,\delta}$ is the
Hori--Vafa potential of the same variety for a complexified K\"ahler class
$\omega$ with $e^{-\int_\beta\omega}=J$, where $\beta$ is the class of this
relation, which has $-K\cdot\beta=0$.) Accordingly the periods begin
$1,0,0,24,96,0,1440,\ldots$ for $\phi_{1,1}$ and $1,0,0,6,24,0,90,\ldots$ for
the Givental mirror. The translations with $J=1$, where $\phi_{\kappa,\delta}$
is the Givental mirror up to rescaling, do not lie in $K(f,g)$, since
$(1+w)^2=w^8$ has no solution with $w^{12}=1$; so at those translations the
gluing functor is zero. Nevertheless the categories agree: the Givental
mirror $W=x'+y'+z'+(x'y')^{-1}+(x'y'z')^{-1}$ also has six critical points,
on $x'=y'=z'^2+z'$ with $(z'^3+z'^2-1)(z'^3+z'^2+1)=0$, all Morse by the
same argument, so by
supported contact invariance (Corollary~\ref{cor:supported_contact}) and
Proposition~\ref{prop:disjoint_supports}, as in
\S\ref{subsec:toric-equivalences},
\[
\MF(\phi_{1,1})\simeq\MorseCat{3}^{\oplus6}\simeq\MorseCat{1}^{\oplus6}
\simeq\MF(W),
\]
the twelve germs being contact equivalent to $u_1^2+u_2^2+u_3^2$. The
equivalence is not one of the categories $\MF_c$ at each value: the
critical values differ ($7$ is one for $\phi_{1,1}$ and not for $W$), as do
the periods. So the gluing has the Newton polytope and the category of the
mirror of $MM_{2-33}$, but not its period
(\texttt{p2p3\_gluing.py} in~\cite{GluingComputations}).
\end{example}

\end{fulltext}

\bibliographystyle{amsplain}
\bibliography{article1}

\providecommand{\bysame}{\leavevmode\hbox to3em{\hrulefill}\thinspace}
\providecommand{\MR}{\relax\ifhmode\unskip\space\fi MR }
\providecommand{\MRhref}[2]{%
  \href{http://www.ams.org/mathscinet-getitem?mr=#1}{#2}
}
\providecommand{\href}[2]{#2}
\begin{thebibliography}{10}

\bibitem{arnold1985singularities}
Vladimir~I. Arnold, Sabir~M. Gusein-Zade, and Alexander~N. Varchenko, \emph{Singularities of differentiable maps, volume 1: The classification of critical points, caustics and wave fronts}, Birkh{\"a}user Boston, Boston, MA, 1985.

\bibitem{atiyah1969introduction}
M.~F. Atiyah and I.~G. Macdonald, \emph{Introduction to commutative algebra}, Addison-Wesley Publishing Company, Reading, Massachusetts, 1969.

\bibitem{balmer2001idempotent}
Paul Balmer and Marco Schlichting, \emph{Idempotent completion of triangulated categories}, Journal of Algebra \textbf{236} (2001), no.~2, 819--834.

\bibitem{BelmansGalkinMukhopadhyaySymplectic}
Pieter Belmans, Sergey Galkin, and Swarnava Mukhopadhyay, \emph{Graph potentials and symplectic geometry of moduli spaces of vector bundles}, 2022.

\bibitem{BelmansGalkinMukhopadhyay2023}
\bysame, \emph{Decompositions of moduli spaces of vector bundles and graph potentials}, Forum of Mathematics, Sigma \textbf{11} (2023), e16.

\bibitem{BelmansGalkinMukhopadhyayTQFT}
\bysame, \emph{Graph potentials and topological quantum field theories}, Proceedings of the London Mathematical Society \textbf{132} (2026), no.~4, e70156.

\bibitem{Bernstein1975}
D.~N. Bernstein, \emph{The number of roots of a system of equations}, Functional Analysis and Its Applications \textbf{9} (1975), no.~3, 183--185.

\bibitem{BrunnerRoggenkamp2007}
Ilka Brunner and Daniel Roggenkamp, \emph{B-type defects in {L}andau--{G}inzburg models}, Journal of High Energy Physics \textbf{2007} (2007), no.~08, 093.

\bibitem{BuchweitzEisenbudHerzog1987}
Ragnar-Olaf Buchweitz, David Eisenbud, and J{\"u}rgen Herzog, \emph{{C}ohen--{M}acaulay modules on quadrics}, Singularities, Representation of Algebras, and Vector Bundles, Lecture Notes in Mathematics, vol. 1273, Springer, Berlin, Heidelberg, 1987, pp.~58--116.

\bibitem{Chen2010Orlov}
Xiao-Wu Chen, \emph{Unifying two results of {O}rlov on singularity categories}, Abhandlungen aus dem Mathematischen Seminar der Universit\"at Hamburg \textbf{80} (2010), 207--212.

\bibitem{CoatesCortiGalkinKasprzyk2016}
Tom Coates, Alessio Corti, Sergey Galkin, and Alexander Kasprzyk, \emph{Quantum periods for 3-dimensional {F}ano manifolds}, Geometry \& Topology \textbf{20} (2016), no.~1, 103--256.

\bibitem{CoatesKasprzykPrince2019}
Tom Coates, Alexander Kasprzyk, and Thomas Prince, \emph{Laurent inversion}, Pure and Applied Mathematics Quarterly \textbf{15} (2019), no.~4, 1135--1179.

\bibitem{Dyckerhoff2011}
Tobias Dyckerhoff, \emph{Compact generators in categories of matrix factorizations}, Duke Mathematical Journal \textbf{159} (2011), no.~2, 223--274.

\bibitem{EfimovPositselski2015}
Alexander~I. Efimov and Leonid Positselski, \emph{Coherent analogues of matrix factorizations and relative singularity categories}, Algebra and Number Theory \textbf{9} (2015), no.~5, 1159--1292.

\bibitem{eisenbud1980homological}
David Eisenbud, \emph{Homological algebra on a complete intersection, with an application to group representations}, Transactions of the American Mathematical Society \textbf{260} (1980), no.~1, 35--64.

\bibitem{eladji-formal-completions}
Victor Ibrahim~Santos El~Adji, \emph{Formal completions and decompositions of matrix factorization categories of {F}ano mirrors}, 2026, arXiv:2611.16030.

\bibitem{Fulton1993}
William Fulton, \emph{Introduction to toric varieties}, Annals of Mathematics Studies, vol. 131, Princeton University Press, 1993.

\bibitem{FutakiSanda2021}
Masahiro Futaki and Fumihiko Sanda, \emph{Equivariant homological mirror symmetry for {$\mathbb C$} and {$\mathbb{CP}^1$}}, Journal of Geometry and Physics \textbf{192} (2023), 104929.

\bibitem{Givental1998}
Alexander Givental, \emph{A mirror theorem for toric complete intersections}, Topological field theory, primitive forms and related topics ({K}yoto, 1996), Progr. Math., vol. 160, Birkh\"auser Boston, Boston, MA, 1998, pp.~141--175.

\bibitem{greuel2007introduction}
Gert-Martin Greuel, Christoph Lossen, and Eugenii Shustin, \emph{Introduction to singularities and deformations}, Springer Monographs in Mathematics, Springer Science \& Business Media, Berlin, Heidelberg, 2007.

\bibitem{EGAIII1}
Alexander Grothendieck and Jean Dieudonn{\'e}, \emph{{\'E}l{\'e}ments de g{\'e}om{\'e}trie alg{\'e}brique iii. {\'e}tude cohomologique des faisceaux coh{\'e}rents. premi{\`e}re partie}, Publications Math{\'e}matiques de l'IH{\'E}S, vol.~11, Institut des Hautes {\'E}tudes Scientifiques, 1961.

\bibitem{happel1988triangulated}
Dieter Happel, \emph{Triangulated categories in the representation theory of finite dimensional algebras}, London Mathematical Society Lecture Note Series, vol. 119, Cambridge University Press, Cambridge, 1988.

\bibitem{HennionHolsteinRobalo2025}
Benjamin Hennion, Julian Holstein, and Marco Robalo, \emph{Gluing invariants of {D}onaldson--{T}homas type -- {P}art {II}: {M}atrix factorizations}, arXiv:2503.15198, 2025.

\bibitem{Hirano2017}
Yuki Hirano, \emph{Derived {K}n{\"o}rrer periodicity and {O}rlov's theorem for gauged {L}andau--{G}inzburg models}, Compositio Mathematica \textbf{153} (2017), no.~5, 973--1007.

\bibitem{HoriVafa2000}
Kentaro Hori and Cumrun Vafa, \emph{Mirror symmetry}, 2000.

\bibitem{GluingComputations}
Victor Ibrahim Santos El~Adji, \emph{Thom--{S}ebastiani sums for fiber products of matrix factorizations and the gluing of toric {L}andau--{G}inzburg models: computations and verification scripts}, GitHub repository, \url{https://github.com/Victor-Ibrahim/Gluing-matrix-factorization}, 2026, Python and Perl scripts and their outputs.

\bibitem{Isik2013}
M.~Umut Isik, \emph{Equivalence of the derived category of a variety with a singularity category}, 2010.

\bibitem{KapranovSturmfelsZelevinsky1991}
M.~M. Kapranov, B.~Sturmfels, and A.~V. Zelevinsky, \emph{Quotients of toric varieties}, Mathematische Annalen \textbf{290} (1991), no.~1, 643--655.

\bibitem{KapustinRozanskySaulina2009}
Anton Kapustin, Lev Rozansky, and Natalia Saulina, \emph{Three-dimensional topological field theory and symplectic algebraic geometry. {I}}, Nuclear Physics B \textbf{816} (2009), no.~3, 295--355.

\bibitem{Keller2006dg}
Bernhard Keller, \emph{On differential graded categories}, International Congress of Mathematicians. Vol. II, European Mathematical Society, Zurich, 2006, pp.~151--190.

\bibitem{KhovanovRozansky2008}
Mikhail Khovanov and Lev Rozansky, \emph{Matrix factorizations and link homology}, 2004.

\bibitem{knorrer1987cohen}
Horst Kn{\"o}rrer, \emph{{C}ohen--{M}acaulay modules on hypersurface singularities {I}}, Inventiones mathematicae \textbf{88} (1987), no.~1, 153--164.

\bibitem{Kouchnirenko1976}
A.~G. Kouchnirenko, \emph{Poly{\`e}dres de {N}ewton et nombres de {M}ilnor}, Inventiones Mathematicae \textbf{32} (1976), no.~1, 1--31.

\bibitem{KuznetsovQuadric2008}
Alexander Kuznetsov, \emph{Derived categories of quadric fibrations and intersections of quadrics}, Advances in Mathematics \textbf{218} (2008), no.~5, 1340--1369.

\bibitem{LauLeungLi2023}
Siu-Cheong Lau, Naichung~Conan Leung, and Yan-Lung~Leon Li, \emph{Equivariant {L}agrangian correspondence and a conjecture of {T}eleman}, arXiv:2312.13926, 2023.

\bibitem{Lee2016}
Heather Lee, \emph{Homological mirror symmetry for open {R}iemann surfaces from pair-of-pants decompositions}, 2016.

\bibitem{LekiliSegal2023}
Yank{\i} Lekili and Ed~Segal, \emph{Equivariant {F}ukaya categories at singular values}, Glasgow Mathematical Journal \textbf{68} (2025).

\bibitem{LuntsSchnurer2016}
Valery~A. Lunts and Olaf~M. Schn{\"u}rer, \emph{Matrix factorizations and motivic measures}, Journal of Noncommutative Geometry \textbf{10} (2016), no.~3, 981--1042.

\bibitem{maclane1998categories}
Saunders Mac~Lane, \emph{Categories for the working mathematician}, vol.~5, Springer Science \& Business Media, 1998.

\bibitem{Manon2012}
Christopher Manon, \emph{Coordinate rings for the moduli of {$SL_2(\mathbb C)$} quasi-parabolic principal bundles on a curve and toric fiber products}, Journal of Algebra \textbf{365} (2012), 163--183.

\bibitem{neeman2001triangulated}
Amnon Neeman, \emph{Triangulated categories}, Annals of Mathematics Studies, vol. 148, Princeton University Press, Princeton, NJ, 2001.

\bibitem{Orlov2004}
Dmitri Orlov, \emph{Triangulated categories of singularities and {D}-branes in {L}andau--{G}inzburg models}, Proceedings of the Steklov Institute of Mathematics \textbf{246} (2004), 227--248, math/0302304.

\bibitem{ORLOV2011206}
Dmitri Orlov, \emph{Formal completions and idempotent completions of triangulated categories of singularities}, Advances in Mathematics \textbf{226} (2011), no.~1, 206--217.

\bibitem{Orlov_2011}
Dmitri Orlov, \emph{Matrix factorizations for nonaffine {LG}--models}, Mathematische Annalen \textbf{353} (2012), no.~1, 95--108.

\bibitem{PascaleffSibilla2019}
James Pascaleff and Nicol{\`o} Sibilla, \emph{Topological {F}ukaya category and mirror symmetry for punctured surfaces}, Compositio Mathematica \textbf{155} (2019), 599--644.

\bibitem{PolishchukVaintrob2012}
Alexander Polishchuk and Arkady Vaintrob, \emph{Chern characters and {H}irzebruch--{R}iemann--{R}och formula for matrix factorizations}, Duke Mathematical Journal \textbf{161} (2012), no.~10, 1863--1926.

\bibitem{Preygel2011}
Anatoly Preygel, \emph{{T}hom--{S}ebastiani and duality for matrix factorizations}, 2011, arXiv:1101.5834.

\bibitem{Prince2020}
Thomas Prince, \emph{Cracked polytopes and {F}ano toric complete intersections}, Manuscripta Mathematica \textbf{163} (2020), 165--183.

\bibitem{Prince2020b}
\bysame, \emph{From cracked polytopes to {F}ano threefolds}, Manuscripta Mathematica \textbf{164} (2020), 267--320.

\bibitem{Shipman2012}
Ian Shipman, \emph{A geometric approach to {O}rlov's theorem}, Compositio Mathematica \textbf{148} (2012), 1365--1389.

\bibitem{stacks-project}
The {Stacks project authors}, \emph{The {S}tacks project}, \url{https://stacks.math.columbia.edu}, 2025.

\bibitem{Sullivant2007}
Seth Sullivant, \emph{Toric fiber products}, 2006.

\bibitem{Teleman2014}
Constantin Teleman, \emph{Gauge theory and mirror symmetry}, Proceedings of the International Congress of Mathematicians---Seoul 2014. Vol. II, Kyung Moon Sa, Seoul, 2014, pp.~1309--1332.

\bibitem{TelemanMorseBott}
\bysame, \emph{Matrix factorisation of {M}orse--{B}ott functions}, Duke Mathematical Journal \textbf{169} (2020), no.~3, 533--549.

\bibitem{thomason1990higher}
Robert~W. Thomason and Thomas Trobaugh, \emph{Higher algebraic {K}-theory of schemes and of derived categories}, The Grothendieck Festschrift, Volume III: A Collection of Articles Written in Honor of the 60th Birthday of Alexander Grothendieck, Springer, 1990, pp.~247--435.

\bibitem{verdier1996categories}
Jean-Louis Verdier, \emph{Des cat{\'e}gories d{\'e}riv{\'e}es des cat{\'e}gories ab{\'e}liennes}, Ast{\'e}risque \textbf{239} (1996), 1--253, Edited by Georges Maltsiniotis.

\bibitem{WuXuZhou2025}
Yilin Wu, Jinyi Xu, and Guodong Zhou, \emph{{GAGA} type results for singularity categories}, Journal of Pure and Applied Algebra \textbf{229} (2025), no.~12, 108146.

\end{thebibliography}

\end{document}